\documentclass{article}

\usepackage[hmargin=0.9in, vmargin=0.8in]{geometry}

\usepackage{titlesec}

\usepackage{verbatim}

\usepackage{bbold}

\usepackage{tikz}
\usepackage{tikz-cd}
\usetikzlibrary{cd, arrows.meta, calc}
\usepackage{url, hyperref}
\newcommand{\conditionlabel}{\label}
\DeclareRobustCommand{\conditionref}[1]{{\hypersetup{hidelinks}\ref{#1}}}
\usepackage{float}
\usepackage{cancel}

\newcommand{\op}{\mathsf{op}}

\newcommand{\CH}{\mathsf{CH}}
\newcommand{\OP}{\mathsf{OP}}

\usepackage{amsmath}
\usepackage{stmaryrd}
\usepackage{amssymb}
\usepackage{enumitem}
\usepackage{graphicx}
\usepackage{mathdots}
\usepackage{color}
\usepackage{diagbox}
\usepackage{array, makecell}
\usepackage{rotating}
\usepackage{amsthm}
\usepackage{dsfont}
\usepackage{adjustbox}
\usetikzlibrary{arrows}
\usepackage{mathtools}
\usetikzlibrary{calc, decorations.pathreplacing}

\theoremstyle{definition}
\newtheorem{definition}{Definition}[section]
\newtheorem{example}[definition]{Example}
\newtheorem{remark}[definition]{Remark}
\newtheorem{notation}[definition]{Notation}

\theoremstyle{plain}
\newtheorem{theorem}[definition]{Theorem}

\newtheorem{proposition}[definition]{Proposition}
\newtheorem{corollary}[definition]{Corollary}
\newtheorem{lemma}[definition]{Lemma}

\newtheorem{question}[definition]{Question}
\newtheorem{construction}[definition]{Construction}

\newcommand{\QQ}{\mathbb Q}
\def\A{{\mathbb A}}
\def\aA{{\mathsf A}}
\def\algsp{{\mathsf{alg.sp}}}
\def\rep{{\mathsf{rep}}}

\def\Z{\mathbb{Z}}

\def\b1{{\bf 1}}

\def\LLb{\mathbb{L}}

\newcount\colveccount
\newcommand*\colvec[1]{
        \global\colveccount#1
        \begin{pmatrix}
        \colvecnext
}
\def\colvecnext#1{
        #1
        \global\advance\colveccount-1
        \ifnum\colveccount>0
                \\
                \expandafter\colvecnext
        \else
                \end{pmatrix}
        \fi
}

\usepackage[T1,OT1]{fontenc}
\DeclareTextAccentDefault{\k}{T1}

\title{Bivariant Chow groups of algebraic stacks}
\author{Alessio Cela and Aitor Iribar L\'opez}
\date{}

\begin{document}

\maketitle

\begin{abstract}

    We develop operational bivariant Chow theories for morphisms of algebraic stacks locally of finite type over a field, under the assumption that the relative diagonal has affine geometric fibres. Using Kresch's Chow groups, we construct the basic bivariant operations, orientations associated with relative perfect obstruction theories, and Poincar\'e duality for smooth targets stratified by global quotients.
    
    We compare four bivariant Chow theories, whose test morphisms are, respectively, arbitrary morphisms from stacks stratified by global quotients, representable morphisms from such stacks, morphisms from algebraic spaces, and morphisms from schemes. We show that the first two theories and the last two theories coincide. 
    When the target can be covered by projective morphisms from a global quotient, all four theories coincide. This includes quotient stacks, or moduli stacks of vector bundles on prestable curves.
    
\end{abstract}

\setcounter{tocdepth}{2}
\tableofcontents

\section{Introduction}

In~\cite{FulMacPherson}, Fulton and MacPherson introduced the idea of a bivariant intersection theory for a morphism $f:X \to Y$ between two schemes of finite type over a field $k$, see also~\cite[Chapter~17]{Ful98}. In this paper, we study different ways of extending this theory to
algebraic stacks.

Let $R$ be a coefficient ring, with the cases $R=\Z$ and $R=\QQ$
primarily in mind. The notions of (homological) Chow groups with coefficients in $R$ for an algebraic stack $X$ of finite type over a field have been introduced by Kresch in~\cite{Kre99}; we denote these groups by $\CH_*(X;R)$. They are especially well behaved when $X$ is stratified by global quotient stacks, see~\cite[Theorem~2.1.12]{Kre99}.

Several stacks that appear naturally in moduli theory are not of finite type, such as the stack of $n$-pointed, genus $g$ prestable curves $\mathfrak M_{g,n}$, the stack of vector bundles or coherent sheaves on a scheme, and the universal Picard stack
$\mathfrak{Pic}_{g,n,d}$ of line bundles of fixed total degree
on prestable curves. As long as the stacks considered are locally of finite type, an extension of Kresch's groups was defined in~\cite[Appendix~A]{BSI} by taking the inverse limit over finite type open substacks; we denote these groups by $\CH_*(X;R)$, and review the definitions in~\S~\ref{subsec:Chow-groups-def}.

An operational Chow class of degree $p$ on $X$ assigns, roughly, to each test morphism $T\to X$ a homomorphism $\CH_*(T;R)\to\CH_{*-p}(T;R)$, compatible with the basic constructions in intersection theory. These classes form a graded ring that serves as a cohomology theory
for $X$: they act on the homological Chow groups of $X$ and carry an intersection product even when $X$ is singular.

It is natural to ask which test morphisms should be used in
a bivariant theory of stacks. Quasi-separated algebraic stacks
locally of finite type over $k$ and with affine stabilizer groups
form a natural class of test objects, thanks to their closure
properties under intersection-theoretic constructions.
For example, the deformation to the intrinsic normal cone of
a representable morphism between two such stacks again belongs
to this class.

For any coefficient ring $R$, we define operational bivariant groups
$$
\CH^p_{\OP}(X\stackrel{f}\to Y;R)
$$
for a morphism $f:X \to Y$ between  quasi-separated algebraic stacks, which are locally of finite type over a field $k$, under the assumption that the relative diagonal of the morphism $f$ has affine fibres, see~\S~\ref{subsec:sgq}. These operational groups encode a collection of linear maps
$$
\CH_*(T;R) \to \CH_{*-p}(X\times_Y T;R)\,,
$$
for any \emph{test} $T \to Y$, where $T$ is stratified by global quotients. Our choice of test stacks parallels that used in Bae--Schmitt (see~\cite[Appendix~C]{BSI}) for operational Chow rings, which correspond to the special case $f=\operatorname{id}_X$.

The Chow groups $\CH^*_{\OP}(X\to Y)$ satisfy all natural properties that one expects from them,
see~\cite[Chapter~17]{Ful98}. In~\S~\ref{subsec:basic-properties}, we show that these groups have a composition rule
$$
\circ\colon
    \CH^p_{\OP}(X\xrightarrow{f}Y;R)
    \times
    \CH^q_{\OP}(Y\xrightarrow{g}Z;R)
    \longrightarrow
    \CH^{p+q}_{\OP}(X\xrightarrow{g\circ f}Z;R)\,,
$$
a pushforward map
$$
f_*\colon
    \CH^p_{\OP}(X\xrightarrow{g\circ f}Z;R)
    \longrightarrow
    \CH^p_{\OP}(Y\xrightarrow{g}Z;R)\,, \quad f:X \to Y \text{ proper}\,,
$$
and a pullback map
$$
\pi^*\colon
    \CH^p_{\OP}(X\xrightarrow{f}Y;R)
    \longrightarrow
    \CH^p_{\OP}(X\times_Y Y'\xrightarrow{f'}Y';R)\,, \quad \pi : Y' \to Y\,,
$$
see~\S~\ref{subsec:basic-construction} for details. When $f=g= \mathrm{id}$, the composition rule is a product $\cup$ on
$$
\CH^*_{\OP}(X;R) := \CH^*_{\OP}(X\to X;R)\,.
$$
Moreover, there is an action
$$
\CH^p_{\OP}(X\to Y;R) \times \CH_q(Y;R)\longrightarrow \CH_{q-p}(X;R)\,, \quad (\theta,\alpha)\mapsto \theta \cap \alpha\,.
$$
We construct a canonical element in $\CH_{\OP}^*(X\stackrel{f}\to Y;R)$ (an orientation) whenever $f$ is flat or l.c.i., or more generally, whenever $f$ is equipped with a perfect obstruction theory. See Remark~\ref{rem:orientations}. Poincar\'e duality as in~\cite[Theorem~17.4.1]{Ful98} holds (Theorem~\ref{thm:Poincare-duality}) for $Y$ smooth and stratified by global quotients
$$
\CH^p_{\OP}(X\to Y;R) \to \CH_{\dim(Y)-p}(X;R)\,, \quad \theta \mapsto \theta \cap [Y]\,.
$$

For operational Chow groups defined by testing on stacks which are stratified by global quotients, these properties cannot be expected in general without assuming that the relative diagonal of $f:X\to Y$ has affine geometric fibres; see Remark~\ref{rem:limitations}.

One could give a similar definition of operational bivariant Chow classes where one restricts the class of test morphisms to be morphisms whose domain is a scheme; this is the approach used in the work of Bae--Holmes--Pandharipande--Schmitt--Schwarz in~\cite{BHPSS}. In private conversation, Kresch suggested that the authors also consider other natural collections of tests. For a morphism $f:X \to Y$, let
$$
\CH^*_{\rep}(X\stackrel{f}\to Y;R)\,, \quad  \CH^*_{\algsp} (X\stackrel{f}\to Y;R)\,, \quad \CH^*_{\op}(X\stackrel{f}\to Y;R)
$$
be the operational Chow groups defined as before, but restricted to morphisms $T \to Y$ for which, respectively, $T\to Y$ is representable, $T$ is an algebraic space, or $T$ is a scheme.

While working with test schemes or test algebraic spaces might seem natural\footnote{For example, since a stack $X$ is determined by the maps $S \to X$ from a scheme $S$, it is not unreasonable to propose that a Chow class on a stack should be a compatible collection of Chow classes on all schemes mapping into it.}, it is not a priori clear that the resulting theory has all the expected properties.
For instance, when $\mathsf{A} \in \{\algsp,\op\}$, there is not an obvious definition of an action map
$$
\CH^p_{\aA}(X\stackrel{f}\to Y;R) \times  \CH_*(Y;R) \to \CH_{*-p}(X;R)\,.
$$

Restriction of test families yields natural maps
\begin{equation}\label{eq:all-restrictions}
\CH^*_{\OP}(X\stackrel{f}\to Y;R)\longrightarrow\CH^*_{\rep}(X\stackrel{f}\to Y;R)\longrightarrow  \CH^*_{\algsp} (X\stackrel{f}\to Y;R)\longrightarrow \CH^*_{\op}(X\stackrel{f}\to Y;R)\,.
\end{equation}
These maps are isomorphisms
when $X = Y$ is a smooth Deligne--Mumford stack, $R= \QQ$ and $f = \mathrm{id}$ by~\cite[Corollary~C.9]{BSI}. In~\cite{HolmesSpelier}, it was asked if the map $\CH^*_{\OP}(X\to Y;R) \to \CH_{\op}^*(X\to Y;R)$ is an isomorphism in general. While we cannot answer this question in general, we prove the following:
\begin{theorem}\label{thm:comparison-tests}
Let $f:X\to Y$ be a morphism that can be stratified by global
quotients, and let $R$ be any coefficient ring. Then:
\begin{itemize}
    \item[(a)] If $Y$ can be stratified by global quotients, the
    restriction map
    \[
        \CH^*_{\OP}(X\to Y;R)
        \longrightarrow
        \CH^*_{\rep}(X\to Y;R)
    \]
    is an isomorphism
    (Proposition~\ref{thm:comparison-1}).

    \item[(b)] The restriction map
    \[
        \CH^*_{\algsp}(X\to Y;R)
        \longrightarrow
        \CH^*_{\op}(X\to Y;R)
    \]
    is an isomorphism
    (Proposition~\ref{prop:comparison-3}).
\end{itemize}
\end{theorem}

Note that, even when $X = Y$ is a scheme and $f = \mathrm{id}$, Theorem~\ref{thm:comparison-tests} is not obvious, since one has to lift the action of an operational class on test schemes to a map between Chow groups of any test stack.

Therefore, the original question of \cite{HolmesSpelier} is reduced to the following.
\begin{question}\label{question}
    For which maps $f:X \to Y$ is the restriction map
    $$
    \CH^*_{\rep}(X \to Y; R) \to  \CH^*_{\algsp}(X \to Y; R)
    $$
    an isomorphism? 
\end{question}
Note that, by definition, the map is an isomorphism if $Y$ is an algebraic space. In particular, by Theorem~\ref{thm:comparison-tests}, all four theories coincide when $Y$ is an algebraic space. Using approximations of quotients by algebraic spaces, we can answer Question~\ref{question} affirmatively for a larger collection of stacks.
\begin{theorem}[\protect{Proposition~\ref{prop:reduce-to-smooth}}]\label{thm:injectivity}
    Let $Y$ be an algebraic stack such that every quasi-compact open $U \subset Y$ admits a projective, surjective morphism $q: [M/G]\to U$ from the quotient of an algebraic space by a linear algebraic group. For every morphism $f:X\to Y$, all the maps in~\eqref{eq:all-restrictions} are isomorphisms. 
\end{theorem}
Although the condition on \(Y\) may seem unusual, it is satisfied by many stacks arising naturally in moduli theory:
\begin{theorem}\label{thm:examples}
    Let $f:X\to Y$ be a morphism whose relative diagonal has affine fibres. Then, the restriction maps in \eqref{eq:all-restrictions} are isomorphisms, for any coefficient ring $R$, in the following cases:
    \begin{itemize}
        \item[(a)] If $Y$ is a Deligne--Mumford stack with separated diagonal (see \cite[Theorem B]{Rydh2015}).
        \item[(b)] If $Y$ is the stack of coherent sheaves on a quasi-projective variety (see \cite[Theorem 2.17]{FantechiRicolfi24}).
        \item[(c)] If $Y$ is the stack $\mathfrak M_{g,n}$ of $n$-pointed prestable curves of genus $g$ with $(g,n)\neq(1,0)$, or if $Y$ is the universal Picard stack $\mathfrak{Pic}_{g,n,d}$ or the stack $\mathfrak U_{g,n}(r,d)$ of vector bundles of rank $r$ and degree $d$ on prestable curves, with $(g,n,d)\neq(1,0,0)$ in the latter two cases\footnote{When $(g,n,d)=(1,0,0)$, the stack $\mathfrak U_{g,n}(r,d)$ has non-affine stabilizers for every rank $r$.} (see Proposition~\ref{prop:cover-moduli-curves}).
    \end{itemize}
\end{theorem}

One motivation for our work is to clarify the relationship between the operational Chow theories in which the universal Double Ramification cycle \cite{BHPSS,JPPZ} is defined. As the next example explains, the answer is the best possible: for the relevant Picard stack, our comparison results identify all four theories. In the follow-up work\footnote{See also the slides in \href{https://people.math.ethz.ch/~rahul/Berlin200.pdf}{https://people.math.ethz.ch/~rahul/Berlin200.pdf} for a discussion of the ideas in this paper.} \cite{vbun}, we study related cycles on the moduli stack of vector bundles $\mathfrak U_{g,n}(r,d)$. Theorem \ref{thm:examples} allows us to combine methods that naturally apply to different operational theories (for example, torus localisation is better suited to $\CH^*_{\op}$) and avoid some of the technical difficulties of working with stacks, see \cite{GraberMartin}.

\begin{example}
If $g \geq 0$, $d \in \Z$ and $A=(a_1, \ldots , a_n)$ is a vector of integers with $\sum_{i=1}^n a_i =d$ and $(g,n,d)\neq (1,0,0)$, then the closure of the locus
$$
\{(C,x_1,\ldots , x_n, \mathcal L) : \mathcal L \cong \mathcal O_{C}(a_1x_1 + \ldots + a_nx_n)\}\subset \mathfrak{Pic}_{g,n,d}
$$
is a substack of $\mathfrak{Pic}_{g,n,d}$ and it defines a class $\mathrm{DR}_{g,A}\in \CH_{3g-4+n}(\mathfrak{Pic}_{g,n,d})$. By Poincar\'e duality (Theorem~\ref{thm:Poincare-duality}), it also defines a class $\mathrm{DR}^{\OP}_{g,A} \in \CH^g_{\OP}(\mathfrak {Pic}_{g,n,d})$. For each $c \geq 0$, Pixton's formula is an explicit  operational class $\mathsf{P}_{g,A,d}^c \in \CH^c_{\OP}(\mathfrak{Pic}_{g,n,d})$ that can be written in terms of the tautological classes of the moduli space, see~\cite{BHPSS} for the expression. It is shown in~\cite{BHPSS} that the images of $\mathrm{DR}^{\OP}_{g,A}$ and $\mathsf{P}^g_{g,A,d}$ agree in $\CH^g_{\op}(\mathfrak{Pic}_{g,n,d})$. By Theorem~\ref{thm:examples}, we see that, in fact, $\mathrm{DR}_{g,A}^{\OP} = \mathsf{P}_{g,A,d}^g$ in $\CH^g_{\OP}(\mathfrak{Pic}_{g,n,d};\QQ)$. Consequently,
$$
\mathsf{P}_{g,A,d}^g\cap [\mathfrak{Pic}_{g,n,d}] = \mathrm{DR}_{g,A} \text{ in }\CH_{3g-4+n}(\mathfrak{Pic}_{g,n,d})\,.
$$
Similarly, the vanishings $\mathsf{P}_{g,A,d}^{c}=0$ for $c >g$ hold in $\CH^c_{\OP}(\mathfrak{Pic}_{g,n,d})$ by~\cite[Theorem~8]{BHPSS} and Theorem~\ref{thm:examples}.
\end{example}

We also extend several constructions and compatibility results on homological Chow groups from~\cite{Kre99,BSI}. In particular, we work with quasi-separated algebraic stacks locally of finite
type over $k$, without requiring their diagonals to be separated. The separated-diagonal
condition imposed in~\cite{Kre99,Man12} need not be preserved by deformation to the normal cone; see~\cite[\S~5.1, footnote~1]{Kre99} and the proof of~\cite[Theorem~2.31]{Man12}. Our conventions accommodate these deformation stacks; see Remark~\ref{rem:qs-hypothesis} and Construction~\ref{con:deformation}. This closure property plays an important role in~\S~\ref{sec:OP}, where we prove that
bivariant classes commute with specialisation to the normal cone (Lemma~\ref{lem:comp-specialization}).

A subtlety related to working with not necessarily finite-type stacks arises in constructing virtual pullbacks associated with relative perfect obstruction theories. The cycle-level description of specialisation in~\cite[Construction~3.6]{Man12}
does not by itself define an operation on all of Kresch's Chow
groups: even for finite-type stacks, classes need not be represented
by cycles on the stack itself, but may require representatives on
vector bundles over stacks projective over it. The standard way to resolve this is by constructing the specialisation to the normal cone via an excision sequence.

However, our
inverse-limit Chow groups need not satisfy excision
(see Example~\ref{ex:localization-middle}), so this construction
cannot be applied directly in the non-quasi-compact setting.
Nevertheless, we construct specialisation on the full Chow groups and hence obtain refined virtual pullbacks without a quasi-compactness assumption (Proposition~\ref{prop:operations}). We show that these pullbacks satisfy the
usual compatibilities with proper pushforward, flat pullback, refined Gysin pullback and, more generally, with arbitrary bivariant classes; see Lemmas~\ref{lem:comp-specialization} and~\ref{lem:extra-C3}.

\begin{remark}
A different approach to intersection theory on stacks has been taken by A. Khan in the beautiful works~\cite{Khan22, K26}, inspired by ideas of Voevodsky on motivic cohomology~\cite{Voe00}. These groups are better suited to deal with stacks that are not stratified by global quotients. When $X$ is of finite type and stratified by global quotients, both definitions agree by~\cite[Appendix~B]{K26}.

While we think that the definitions and basic properties of the bivariant formalism work for any reasonable choice of homological Chow groups, we choose to work with Kresch's Chow groups because an element of $\CH_*(X)$ is represented by a linear combination of integral substacks in some stack constructed from $X$ (more concretely, on some vector bundle over a projective morphism $Y \to X$). This feature is key for our proofs of Theorems~\ref{thm:comparison-tests} and~\ref{thm:injectivity}; namely, through the extensive use of Lemma~\ref{lem:reconstruct}. 

Another definition of Chow groups for schemes locally of finite type is provided in~\cite[\href{https://stacks.math.columbia.edu/tag/0EDZ}{Tag~0EDZ}]{Stacks}. An element of these Chow groups is a locally finite sum of irreducible subvarieties, up to a global rational equivalence. We do not follow this approach here. Our construction is better suited, for instance, to the results in~\cite{BSI,BHPSS,JPPZ}, as well as to the follow-up paper~\cite{vbun}.
\end{remark}

\subsubsection*{Acknowledgements}

We thank Andrew Kresch for suggesting that we consider additional classes of test morphisms beyond those from schemes and stacks stratified by global quotients, as well as for conversations regarding his work on cycle groups. His suggestions have substantially improved the paper. We also thank David Holmes for comments on an earlier version of this document and for suggesting that we treat the case of DM stacks. We are grateful to Xuanchun Lu, Rahul Pandharipande and Johannes Schmitt for useful conversations about the topic of this article. This work was first presented at the ETH Algebraic Geometry and Moduli Seminar. The second author thanks ETH and the Forschungsinstitut für Mathematik (FIM) for their hospitality. 

The first author is supported by EPSRC Horizon Europe Guarantee EP/Y037162/1. The second author was supported by SNF Mobility, grant number P500--2$\_$239077.

\subsubsection*{AI disclosure}

We expect that the failure of exactness of the excision sequence for non-finite type schemes is known to some experts. The counterexample (Example~\ref{ex:localization-middle}) reported here was constructed by AI. The use of flatifications to prove that the comparison maps are isomorphisms when $X$ and $Y$ are schemes was suggested by AI. In the remainder of~\S~\ref{sec:tests}, AI was used to test statements. In particular, it suggested the works of Rydh~\cite{Rydh, Rydh2016}, Gross~\cite{Gross2017} as well as several statements from the Stacks Project; crucially~\cite[\href{https://stacks.math.columbia.edu/tag/0GV5}{Tag~0GV5}]{Stacks}. The authors worked through the mathematical arguments and wrote the manuscript themselves. They take full responsibility for its content and mathematical correctness.

\subsection*{Conventions}
Throughout, all stacks are algebraic stacks~\cite[\href{https://stacks.math.columbia.edu/tag/026N}{Tag~026N}]{Stacks} locally of finite type over a
field \(k\) and are assumed to be quasi-separated; thus their diagonals
are quasi-compact and quasi-separated. All morphisms under
consideration are likewise assumed to be quasi-separated~\cite[\href{https://stacks.math.columbia.edu/tag/04YW}{Tag~04YW}]{Stacks}. Consequently, for every geometric point
\[
    x:\operatorname{Spec}\Omega\longrightarrow X\,,
\]
the stabilizer
\[
    G_x=\operatorname{Aut}_X(x)
\]
is a group scheme of finite type over \(\Omega\). Indeed, \(G_x\) is the
fibre of \(\Delta_X\) over \((x,x)\). Diagonals of morphisms of algebraic
stacks are representable by algebraic spaces and locally of finite type~\cite[\href{https://stacks.math.columbia.edu/tag/04XS}{Tag~04XS}]{Stacks}. Since \(\Delta_X\) is quasi-compact and
quasi-separated, the same is true of \(G_x\). Hence \(G_x\) is a
quasi-separated group algebraic space of finite type over \(\Omega\).
A quasi-separated algebraic space is decent~\cite[\href{https://stacks.math.columbia.edu/tag/03M5}{Tag~03M5}]{Stacks}. A decent group algebraic space is separated~\cite[\href{https://stacks.math.columbia.edu/tag/08BH}{Tag~08BH}]{Stacks}. Finally, a separated group algebraic
space locally of finite type over a field is a scheme~\cite[\href{https://stacks.math.columbia.edu/tag/0B8F}{Tag~0B8F}]{Stacks}. 

We will study Chow groups and operational Chow rings of algebraic
stacks, taking Kresch's work~\cite{Kre99} as our principal reference. Kresch~\cite{Kre99} uses the Laumon--Moret-Bailly convention for algebraic stacks; we explain as needed how his results extend to our setting, see Remark~\ref{rem:qs-hypothesis}.

Stratifications are understood to
be stratifications of the underlying reduced stack, as in~\cite[Proposition~3.5.2 and Definition~3.5.3]{Kre99}.

\section{Preliminaries on Chow groups of algebraic stacks}\label{sec:homological-Chow}

\subsection{Stratifications of stacks and maps}\label{subsec:sgq}
\begin{definition}[Kresch]
An algebraic stack $X$ can be \emph{stratified by global quotients} if, for
every finite type open substack $U\subseteq X$, the reduced stack
$U_{\mathrm{red}}$ admits a finite stratification by locally closed
substacks of the form $[V/G]$, where $V$ is an algebraic space and $G$ is
a linear algebraic group.
\end{definition}

\begin{lemma}\label{lem:sgq-characterization}
Let $X$ be a quasi-separated algebraic stack, locally of finite type over $k$. The following conditions are equivalent:
\begin{enumerate}
    \item[(a)] $X$ can be stratified by global quotients;
    \item[(b)] for every algebraically closed extension $\Omega/k$ and every
    $x\in X(\Omega)$, the group scheme
    $\operatorname{Aut}_X(x)$ is affine over $\Omega$;
    \item[(c)] the diagonal $\Delta_X:X\to X\times_k X$ has affine
    geometric fibres.
\end{enumerate}
\end{lemma}

\begin{proof}
The equivalence of (a) and (b) when $X$ has separated diagonal follows by applying~\cite[Proposition~3.5.9]{Kre99} to finite type open substacks of $X$.
When $X$ is only quasi-separated, the implication $(b) \Rightarrow (a)$ is~\cite[Proposition~2.6]{HR15}. The other implication $(a) \Rightarrow (b)$ is obvious.

The equivalence between $(b)$ and $(c)$ follows from the fact that for every $\Omega/k$ algebraically closed and $(x_1,x_2)\in (X\times_k X)(\Omega)$ the fibre of $\Delta_X$ over
$(x_1,x_2)$ is $\operatorname{Isom}_X(x_1,x_2)$. This is either empty or it is isomorphic to $\mathrm{Aut}(x_1)$.
\end{proof}

\begin{definition}
A morphism $f:X\to Y$ can be \emph{stratified by global quotients}
if the relative diagonal
\[
    \Delta_f:X\longrightarrow X\times_Y X
\]
has affine geometric fibres.
\end{definition}

\begin{lemma}\label{lem:sgq-properties}
The following properties hold:
\begin{enumerate}
\renewcommand{\theenumi}{SGQ\arabic{enumi}}
\renewcommand{\labelenumi}{(\theenumi)}
    \item\conditionlabel{itm:SGQ1} Any base change of a morphism that can be stratified
    by global quotients can be stratified by global quotients.
    \item\conditionlabel{itm:SGQ2} If $X$ can be stratified by global quotients, then
    every morphism $f:X\to Y$ can be stratified by global quotients.
    \item\conditionlabel{itm:SGQ3} If $f:X\to Y$ and $Y$ can be stratified by global
    quotients, then $X$ can be stratified by global quotients.
    \item\conditionlabel{itm:SGQ4} If $f:X\to Y$ and $g:Y\to Z$ can be stratified by
    global quotients, then $g\circ f:X\to Z$ can be stratified by
    global quotients.
\end{enumerate}
\end{lemma}

\begin{proof}
For a geometric point $x\in X(\Omega)$, write
\[
    G_x=\operatorname{Aut}_X(x)\,,
    \qquad
    K_f(x)=\ker\bigl(G_x\longrightarrow G_{f(x)}\bigr)\,.
\]
Our diagonal hypotheses imply that the geometric stabilizers are
separated algebraic spaces of finite type over $\Omega$, hence group
schemes; see~\cite[\href{https://stacks.math.columbia.edu/tag/0B8F}{Tag~0B8F}]{Stacks}. In particular, the displayed
kernel is a closed subgroup scheme.

We first note that:
\begin{equation}\label{eq:sgq-relative-criterion}
    f\text{ can be stratified by global quotients}
    \quad\Longleftrightarrow\quad
    K_f(x)\text{ is affine for every geometric point }x\,.
\end{equation}
The proof is the same as for the equivalence between $(b)$ and $(c)$ in Lemma~\ref{lem:sgq-characterization}.

We will also use the following fact about group schemes of finite
type over a field:
\begin{equation}\label{eq:sgq-group-fact}
    \text{if }\varphi:G\to H\text{ is a homomorphism of group schemes and }
    H,\ker(\varphi)\text{ are affine, then }G\text{ is affine}\,.
\end{equation}
To prove it, set $N=\ker(\varphi)$. By the homomorphism theorem~\cite[Theorem~5.39]{Milne17}, there is a factorisation $G\xrightarrow{q}I\hookrightarrow H$ with $q$ faithfully flat and $I\hookrightarrow H$ a closed immersion.
Thus $I$ is affine and $\ker(q)=N$. The morphism $q$ is of finite
type, hence fpqc. Its base change along itself is, under the
isomorphism
\[
    G\times N\xrightarrow{\ \sim\ }G\times_I G\,,
    \qquad (a,n)\longmapsto(a,an)\,,
\]
the projection $G\times N\to G$. This projection is affine because
$N$ is affine. Affineness is fpqc local on the target~\cite[\href{https://stacks.math.columbia.edu/tag/02L5}{Tag~02L5}]{Stacks}, so $q$ is affine. Since $I$ is affine,
$G$ is affine, proving~\eqref{eq:sgq-group-fact}.

We now prove the four assertions.

\smallskip
\noindent\emph{(\conditionref{itm:SGQ1}).}
Let $Y'\to Y$ be a morphism and put $X'=X\times_Y Y'$.
The diagonal of $f':X'\to Y'$ is the base change of $\Delta_f$
along the natural morphism
\[
    X'\times_{Y'}X'\longrightarrow X\times_Y X\,.
\]
Its geometric fibres are therefore affine whenever those of
$\Delta_f$ are affine.

\smallskip
\noindent\emph{(\conditionref{itm:SGQ2}).}
For every geometric point $x$, the group $G_x$ is affine by
Lemma~\ref{lem:sgq-characterization}. Since $G_{f(x)}$ is separated,
its identity section is a closed immersion, and consequently
$K_f(x)$ is a closed subgroup scheme of $G_x$. Hence $K_f(x)$
is affine. The claim follows from~\eqref{eq:sgq-relative-criterion}.

\smallskip
\noindent\emph{(\conditionref{itm:SGQ3}).}
For every geometric point $x$, the group $G_{f(x)}$ is affine
because $Y$ can be stratified by global quotients, and $K_f(x)$
is affine by~\eqref{eq:sgq-relative-criterion}.
Apply~\eqref{eq:sgq-group-fact} to $G_x\to G_{f(x)}$ to conclude
that $G_x$ is affine. Lemma~\ref{lem:sgq-characterization} now
implies the assertion.

\smallskip
\noindent\emph{(\conditionref{itm:SGQ4}).}
Fix a geometric point $x\in X(\Omega)$, and put $y=f(x)$ and
$z=g(y)$. The homomorphisms of stabilizer group schemes
\(
    G_x\longrightarrow G_y\longrightarrow G_z
\)
 induce a homomorphism
\[
    K_{g\circ f}(x)\longrightarrow K_g(y)
\]
whose kernel is $K_f(x)$. Both this kernel and its target are
affine by hypothesis and~\eqref{eq:sgq-relative-criterion}.
Thus~\eqref{eq:sgq-group-fact} shows that $K_{g\circ f}(x)$ is
affine. Applying~\eqref{eq:sgq-relative-criterion} once more
proves the claim.
\end{proof}

\begin{remark}
The convention that the diagonal is quasi-compact cannot simply be dropped. Over a field
$k$ of characteristic zero, the inclusion of group sheaves
$\underline{\mathbb Z}_k\hookrightarrow\mathbb G_{a,k}= \mathrm{Spec} (k[t])$ induces a
morphism
\[
    B\underline{\mathbb Z}_k\longrightarrow B\mathbb G_{a,k}
\]
with trivial relative stabilizers. Both this morphism and
$B\mathbb G_{a,k}\to\operatorname{Spec}k$ satisfy the relative
definition. Their composite does not: its geometric stabilizer
$\underline{\mathbb Z}_k$ is an infinite disjoint union of points,
so it is not quasi-compact. This gives a
counterexample to~(\conditionref{itm:SGQ4}) without the diagonal convention. These
classifying stacks are Artin and locally of finite type, but the
diagonal of $B\underline{\mathbb Z}_k$ is not quasi-compact.
\end{remark}

\subsection{Chow groups of Artin stacks}\label{subsec:Chow-groups-def}

For a finite type algebraic stack $X$, we use Kresch's homological Chow groups $\CH_*(X;R)$~\cite{Kre99} with coefficients in a ring $R$. When the ring $R$ is understood from the context, we drop it from the notation.

\begin{remark}\label{rem:qs-hypothesis}
    The standing hypotheses on Kresch's work are that the stacks considered in the text are Artin stacks in the sense of Laumon and Moret-Bailly~\cite{LMB00} that are of finite type over a field; call these stacks K-stacks for the rest of this remark. An Artin stack in the sense of Laumon and Moret-Bailly is an algebraic stack in the sense of the Stacks Project~\cite[\href{https://stacks.math.columbia.edu/tag/026N}{Tag~026N}]{Stacks} whose diagonal is separated. The separated diagonal condition is used in~\cite{Kre99} in the following places:
    \begin{enumerate}
        \item[(i)] Every coherent sheaf $\mathcal F \to U$ on an open subset of a K-stack $X$ extends to a coherent sheaf on $X$ (\cite[Proposition~2.3.1]{Kre99}). The proof cites~\cite[Corollary~15.5]{LMB00}, but the result also holds if $X$ is Noetherian and quasi-separated by~\cite[\href{https://stacks.math.columbia.edu/tag/077A}{Tag~077A}, \href{https://stacks.math.columbia.edu/tag/0GRF}{Tag~0GRF}]{Stacks}.
        \item[(ii)] If $D$ is a Cartier divisor on a $K$-stack $X$, with complement $U = X\smallsetminus D$, and $E$, $F$ are vector bundles on $X$, then every extension of $E|_U$ by $F|_U$ on $U$ is induced by an extension of $E$ by $F \otimes \mathcal O(nD)$ on $X$, for some $n$ (\cite[Proposition~2.3.4]{Kre99}). The result also holds on any qcqs algebraic stack. Indeed, if $j :U \hookrightarrow X$, we have a canonical map
        $$
         \varinjlim_{n} E^\vee \otimes F(nD)\to j_* ((E^\vee \otimes F)|_U)\,,
        $$
        and we can check that it is an isomorphism on an affine smooth atlas where $D = V(f)$. In this case, the above limit is
        $$
        \varinjlim \big(M \stackrel{\cdot f}\to M \stackrel{\cdot f}\to M \to \ldots \big) = M_f\,.
        $$
        By~\cite[\href{https://stacks.math.columbia.edu/tag/0GQU}{Tag~0GQU}]{Stacks} cohomology commutes with direct limits on a qcqs stack, so
        $$
       \varinjlim_{n} H^1(X, E^\vee\otimes F(nD)) = H^1\big(X,j_*( E|_U^\vee\otimes F|_U)\big) = H^1(U, E|_U^\vee \otimes F|_U)\,,
        $$
        which gives the desired result.
        \item[(iii)] A K-stack can be stratified by global quotients if and only if all of its stabilizers are affine (\cite[Proposition~3.5.9]{Kre99}). The same holds for qcqs stacks, as proven in~\cite[Proposition~2.6]{HR15}. See also Lemma~\ref{lem:sgq-characterization}.
        \item[(iv)] Let $f:X \to Y$ be a representable morphism. The construction of a deformation space and of a normal cone for $f$ when it is a local immersion between K-stacks (\cite[\S~3.1]{Kre99}) or when it is a locally separated morphism between K-stacks (\cite[\S~5.1]{Kre99}) has been extended to any morphism which is locally of finite type between algebraic stacks in~\cite[Theorems~6.2 and~7.2]{AP24}; see also~\cite[Theorem~2.31]{Man12}. In~\cite{AP24}, they work with higher stacks, but note that the representability assumption on $f$ implies that the construction of the deformation space in~\cite{AP24} is an Artin 1-stack (as opposed to a higher stack), that is, an algebraic stack in the sense used in this article. The properties of the deformation space needed for the construction of Gysin pullbacks are proven in~\cite[Theorem~7.2]{AP24} and~\cite[Lemma~1.1]{Qu18}; see also the discussion in Construction~\ref{con:deformation}.
        \item[(v)] If a torus $T$ acts on a  K-stack $X$, then there is an $n$-fold cover of $T$ that acts trivially on a closed substack $Z \subset X$ and with quasi-finite stabilizers on the complement (\cite[Proposition~5.3.4]{Kre99}). We do not know if this result holds without assuming separated diagonals. We will not use this later.
    \end{enumerate}
    In particular, we see that all of the results in~\cite{Kre99} regarding the construction and basic properties of Chow groups (including the excision sequence) hold for algebraic stacks of finite type over a field that are quasi-separated. We will not discuss torus localisation in this article.
\end{remark}

\begin{definition}[See~{\cite[Definition~A.1]{BSI}}]\label{def: Chow}
    Let \(X\) be an algebraic stack locally of finite type. For
any ring $R$ and \(m\in\mathbb Z\), set
\begin{equation}\label{eq:chow-limit}
    \CH_m(X;R)
    :=
    \varprojlim_{\substack{U\subseteq X\\ U\ \mathrm{of\ finite\ type}}}
    \CH_m(U;R)\,,
\end{equation}
where the transition maps are given by restriction along open
immersions. We will consider these groups for $R=\Z$ or $\QQ$. In the first case, we suppress $R$ from the notation.
We write $\CH_*(X;R)$ for the resulting dimension-graded Chow group.
\end{definition}

For rational coefficients, the convention in~\eqref{eq:chow-limit} is
intentional: we take the inverse limit of the finite type rational Chow
groups. Tensoring the integral inverse limit with $\mathbb Q$ need not
give the same result, since tensoring with $\mathbb Q$ does not in general
commute with infinite inverse limits.

Since a finite union of finite type open substacks is again of finite type, the limit is independent of the system used in~\eqref{eq:chow-limit}. As a consequence, one easily sees the following:
\begin{lemma}\label{lem:any-directed-system}
    Let $X$ be an algebraic stack, and let $(U_i)_{i\in I}$ be a directed system of open substacks, where the transition maps are open immersions, and such that $X =\bigcup_i U_i$. Then there is a natural isomorphism
    $$
    \CH_*(X;R)\stackrel{\sim}\to \varprojlim_{i} \CH_*(U_i;R)\,.
    $$
\end{lemma}

\begin{example}\label{ex:fund-class}
    If $X$ is equidimensional of dimension $d$, then it has a \emph{fundamental class}
    $$
    [X]  = \varprojlim_{U \subset X}[U] \in \CH_{d}(X;R)\,.
    $$
\end{example}

\subsection{Intrinsic normal cones and obstruction theories}\label{subsec:lci-obstruction}

Following~\cite[Convention~2.1.1 and~\S~3.1]{Kre99}, a
\emph{local immersion} is a representable unramified morphism
$r:X\to Y$. Associated with every local immersion is a normal cone $\mathfrak{C}_{X/Y}\longrightarrow X$. The local immersion $r$ is a \emph{regular local immersion of
codimension $c$} if this normal cone is a vector bundle of constant rank $c$.

Recall that an \textit{immersion} of Artin stacks is a representable morphism whose base change by every scheme is the inclusion of a locally closed subscheme. A
\emph{regular immersion} is an immersion which is also a regular local
immersion, and a \emph{regular closed immersion} is a regular immersion which is closed.

A representable morphism $r:X\to Y$ is a
\emph{local complete intersection morphism}, or
\emph{l.c.i.\ morphism}, if the following condition holds. Choose a
smooth atlas $V\to Y$, with $V$ a scheme, and set
$X_V:=X\times_Y V.$
Since $r$ is representable, $X_V$ is an algebraic space. There exists an \'etale surjective morphism $ U\longrightarrow X_V$ with $U$ a scheme such that, for every $u\in U$, there is a Zariski
open neighbourhood $U_u\subseteq U$ for which the composite
$U_u\to V$ admits a factorisation $U_u
    \xhookrightarrow{i_u}
    P_u
    \xrightarrow{p_u}
    V,$
where $P_u$ is a scheme, $i_u$ is a regular closed immersion, and
$p_u$ is smooth.

On every locus on which the relevant ranks are constant, the
\emph{virtual codimension} of $r$ is locally given by $d
    =
    \operatorname{codim}(i_u)
    -
    \operatorname{reldim}(p_u).
$
Lemma~\ref{lem:normal-stack} shows that this integer is independent of
all the choices and hence defines a locally constant function on $X$. When this function is constant, we say that $r$ has virtual
codimension $d$.

A \emph{vector bundle stack} over a stack $Y$ is a stack which,
locally for the smooth topology on $Y$, admits a presentation $[E_1/E_0],$
where $E_0$ and $E_1$ are vector bundles and $E_0$ acts on $E_1$ by
translations through a homomorphism $E_0\to E_1$. Its
\emph{virtual rank} is $\operatorname{rk}(E_1)-\operatorname{rk}(E_0).$ Any perfect complex $E^\bullet$ of amplitude $[0,1]$ determines a vector bundle stack denoted by $h^1/h^0\bigl( E^\bullet\bigr)$, see~\cite[Proposition~2.4]{BF}.

\begin{lemma}\label{lem:normal-stack}
Let \(r\colon X\to Y\) be an l.c.i.\ morphism of Deligne--Mumford
type and virtual codimension \(d\). Then:

\begin{enumerate}
    \item[(a)] The relative cotangent complex $\LLb^{\bullet}_{X/Y}$ is perfect of
    Tor-amplitude contained in $[-1,0]$ and has rank $-d$.

    \item[(b)] The canonical closed immersion of the intrinsic normal cone
    into the intrinsic normal stack is an isomorphism:
    \[
        \mathfrak C_{X/Y}
        \xrightarrow{\ \sim\ }
        \mathcal{N}_r
        :=
        h^1/h^0\bigl((\LLb^{\bullet}_{X/Y})^\vee\bigr)\,.
    \]
    Consequently, $\mathfrak C_{X/Y}$ is a vector bundle stack of virtual
    rank $d$.

    \item[(c)] If $r$ is a regular local immersion, then $\mathcal{N}_r$ is its
    ordinary normal vector bundle.
\end{enumerate}
\end{lemma}
\begin{proof}
    The proof is standard.
\end{proof}

For a morphism \(r:X\to Y\) of
Deligne--Mumford type, a \emph{relative obstruction theory} is a
morphism
\[
    \phi:E^\bullet\longrightarrow \LLb^{\bullet}_{X/Y}
\]
such that \(h^0(\phi)\) is an isomorphism and \(h^{-1}(\phi)\) is
surjective. It is \emph{perfect} if \(E^\bullet\) is perfect of
Tor-amplitude contained in \([-1,0]\); see~\cite{BF} and~\cite{Man12}\footnote{The construction in~\cite{BF} assumes that \(E^\bullet\) admits a
global two-term resolution by vector bundles. This assumption is
removed in~\cite{Man12} using Kresch's Chow groups for Artin stacks~\cite{Kre99}, which postdate~\cite{BF}. }.

Lemma~\ref{lem:normal-stack} then says that for the DM-type and l.c.i.\ morphism \(r:X\to Y\) considered
above, the identity $\operatorname{id}_{\LLb^{\bullet}_{X/Y}}\colon
    \LLb^{\bullet}_{X/Y}\longrightarrow \LLb^{\bullet}_{X/Y} $
is a perfect relative obstruction theory.

To any morphism $X \to Y$ of Deligne--Mumford type one associates an intrinsic normal cone  
\[
    \mathfrak{C}_{X/Y}\longrightarrow X\,,
\]
see~\cite[Definition~2.30]{Man12}. Choose compatible local scheme charts \(U\to X\), \(V\to Y\), with \(U\to X\times_YV\) étale, \(U,V\) affine finite type schemes. Locally factor
$U\hookrightarrow P\longrightarrow V$, where $P\to V$ is a smooth map of schemes and $i:U \hookrightarrow P$ is an immersion. Then, the intrinsic normal cone $\mathfrak{C}_{X/Y}$ has a local presentation 
\begin{equation}\label{eq:loc-pres-cone}
\mathfrak C_{X/Y}\times_{X}U
\cong
\left[ \mathfrak C_{U/P}\big/i^*T_{P/V}\right]\,,
\end{equation}
where $i^* T_{P/V}\to U$ is understood as an affine group scheme.

\begin{lemma}\label{lem:normal-cone-sgq}
    For any morphism $r:X \to Y$ of DM type, the intrinsic normal cone
    $
    \mathfrak C_{X/Y} \to X
    $
    is stratified by global quotients.
\end{lemma}
\begin{proof}
    By Lemma~\ref{lem:sgq-characterization}, this can be checked locally around every geometric point and after a smooth base change of \(X\). Because $\mathfrak C_{U/P}$ in Equation~\eqref{eq:loc-pres-cone} is a scheme, the quotient in the same equation has affine stabilizers.
\end{proof}

\subsection{Three operations on homological Chow groups}\label{subsec:operations-Kresch}

\begin{proposition}\label{prop:operations}
The following operations are defined on the Chow groups of algebraic stacks locally of finite type.
\begin{enumerate}
\renewcommand{\theenumi}{K\arabic{enumi}}
\renewcommand{\labelenumi}{(\theenumi)}
\item\conditionlabel{itm:K1} If $f:X\to Y$ is flat of relative dimension $a$, there is
a flat pullback
\[
  f^*:\CH_m(Y;R)\longrightarrow\CH_{m+a}(X;R)\,.
\]
Neither representability nor quotient stratifications are required.

\item\conditionlabel{itm:K2} If $f:X\to Y$ is proper and representable and $Y$ admits
a stratification by global quotients, there is a proper pushforward
\[
  f_*:\CH_m(X;R)\longrightarrow\CH_m(Y;R)\,.
\]
With $R=\mathbb Q$, representability can be replaced by the condition
that $f$ is of relative Deligne--Mumford type. The latter means that
$X\times_Y T$ is a Deligne--Mumford stack for every scheme $T\to Y$.
For projective morphisms, Kresch's pushforward already exists without
the quotient-stratification hypothesis.

\item\conditionlabel{itm:K3} Let \(r:S'\to S\) be a morphism of
Deligne--Mumford type equipped with a relative perfect obstruction
theory $\phi:E^\bullet\longrightarrow \LLb^{\bullet}_{S'/S}$ of virtual codimension \(d\), and consider a Cartesian square
\[
\begin{tikzcd}
T' \arrow[r] \arrow[d,"v"'] & S' \arrow[d,"r"] \\
T \arrow[r,"a"'] & S.
\end{tikzcd}
\]
If \(T'\) admits a stratification by global quotients, then \(\phi\)
determines a \emph{refined virtual pullback}
\[
    r^!_{a,E^\bullet}:
    \CH_m(T;R)\longrightarrow\CH_{m-d}(T';R)\,.
\]
When the obstruction theory is understood, we simply write \(r_a^!\). If \(r\) is a regular local immersion (and for any perfect
obstruction theory), then  \(r^!_{a,E^\bullet}\) exists without any quotient-stratification hypothesis on \(T'\).
In particular, taking \(T=S\)
gives the virtual pullback
\[
    r^!_{E^\bullet}:
    \CH_m(S;R)\longrightarrow\CH_{m-d}(S';R)
\]
whenever \(S'\) admits a stratification by global quotients.
\end{enumerate}
\end{proposition}

\begin{proof}[First part of the proof]
For finite type stacks,~(\conditionref{itm:K1}) is constructed in~\cite[\S~2.2]{Kre99}. For stacks locally of finite type, let $V\subseteq X$ be a finite type open. Choose a finite
type open $U\subseteq Y$ containing its image. Define
\[
  (f^*\alpha)|_V=(f|_V:V\to U)^*(\alpha|_U)\,.
\]
Such $U$ exists by quasi-compactness of $V$. Enlarging $U$ does not
change the answer, by compatibility of finite type flat pullback with
open restriction. The same compatibility gives agreement when $V$
is replaced by a smaller finite type open. These classes therefore
define a unique element of the inverse limit for $X$.

For finite-type stacks,~\textup{(\conditionref{itm:K2})} is established in~\cite[Theorem~B.17]{BSI} and extended to stacks locally of finite type in~\cite[Remark~B.21]{BSI}. If \(f\) is projective, then in Kresch's
finite-type setting, where the stacks have separated diagonal, the
pushforward \(f_*\) exists without any quotient-stratification hypothesis on \(Y\); see~\cite[\S~2.2]{Kre99}.

We give the definition of the map in~\textup{(\conditionref{itm:K3})} after the construction below.
\end{proof}

The definition of~{\rm~(\conditionref{itm:K3})} uses specialisation to the intrinsic
normal cone. We record the construction here, as we will use it
several times.

\begin{construction}[Specialisation to the normal cone for quasi-compact stacks]\label{con:deformation}
Let \(r\colon T'\to T\) be a morphism of Deligne--Mumford type
between quasi-compact, quasi-separated algebraic stacks locally of finite
type over \(k\). We construct a degree-preserving specialisation map
\[
    \sigma_{T'/T}\colon
    \CH_*(T;R)\longrightarrow\CH_*(\mathfrak C_{T'/T};R)\,.
\]

Let \(\mathfrak{D}_{T'/T}\) denote the deformation stack associated with \(r\), as in~\cite[Theorem~2.31]{Man12}. This extends the construction of~\cite[\S~5.1]{Kre99} for representable, locally separated
morphisms. See also~\cite[Theorem~1.5]{AP24}. There are natural
morphisms
\[
\begin{tikzcd}
    \mathfrak{D}_{T'/T} \arrow[r] \arrow[d,"p"'] & T \\
    \mathbb P^1 &
\end{tikzcd}
\]
with \(p\) flat. Choosing \(\infty\in\mathbb P^1\) as the special point,
we have
\[
    p^{-1}(\infty)\cong\mathfrak C_{T'/T}\,,
    \qquad
    \mathfrak{D}_{T'/T}\big|_{\mathbb P^1\setminus\{\infty\}}
    \cong T\times(\mathbb P^1\setminus\{\infty\})\,.
\]
By~\cite[\S~1.2 and Lemma~1.1]{Qu18}, \(\mathfrak{D}_{T'/T}\) is a
quasi-compact, quasi-separated algebraic stack.\footnote{\label{fn:deformation-stack}The warning in the proof of~\cite[Theorem~2.31]{Man12}
concerns the Laumon--Moret-Bailly convention, which requires the
diagonal of an algebraic stack to be separated. For a morphism of
Deligne--Mumford type, the diagonal of \(\mathfrak{D}_{T'/T}\) can fail to be separated.
As explained in~\cite[\S~5.1, footnote~1]{Kre99}, it is still
representable by algebraic spaces, quasi-compact, and locally
separated, and \(\mathfrak{D}_{T'/T}\) admits a smooth surjective atlas by a scheme.
Thus \(\mathfrak{D}_{T'/T}\) is algebraic under our convention. This fact has already been observed in~\cite[Remark~1.1.3]{LuWebb26}.} Let $j: \mathfrak C_{T'/T} \hookrightarrow \mathfrak{D}_{T'/T}$ be the inclusion, which is a Cartier divisor since $\mathfrak{D}_{T'/T} \to \mathbb{P}^1$ is flat and sits in a Cartesian square
    $$
    \begin{tikzcd}
	{\mathfrak C_{T'/T}} & \mathfrak{D}_{T'/T} \\
	{\{\infty\}} & {\mathbb P^1}
	\arrow["j", from=1-1, to=1-2]
	\arrow[from=1-1, to=2-1]
	\arrow[from=1-2, to=2-2]
	\arrow["i", from=2-1, to=2-2]
    \end{tikzcd}
    $$
    
    By~\cite[Proposition~2.3.6, Corollary~2.4.9]{Kre99}, there is a surjection
    $$
    \CH_{*+1}(\mathfrak{D}_{T'/T};R) \to \CH_{*+1}(\mathfrak{D}_{T'/T} \times_{\mathbb P^1}\mathbb A^1;R)= \CH_{*+1}(T \times \mathbb A^1;R) \cong \CH_*(T;R)\,.
    $$
    By Remark~\ref{rem:qs-hypothesis}, the same statement holds without assuming that the diagonal is separated. For any class $\xi \in \CH_*(T)$, let $\widetilde{\xi} \in \CH_{*+1}(\mathfrak{D}_{T'/T})$ be any inverse image of $\xi$ under the above surjection, and define
    $$
    \sigma_{T'/T} (\xi) = i^! (\widetilde{\xi}) \in \CH_*(\mathfrak C_{T'/T};R)\,.
    $$
    Here, $i^!$ denotes the Gysin pullback constructed in~\cite[\S~2.2]{Kre99}. The definition does not depend on the choice of $\widetilde{\xi}$, since the difference of any two lifts lies in the image of $j_* : \CH_{*}(\mathfrak C_{T'/T}) \to \CH_{*}(\mathfrak{D}_{T'/T})$ by~\cite[Proposition~2.3.6]{Kre99}, and by~\cite[\S~2.2]{Kre99}, we have
    $$
    i^!j_*(\alpha) = c_1(N_i)\cap \alpha=0\,.
    $$
\end{construction}

In order to construct specialisation to the normal cone in the case where $T$ and $T'$ are not quasi-compact, we will need some lemmas. Notice that the mere definition of the specialisation morphism $\sigma_{T'/T}$ relies heavily on the exactness of the excision sequence. As explained in~\S~\ref{sec: localization}, this fails for non-quasi-compact stacks. Nevertheless, we are able to define the specialisation to the normal cone in this context as well.

\begin{lemma}
\label{lem:specialization-flat}
Let \(r:T'\to T\) be a morphism of Deligne--Mumford type between
quasi-compact stacks. Let
\(q:S\to T\) be flat of pure relative dimension \(a\), with \(S\)
quasi-compact, and set \(S':=T'\times_T S\). Then, $S'$ is quasi-compact and there is a Cartesian
diagram
\[
\begin{tikzcd}
\mathfrak C_{S'/S} \arrow[r] \arrow[d,"q_{\mathfrak C}"'] &
S' \arrow[r] \arrow[d,"q'"'] &
S \arrow[d,"q"]\\
\mathfrak C_{T'/T} \arrow[r] &
T' \arrow[r] &
T .
\end{tikzcd}
\]
The specialisation maps satisfy
\begin{equation}\label{eq:specialization-flat}
    q_{\mathfrak C}^*\circ\sigma_{T'/T}
    =
    \sigma_{S'/S}\circ q^*
    \colon
    \CH_m(T;R)\longrightarrow\CH_{m+a}(\mathfrak C_{S'/S};R)\,.
\end{equation}
\end{lemma}

\begin{proof}
The stack $S'=T'\times_T S$ is of finite type over $k$. Indeed, the morphism
\[
    T'\times_T S\longrightarrow T'\times_k S
\]
is a base change of $\Delta_T$, which is quasi-compact and locally of finite type by assumption. Since $T'$ and $S$ are of finite type over $k$, the assertion follows. Thus
Construction~\ref{con:deformation} applies to $S'\to S$.
By~\cite[Proposition~1.2]{Qu18}, the deformation construction commutes with flat base change:
\[
    \mathfrak{D}_{S'/S}\cong \mathfrak{D}_{T'/T}\times_T S\,.
\]
Thus the induced morphism \(q_{\mathfrak D}:\mathfrak{D}_{S'/S} \longrightarrow \mathfrak{D}_{T'/T}\) is flat of pure relative dimension \(a\), restricts to \(q\times\operatorname{id}_{\mathbb A^1}\) on the open parts, and
restricts to \(q_{\mathfrak C}\) on the special fibres.

Let \(\alpha\in\CH_m(T)\), and choose a lift
\(\widetilde\alpha\in\CH_{m+1}(\mathfrak{D}_{T'/T})\) as in
Construction~\ref{con:deformation}. Then
\(q_{\mathfrak{D}}^*\widetilde\alpha\) is a lift of \(q^*\alpha\).
Writing \(i:\{\infty\}\hookrightarrow\mathbb P^1\), compatibility
of its refined Gysin pullback with flat pullback gives
\[
    q_{\mathfrak C}^*\sigma_{T'/T}(\alpha)
    =
    q_{\mathfrak C}^*i^!\widetilde\alpha=
    i^!q_{\mathfrak{D}}^*\widetilde\alpha=
    \sigma_{S'/S}(q^*\alpha)\,.
\]
See~\cite[\S~2.2 and Theorem~2.1.12(ix)]{Kre99} and
Remark~\ref{rem:qs-hypothesis} for the second equality.
\end{proof}

\begin{lemma}
\label{lem:specialization-opens}
Let \(r:T'\to T\) be as in
Lemma~\ref{lem:specialization-flat}. Let \(V\subseteq T'\) and
\(U\subseteq T\) be quasi-compact open substacks with
\(r(V)\subseteq U\). There is a canonical identification
\[
    \mathfrak C_{V/U}
    \cong
    \mathfrak C_{T'/T}\times_{T'}V\,,
\]
under which \(\mathfrak C_{V/U}\) is an open substack of
\(\mathfrak C_{T'/T}\). For every \(\alpha\in\CH_m(T;R)\), one has
\begin{equation}\label{eq:specialization-opens}
    \sigma_{T'/T}(\alpha)|_{\mathfrak C_{V/U}}
    =
    \sigma_{V/U}(\alpha|_U)\,.
\end{equation}
\end{lemma}

\begin{proof} Left to the reader.
\end{proof}

\begin{lemma}
\label{lem:specialization-cofinal}
Let \(r:T'\to T\) be a morphism of Deligne--Mumford type between
algebraic stacks (without any
quasi-compactness assumption). Let \(\mathcal I_r\) be the set of
pairs \((U,V)\), where \(U\subseteq T\) and \(V\subseteq T'\)
are quasi-compact open substacks with \(r(V)\subseteq U\),
ordered by inclusion in both coordinates.

Then \(\mathcal I_r\) is directed, and the open substacks
\[
    \mathfrak C_{V/U}
    \cong
    \left.\mathfrak C_{T'/T}\right|_V
    =
    \mathfrak C_{T'/T}\times_{T'}V
\]
are of finite type and cofinal among the finite-type open
substacks of \(\mathfrak C_{T'/T}\). Consequently, for every
\(m\in\mathbb Z\), we have a canonical isomorphism
\[
    \CH_m(\mathfrak C_{T'/T})
    \cong
    \varprojlim_{(U,V)\in\mathcal I_r}
        \CH_m(\mathfrak C_{V/U})\,.
\]
Moreover, if \(U_1\subseteq U_2\) and  \(V_1\subseteq V_2\), the diagram
\[
\begin{tikzcd}[column sep=large]
\CH_m(U_2)
    \arrow[r,"\sigma_{V_2/U_2}"]
    \arrow[d,"\mathrm{res}"'] &
\CH_m(\mathfrak C_{V_2/U_2})
    \arrow[d,"\mathrm{res}"]\\
\CH_m(U_1)
    \arrow[r,"\sigma_{V_1/U_1}"'] &
\CH_m(\mathfrak C_{V_1/U_1})
\end{tikzcd}
\]
commutes.
\end{lemma}

\begin{proof}
The first part is easy to check and the commutative diagram is Lemma~\ref{lem:specialization-opens}, applied to \(V_2\to U_2\) and the open substacks \(V_1\) and \(U_1\).
\end{proof}

\begin{construction}[Specialisation for locally finite-type stacks]
\label{con:deformation-general}
Let \(r:T'\to T\) be a morphism of Deligne--Mumford type between
quasi-separated algebraic stacks locally of finite type over \(k\).
For every \(m\in\mathbb Z\), we define a specialisation map
\[
    \sigma_{T'/T}:
    \CH_m(T;R)\longrightarrow\CH_m(\mathfrak C_{T'/T};R)
\]
as follows. For \(\alpha\in\CH_m(T;R)\) and every
\((U,V)\in\mathcal I_r\), prescribe
\begin{equation}\label{eq:specialization-limit}
    \sigma_{T'/T}(\alpha)|_{\mathfrak C_{V/U}}
    :=
    \sigma_{V/U}(\alpha|_U)\,,
\end{equation}
where the right-hand side is defined by
Construction~\ref{con:deformation}.
By Lemma~\ref{lem:specialization-cofinal}, these classes are
compatible with restriction and determine a unique element of
\(\CH_m(\mathfrak C_{T'/T};R)\). This defines a homomorphism, independently of all choices. 

\end{construction}

\begin{proof}[End of proof of Proposition~\ref{prop:operations}]

For~\textup{(\conditionref{itm:K3})}, let \(r\colon S'\to S\) be of
Deligne--Mumford type, equipped with a relative perfect
obstruction theory
\[
    \phi\colon E^\bullet\longrightarrow \LLb^{\bullet}_{S'/S}
\]
of rank \(-d\). Write \(b\colon T'\to S'\) for the projection
and put
\[
    \mathfrak E_r=h^1/h^0\bigl((E^\bullet)^\vee\bigr)\,,
    \qquad
    \mathfrak{E}_T=\mathfrak E_r\times_{S'}T'\,,
    \qquad
    \pi_T\colon \mathfrak{E}_T\to T'\,.
\]
Then \(\mathfrak E_r\) is a vector bundle stack of virtual
rank \(d\). The obstruction theory induces a closed immersion
\(\mathfrak C_{S'/S}\hookrightarrow\mathfrak E_r\)
by~\cite[\S~1.5]{Qu18}. Since the square defining \(T'\)
is Cartesian,~\cite[Proposition~1.2 and~\S~1.5]{Qu18}
gives a canonical closed immersion
\(\mathfrak C_{T'/T}\hookrightarrow b^*\mathfrak C_{S'/S}\). Composing these closed immersions gives
\[
    j_T\colon
    \mathfrak C_{T'/T}\hookrightarrow b^*\mathfrak C_{S'/S}
    \hookrightarrow \mathfrak{E}_T\,,
\]
where the second arrow is the pullback of the immersion induced
by \(\phi\).

Since \(v\colon T'\to T\) is again of Deligne--Mumford type,
Construction~\ref{con:deformation-general} gives the
specialisation map
\begin{equation}\label{eqn: specialization map}
    \sigma_T:=\sigma_{T'/T}\colon
    \CH_m(T)\longrightarrow\CH_m(\mathfrak C_{T'/T})\,.
\end{equation}
By vector-bundle-stack homotopy invariance~\cite[Proposition~4.3.2]{Kre99}, the hypothesis that \(T'\)
admits a stratification by global quotients gives an isomorphism
\[
    \pi_T^*\colon
    \CH_{m-d}(T')\xrightarrow{\sim}\CH_m(\mathfrak{E}_T)\,.
\]
Because the finite-type homotopy isomorphisms commute with open
restriction, homotopy invariance applies without assuming that \(T'\) is quasi-compact. 

With the obstruction theory \(\phi\) understood, we define
\begin{equation}\label{eq:gysin-construction}
    r_a^!
    :=(\pi_T^*)^{-1}\circ(j_T)_*\circ\sigma_T
    \colon\CH_m(T)\longrightarrow\CH_{m-d}(T')\,.
\end{equation}
The pushforward \((j_T)_*\) exists because \(j_T\) is a closed
immersion and hence projective.

If \(r\) is l.c.i., taking \(E^\bullet=\LLb^{\bullet}_{S'/S}\) and
\(\phi=\operatorname{id}\) gives \(\mathfrak E_r=\mathcal N_r\)
and recovers the refined l.c.i.\ pullback. If \(r\) is a regular
local immersion, the quotient-stratification hypothesis can be
omitted, even for an arbitrary choice of \(\phi\). Indeed, \(r\)
is unramified, so
\[
    h^0(E^\bullet)\cong h^0(\LLb^{\bullet}_{S'/S})=\Omega_{S'/S}=0\,.
\]
Since \(E^\bullet\) is perfect of amplitude contained in
\([-1,0]\), it follows that \(h^{-1}(E^\bullet)\) is locally
free and \(\mathfrak E_r\) is the ordinary vector bundle
associated with \(h^{-1}(E^\bullet)^\vee\). Hence
\(\pi_T^*\) is an isomorphism by ordinary vector-bundle
homotopy invariance~\cite[Corollary~2.4.9]{Kre99},
using the same inverse-limit argument.

\end{proof}

\subsection{Properties of Chow groups}\label{subsec:properties-Kresch}

We record some of the functoriality and compatibility properties of~\textup{(\conditionref{itm:K1})}--\textup{(\conditionref{itm:K3})}. All statements are understood whenever the indicated operations are defined and the required quotient-stratification hypotheses are satisfied. The cited
finite-type statements extend to locally finite-type stacks by
restriction to finite-type open substacks.

\begin{itemize}
\item Flat pullback is functorial: $(g\circ f)^*=f^*\circ g^*.$ See~\cite[\S~2.2 and Theorem~2.1.12]{Kre99}.

\item Proper pushforward is functorial: $(g\circ f)_*=g_*\circ f_*.$ See~\cite[Theorem~1.1 and Remark~B.21]{BSI}.

\item Refined Gysin pullbacks for regular local immersions and
l.c.i.\ morphisms are functorial, commute with one another, and
commute with flat pullback. See~\cite[Theorem~2.1.12(ix), (xi) and~\S~5.1]{Kre99}. 

\item For a flat
l.c.i.\ morphism, Gysin pullback agrees with flat pullback~\cite[\S~5.1]{Kre99}.

\item Virtual pullback commutes with flat pullback: $(q')^*\circ r_a^!=r_{a\circ q}^!\circ q^*.$
See~\cite[Proposition~3.11 and Theorem~4.1(ii)]{Man12}.

\item Virtual pullbacks are functorial for compatible obstruction
theories: $(g\circ f)^!=f^!\circ g^!.
$ See~\cite[Definition~4.5 and Theorem~4.8]{Man12}. They also commute
in the Cartesian situation of~\cite[Theorem~4.3]{Man12}.

\item Proper pushforward commutes with arbitrary flat base change by
Lemma~\ref{lem:flat-proper-push} below.

\item Proper pushforward commutes with refined virtual pullback by
Proposition~\ref{prop:pushforward-compatibilities} below.

\item The Chow groups \(\CH_*\) defined in~\eqref{eq:chow-limit} need not satisfy the excision sequence; see~\S~\ref{sec: localization}.

\end{itemize}

The first property we establish is compatibility with flat base
change. The situation of the following lemma in which \(g\) is also assumed to be
representable is treated in~\cite[Proposition~B.18]{BSI}.

\begin{lemma}[Flat base change]\label{lem:flat-proper-push}
Consider a Cartesian square
\[
\begin{tikzcd}
X' \arrow[r,"f'"] \arrow[d,"g'"'] & Y' \arrow[d,"g"] \\
X \arrow[r,"f"'] & Y.
\end{tikzcd}
\]
Suppose $Y$ and $Y'$ admit stratifications by global quotients,
$f$ is proper and representable, and $g$ is flat of relative
dimension $a$. No representability assumption on $g$ is needed. Then
\[
  g^*f_*=(f')_*(g')^*:
  \CH_m(X;R)\longrightarrow\CH_{m+a}(Y';R)\,.
\]
For $R=\mathbb Q$, the same assertion holds if $f$ is proper of
relative Deligne--Mumford type.
\end{lemma}

\begin{proof}
First assume that all stacks are of finite type. Let $\CH_m^f(X;R)$ denote
the restricted Chow group of~\cite[Definition~B.1]{BSI}. By~\cite[Proposition~B.16]{BSI}, the comparison maps
\[
  \iota_f:\CH_m^f(X;R)\xrightarrow{\sim}\CH_m(X;R)\,,\qquad
  \iota_{f'}:\CH_{m+a}^{f'}(X';R)
                    \xrightarrow{\sim}\CH_{m+a}(X';R)
\]
are isomorphisms under the stated hypotheses. Properties (i) and (iii)
preceding~\cite[Proposition~B.8]{BSI} give flat pullback on restricted
groups for arbitrary flat base change and its compatibility with
these comparison maps. A representative of $\CH_m^f(X;R)$ is given by a projective morphism
$\rho:P\to Y$, a vector bundle $E\to P$ of rank $e$, and a naïve
Chow class $\alpha\in\CH^\circ_{m+e}(E_X;R)$, where \(E_X=E\times_YX\). Proper pushforward is represented by
\[
    (f_E)_*\alpha\in\CH^\circ_{m+e}(E;R)\,,
\]
where $f_E:E_X\to E$ is the base change of $f$.

Pulling everything back to $Y'$ gives $E'=E\times_YY'$, $ E'_X=E_X\times_YY'$. Let
\[
    q:E'\to E\,,
    \qquad
    q_X:E'_X\to E_X\,,
    \qquad
    f_{E'}:E'_X\to E'
\]
be the induced morphisms. We claim that the following diagram commutes:
\begin{equation}\label{eq:naive-proper-flat}
\begin{tikzcd}[column sep=3em,row sep=2.5em,font=\small]
\CH^\circ_{m+e}(E_X;R)
  \arrow[r,"{(f_E)_*}"]
  \arrow[d,"{q_X^*}"']
&
\CH^\circ_{m+e}(E;R)
  \arrow[d,"{q^*}"]
\\
\CH^\circ_{m+e+a}(E'_X;R)
  \arrow[r,"{(f_{E'})_*}"']
&
\CH^\circ_{m+e+a}(E';R).
\end{tikzcd}
\end{equation}
Here $a$ is the relative dimension of the flat morphism
$Y'\to Y$.

It suffices first to verify~\eqref{eq:naive-proper-flat} on cycle groups. Choose a smooth
surjective presentation $t:T\to E$ and a smooth surjective
presentation
\[
  s:U\longrightarrow E'\times_E T\,.
\]
Writing $s=(\sigma,h)$ for its two components, all the induced maps
fit into the commutative diagram
\[
\begin{tikzcd}[
    row sep=2.3em,
    column sep=2.6em
]
Z_U
  \arrow[rr,"h_X"]
  \arrow[dd,"p_U"']
  \arrow[dr,"\sigma_X"]
&&
Z_T
  \arrow[dd,"p_T"]
  \arrow[dr,"t_X"]
\\
&
E'_X
  \arrow[rr,"q_X",crossing over]
  \arrow[dd,"f_{E'}"']
&&
E_X
  \arrow[dd,"f_E"]
\\
U
  \arrow[rr,"h"',crossing over]
  \arrow[dr,"\sigma"']
&&
T
  \arrow[dr,"t"']
\\
&
E'
  \arrow[rr,"q"']
&&
E .
\end{tikzcd}
\]
Here
\[
  Z_T=E_X\times_E T\,,
  \qquad
  Z_U=Z_T\times_TU
      \cong E'_X\times_{E'}U\,,
  \qquad
  q\circ\sigma=t\circ h\,.
\]
The morphism $\sigma$ is smooth and surjective. Moreover, $h$ is
flat because it is the composite
\[
  U\xrightarrow{s}E'\times_E T\longrightarrow T
\]
of a smooth morphism with the base change of the flat morphism
$q:E'\to E$.

Let \(\widetilde\alpha\in \mathsf Z_{m+e}(E_X;R)\) be a cycle representing $\alpha$. Since $f_E$ is representable,
$Z_T$ and $Z_U$ are algebraic spaces. We have
\begin{align*}
 \sigma^*q^*(f_E)_*\widetilde\alpha
 &=
 h^*t^*(f_E)_*\widetilde\alpha
 &&\text{since }q\circ\sigma=t\circ h
 \\
 &=
 h^*(p_T)_*t_X^*\widetilde\alpha
 &&\text{by smooth base change along the representable map }t
 \\
 &=
 (p_U)_*h_X^*t_X^*\widetilde\alpha
 &&\text{by proper--flat base change for algebraic spaces}
 \\
 &=
 (p_U)_*\sigma_X^*q_X^*\widetilde\alpha
 &&\text{since }t_X\circ h_X=q_X\circ\sigma_X
 \\
 &=
 \sigma^*(f_{E'})_*q_X^*\widetilde\alpha
 &&\text{by smooth base change along the representable map }\sigma\,.
\end{align*}
Thus
\(\sigma^*(
    q^*(f_E)_*\widetilde\alpha
    -
    (f_{E'})_*q_X^*\widetilde\alpha)=0
\). The pullback $\sigma^*$ is
injective on cycle groups. It follows that
\[
  q^*(f_E)_*\widetilde\alpha
  =
  (f_{E'})_*q_X^*\widetilde\alpha
  \qquad
  \text{in }\mathsf Z_{m+e+a}(E';R)\,.
\]
The equality descends to naïve Chow groups. This proves
the commutativity of~\eqref{eq:naive-proper-flat}. 

Now suppose that the stacks are only locally of finite type. Let
$V\subseteq Y'$ be a finite-type open substack. Choose a finite-type
open $U\subseteq Y$ containing the image of $V$, and set
\[
  X_U=X\times_YU\,,
  \qquad
  X'_V=X'\times_{Y'}V\,.
\]
Properness of $f$ implies that $X_U$ and $X'_V$ are of finite type.
Consider the Cartesian square
\[
\begin{tikzcd}[column sep=4.5em,row sep=3em]
X'_V
  \arrow[r,"g'_V"]
  \arrow[d,"f'_V"']
&
X_U
  \arrow[d,"f_U"]
\\
V
  \arrow[r,"g_V"']
&
U.
\end{tikzcd}
\]
For every $\beta\in\CH_m(X;R)$, we have
\begin{equation*}
  \left.(g^*f_*\beta)\right|_V
  =
  g_V^*(f_U)_*
  \left(\left.\beta\right|_{X_U}\right)
  =
  (f'_V)_*(g'_V)^*
  \left(\left.\beta\right|_{X_U}\right)
  =
  \left.((f')_*(g')^*\beta)\right|_V\,.
\end{equation*}
The first and third equalities use the definition of proper and representable pushforward between locally finite type stacks. The second uses the finite-type arbitrary-flat case proved above.

Since this equality holds on every finite-type open
$V\subseteq Y'$, it gives the desired equality in the inverse limit
defining $\CH_{m+a}(Y';R)$.

The same proof applies with $R=\mathbb Q$ when $f$ is proper and of
relative Deligne--Mumford type.
\end{proof}

The compatibility of proper pushforward with refined Gysin pullback
asserted in the next proposition is proved in~\cite[Proposition~B.18]{BSI} when \(r\) is a representable regular
local immersion. In the proof of~\cite[Lemma~C.4]{BSI}, the same
compatibility is used for a representable l.c.i.\ morphism, by
reference to Proposition~B.18, without an explicit proof of this
extension. We prove it here in the more general setting in which
\(r\) is of Deligne--Mumford type and is equipped with a relative
perfect obstruction theory. The l.c.i.\ case is recovered by taking
the canonical obstruction theory
$\LLb^{\bullet}_{S'/S}\to\LLb^{\bullet}_{S'/S}.$
\begin{proposition}[Proper pushforward and virtual pullback]
\label{prop:pushforward-compatibilities}
Suppose that the following squares are Cartesian:
\[
\begin{tikzcd}
X' \arrow[r,"f'"] \arrow[d] & Y' \arrow[r] \arrow[d] & S' \arrow[d,"r"] \\
X  \arrow[r,"f"']          & Y  \arrow[r,"a"']       & S .
\end{tikzcd}
\]
Let \(r\colon S'\to S\) be of Deligne--Mumford type, equipped with a
relative perfect obstruction theory
\(\phi\colon E^\bullet\to \LLb^{\bullet}_{S'/S}\) of virtual rank \(-d\).
Write \(r_a^!\) and \(r_{a\circ f}^!\) for the virtual pullbacks associated with this same obstruction theory.
Assume that \(Y\) admits a stratification by global
quotients and that \(f\) is proper and representable. Then
\begin{equation}\label{eq:proper-gysin}
    r_a^!\circ f_*=(f')_*\circ r_{a\circ f}^!
    \colon \CH_m(X;R)\longrightarrow\CH_{m-d}(Y';R)\,.
\end{equation}
For \(R=\mathbb Q\), the same formula holds when \(f\) is proper and
of relative Deligne--Mumford type.
\end{proposition}

The stacks \(Y'\), \(X\), and \(X'\) admit quotient stratifications
because \(Y'\to Y\), \(X\to Y\), and \(X'\to Y'\) are of
Deligne--Mumford type. Let \(\mathfrak D_{Y'/Y},\mathfrak D_{X'/X}\) denote the corresponding deformation stacks over
\(\mathbb P^1\), with special fibres over \(\infty \).
Set \(E_Y=\mathfrak E_r|_{Y'}\) and \(E_X=\mathfrak E_r|_{X'}\).
The obstruction theory and base change of intrinsic normal cones give
closed immersions
\[
    j_Y\colon \mathfrak{C}_{Y'/Y}\hookrightarrow E_Y\,,\qquad
    j_X\colon \mathfrak{C}_{X'/X}\hookrightarrow E_X
\]
by~\cite[Propositions~2.26 and~3.11]{Man12}.

\begin{lemma}\label{lem:intr-normal-is-SGQ}
In the setting of Proposition~\ref{prop:pushforward-compatibilities},
the Cartesian square induces morphisms
\[
    F_\mathfrak{D}\colon \mathfrak{D}_{X'/X}\longrightarrow \mathfrak{D}_{Y'/Y}\,,\qquad
    F_\mathfrak{C}\colon \mathfrak{C}_{X'/X}\longrightarrow \mathfrak{C}_{Y'/Y}\,,
\]
where \(F_\mathfrak{C}\) is the restriction of \(F_\mathfrak{D}\) to the special fibre.
If \(f\) is proper and representable, then \(F_\mathfrak{D}\) and \(F_\mathfrak{C}\) are
proper and representable. If \(f\) is proper and of relative
Deligne--Mumford type, then \(F_\mathfrak{D}\) and \(F_\mathfrak{C}\) are proper and of
relative Deligne--Mumford type. Moreover, \(\mathfrak{D}_{Y'/Y}\) admits a quotient
stratification.
\end{lemma}

\begin{proof}
See~\cite[Proposition~2.26 and Theorem~2.31]{Man12},~\cite[Proposition~1.2]{Qu18} for the first two assertions. For the final assertion, observe that
\(\mathfrak D_{Y'/Y}\) is the union of
\begin{equation}\label{eq:deformation-open-closed}
    \mathfrak{D}_{Y'/Y}\setminus \mathfrak{C}_{Y'/Y}\simeq Y\times\mathbb A^1\,,
    \qquad (\mathfrak{D}_{Y'/Y})_\infty\simeq \mathfrak{C}_{Y'/Y} \,.
\end{equation}
The first piece is stratified by global quotients because $Y$ is, and the second one is also stratified by global quotients by Lemma~\ref{lem:normal-cone-sgq}. The lemma follows.
\end{proof}

\begin{lemma}[Proper pushforward commutes with specialisation]
\label{lem:specialization-proper}
In the setting of Proposition~\ref{prop:pushforward-compatibilities},
let \(\sigma_X\colon\CH_m(X;R)\to\CH_m(\mathfrak{C}_{X'/X};R)\) and
\(\sigma_Y\colon\CH_m(Y;R)\to\CH_m(\mathfrak{C}_{Y'/Y};R)\) be the specialisations
to the normal cone. Then
\begin{equation}\label{eq:specialization-proper}
    \sigma_Y\circ f_*=(F_\mathfrak{C})_*\circ\sigma_X
    \colon\CH_m(X;R)\longrightarrow\CH_m(\mathfrak{C}_{Y'/Y};R)\,.
\end{equation}
\end{lemma}

\begin{proof}
By Construction~\ref{con:deformation} and Lemma~\ref{lem:flat-proper-push}, we can assume that $Y$ is quasi-compact. Because $X \to Y$ is proper, $X$ is also automatically finite-type. For \(Z=X,Y\), let
\(o_Z\colon Z\times\mathbb A^1\hookrightarrow \mathfrak{D}_{Z'/Z}\) be the open
immersion, \(p_Z\colon Z\times\mathbb A^1   \to Z\) the projection, and
\(s_Z\colon \mathfrak{C}_{Z'/Z}\hookrightarrow \mathfrak{D}_{Z'/Z}\) the special-fibre Cartier
immersion. Given \(\alpha\in\CH_m(X;R)\), choose
\(\widetilde\alpha\in\CH_{m+1}(\mathfrak D_{X'/X};R)\) such that
\(o_X^*\widetilde\alpha=p_X^*\alpha\). By
Lemma~\ref{lem:intr-normal-is-SGQ}, the proper pushforward
\((F_\mathfrak{D})_*\) is defined. On the open part, \(F_\mathfrak{D}\) restricts to
\(f\times\operatorname{id}_{\mathbb A^1}\). Proper--flat compatibility
for \(o_Y\) and \(p_Y\) therefore gives
\[
    o_Y^*(F_\mathfrak{D})_*\widetilde\alpha
    =(f\times\operatorname{id}_{\mathbb A^1})_*p_X^*\alpha
    =p_Y^*f_*\alpha \,.
\]
Thus \((F_\mathfrak{D})_*\widetilde\alpha\) is a lift defining
\(\sigma_Y(f_*\alpha)\). Applying~\cite[Proposition~B.18]{BSI} to this regular immersion gives
\[
    \sigma_Y(f_*\alpha)
    =s_Y^!(F_\mathfrak{D})_*\widetilde\alpha
    =(F_\mathfrak{C})_*s_X^!\widetilde\alpha
    =(F_\mathfrak{C})_*\sigma_X(\alpha)\,.
\]
\end{proof}

\begin{proof}[Proof of Proposition~\ref{prop:pushforward-compatibilities}]
Let
\(\pi_Y\colon E_Y\to Y'\) and \(\pi_X\colon E_X\to X'\) be the
projections, and let \(F_E\colon E_X\to E_Y\) be induced by \(f'\).
Since \(E_X=E_Y\times_{Y'}X'\) and \(\pi_Y\) is flat of relative
dimension \(d\), Lemma~\ref{lem:flat-proper-push} gives
\[
    \pi_Y^*\circ(f')_*=(F_E)_*\circ\pi_X^* \,.
\]
The two flat pullbacks are isomorphisms by vector-bundle-stack
homotopy invariance~\cite[Proposition~4.3.2]{Kre99}. The extension to the case of locally finite type stacks is immediate. Hence
\begin{equation}\label{eq:homotopy-proper}
    (\pi_Y^*)^{-1}\circ(F_E)_*
    =(f')_*\circ(\pi_X^*)^{-1}\,.
\end{equation}
The cone immersions satisfy \(F_E\circ j_X=j_Y\circ F_\mathfrak{C}\).
Functoriality of proper pushforward therefore gives
\begin{equation}\label{eq:cone-embedding-proper}
    (j_Y)_*\circ(F_\mathfrak{C})_*=(F_E)_*\circ(j_X)_* \,.
\end{equation}
Applying~\eqref{eq:gysin-construction} to both \(r_a^!\) and
\(r_{a\circ f}^!\) with the same obstruction theory \(\phi\),
we obtain
\begin{alignat*}{2}
    r_a^!\circ f_*
    &= (\pi_Y^*)^{-1}\circ(j_Y)_*\circ\sigma_Y\circ f_*
    &\quad& \text{by~\eqref{eq:gysin-construction} for \(a\)\,,}
    \\
    &= (\pi_Y^*)^{-1}\circ(j_Y)_*\circ(F_\mathfrak{C})_*\circ\sigma_X
    && \text{by proper compatibility of specialisation,~\eqref{eq:specialization-proper}\,,}
    \\
    &= (\pi_Y^*)^{-1}\circ(F_E)_*\circ(j_X)_*\circ\sigma_X
    && \text{by functoriality of pushforward,~\eqref{eq:cone-embedding-proper}\,,}
    \\
    &= (f')_*\circ(\pi_X^*)^{-1}\circ(j_X)_*\circ\sigma_X
    && \text{by proper--flat compatibility,~\eqref{eq:homotopy-proper}\,,}
    \\
    &= (f')_*\circ r_{a\circ f}^!
    && \text{by~\eqref{eq:gysin-construction} for \(a\circ f\)\,.}
\end{alignat*}
\end{proof}

\subsubsection{Failure of the excision sequence}\label{sec: localization}

Let \(X\) be an algebraic stack satisfying our standing hypotheses, let \(j:U\hookrightarrow X\) be an open immersion, and let \(i:Z\hookrightarrow X\) be its reduced closed complement.
There is a natural complex
\[
    \CH_m(Z;R)\xrightarrow{i_*}\CH_m(X;R)
    \xrightarrow{j^*}\CH_m(U;R)\longrightarrow0\,.
\]
As the following example shows, this complex need not be exact in the
middle with integral coefficients. We do not know whether \(j^*\) is
surjective under our standing hypotheses alone. Surjectivity of \(j^*\)
holds if \(X\) admits a countable exhaustion by finite type open
substacks; see~\cite[Lemma~A.3 and Proposition~A.5]{BSI}. If \(X\) admits such an exhaustion and the connected components of \(U\) are quotient stacks, then the complex is also exact in the middle; see~\cite[Proposition~A.5]{BSI}.

\begin{example}[Failure of middle exactness]
\label{ex:localization-middle}
For \(n\geq0\), set
\[
    k_n=\mathbb Q(2^{1/2^n})\,,
    \qquad C_n=\mathbb P^1_{k_n}\,.
\]
Then \(k_0=\mathbb Q\) and \([k_{n+1}:k_n]=2\).
Let \(a_n=\infty\in C_n\), and let \(b_n\in C_n\) be the degree-two closed point defined on the standard affine chart by
\[
    t^2-2^{1/2^n}=0\,.
\]
Its residue field is \(k_{n+1}\), so we can identify \(b_n\)
with \(a_{n+1}\).

Form the finite chains
\[
    Y_n=C_0\cup\cdots\cup C_n
\]
using these identifications. These pushouts exist as separated
schemes of finite type over \(\mathbb Q\);
see~\cite[\href{https://stacks.math.columbia.edu/tag/0E35}{Tag~0E35}]{Stacks}. Set
\(
    X_n=Y_n\setminus\{b_n\}
\). The natural maps \(X_n\to X_{n+1}\) are open immersions.
Their increasing union \(X=\bigcup_{n\geq0}X_n\) is therefore
a separated scheme locally of finite type over \(\mathbb Q\).
Set
\[
    Z=\{a_0\}\cong\operatorname{Spec}\mathbb Q\,,
    \qquad U=X\setminus Z\,,
    \qquad U_n=U\cap X_n\,.
\]

We compute the Chow groups with integral coefficients.
Write \( e_i:=[a_i]\in\CH_0(X_n;\mathbb Z).\) On each complete component \(C_i\), for \(i<n\), rational equivalence gives
\(
    e_{i+1}=[b_i]=2e_i
\). On the last component \(C_n\setminus\{b_n\}\), deleting the
degree-two point gives the relation \(2e_n=0\). All zero-cycle classes are generated by the \(e_i\), and all rational
equivalences arise from rational functions on the irreducible
components. Hence
\[
    \CH_0(X_n;\mathbb Z)
    =
    \frac{\bigoplus_{i=0}^n\mathbb Z e_i}
    {\langle e_{i+1}-2e_i\ (0\leq i<n),\,2e_n\rangle}
    \cong\mathbb Z/2^{n+1}\mathbb Z\,,
\]
with generator \(e_0\). The restriction maps
\(\CH_0(X_{n+1};\mathbb Z)\to\CH_0(X_n;\mathbb Z)\)
are the usual reduction maps.

The pushforward
\(\CH_0(Z;\mathbb Z)\to\CH_0(X_n;\mathbb Z)\)
is surjective. By excision,
\(
    \CH_0(U_n;\mathbb Z)=0
\).
Taking inverse limits, we obtain
\[
    \CH_0(Z;\mathbb Z)=\mathbb Z\,,
    \qquad
    \CH_0(X;\mathbb Z)=\mathbb Z_2\,,
    \qquad
    \CH_0(U;\mathbb Z)=0\,.
\]
This example establishes failure only with integral coefficients.
\end{example}

\section{Operational Chow groups}\label{sec:OP}

\begin{notation}
Let
\[
    \mathsf A\in
    \{\mathsf{OP},\mathsf{rep},\algsp,\mathsf{op}\}\,.
\]
An \(\mathsf A\)-\emph{test morphism} to \(Y\) is a morphism
\(u\colon T\to Y\), where \(T\) is stratified by global quotient
stacks, subject to the following additional condition:
\[
\begin{array}{c|l}
\mathsf A & \text{additional condition}\\
\hline
\mathsf{OP}      & T \text{ is an algebraic stack}\,,\\
\mathsf{rep}     & u\colon T\to Y \text{ is representable}\,,\\
\algsp & T \text{ is an algebraic space}\,,\\
\mathsf{op}      & T \text{ is a scheme}\,.
\end{array}
\]
\end{notation}

We next define operational Chow groups following Fulton but considering all four options above as possible test morphisms.

\begin{definition}[Operational bivariant Chow classes]
\label{def:operational-bivariant-chow}
Let $X$ and $Y$ be two algebraic stacks, locally of finite type over a field, and let $R$ be a coefficient ring. Consider a morphism $f\colon X\to Y$ that can be stratified by global quotients and an $\mathsf{A}$-test morphism $u\colon T\to Y$. By the hypotheses on $f$ and~(\conditionref{itm:SGQ1}),~(\conditionref{itm:SGQ3}), the fibre product $X_T = X\times_Y T$ is also stratified by global quotient stacks.

An $\mathsf{A}$-operational bivariant Chow class of degree $p$ for $f$ is a collection of homomorphisms
\[
    \theta_u = \theta_{T\to Y}\colon
    \CH_k(T;R)\longrightarrow
    \CH_{k-p}(X_T;R)\,,
    \qquad
    X_T:=X\times_YT\,,
\]
for every $\mathsf{A}$-test morphism $u\colon T\to Y$ and every integer $k$, satisfying
the following compatibilities.

Suppose that $T \to Y$ and $T' \to Y$ are $\mathsf{A}$-test morphisms, and let $v\colon T'\to T$ be a morphism over $Y$. These morphisms fit into the commutative diagram
\[
\begin{tikzcd}[column sep=large,row sep=large]
 {X_{T'}}
 \arrow[r,"\widetilde v"]
 \arrow[d,"f_{T'}"']
 \arrow[rr,bend left=18]
 \arrow[dr,phantom,very near start,"\lrcorner"]
 &
 {X_T}
 \arrow[r]
 \arrow[d,"f_T"']
 \arrow[dr,phantom,very near start,"\lrcorner"]
 &
 X
 \arrow[d,"f"]
 \\
 T'
 \arrow[r,"v"']
 \arrow[rr,bend right=18]
 &
 T
 \arrow[r]
 &
 Y .
\end{tikzcd}
\]

\begin{enumerate}
\renewcommand{\theenumi}{C\arabic{enumi}}
\renewcommand{\labelenumi}{\textup{(\theenumi)}}
    \item\conditionlabel{itm:C1} If $v$ is proper and representable, then
    \[
        \theta_{T\to Y}(v_*\xi)
        =
        \widetilde v_*\theta_{T'\to Y}(\xi)
        \qquad
        \text{for every }\xi\in\CH_*(T';R)\,.
    \]

    \item\conditionlabel{itm:C2} If $v$ is flat of pure relative dimension, then
    \[
        \theta_{T'\to Y}(v^*\xi)
        =
        \widetilde v^*\theta_{T\to Y}(\xi)
        \qquad
        \text{for every }\xi\in\CH_*(T;R)\,.
    \]

    \item\conditionlabel{itm:C3} Suppose that there is a Cartesian diagram
    $$
    \begin{tikzcd}
	{X_{T'}} & {X_T} \\
	{T'} & T \\
	{\{0\}} & \mathbb A^1
	\arrow["{\widetilde{v}}", from=1-1, to=1-2]
	\arrow[from=1-1, to=2-1]
	\arrow[from=1-2, to=2-2]
	\arrow["v", from=2-1, to=2-2]
	\arrow[from=2-1, to=3-1]
	\arrow[from=2-2, to=3-2]
	\arrow["r"', from=3-1, to=3-2]
    \end{tikzcd}
    $$
    We require that
    \[
        \theta_{T'\to Y}(r^!\xi)
        =
         r^!\theta_{T\to Y}(\xi)
        \qquad
        \text{for every }\xi\in\CH_*(T;R)\,.
    \]
\end{enumerate}

The group of degree-$p$ $\mathsf{A}$-operational bivariant Chow classes for $f$ is
denoted
\[
    \CH^p_{\mathsf{A}}(X\xrightarrow{f}Y;R)\,.
\]
For the identity morphism we write $\CH^p_{\mathsf{A}}(X;R)
    :=
    \CH^p_{\mathsf{A}}
    (X\xrightarrow{\operatorname{id}_X}X;R)$.
By Lemmas~\ref{lem:extra-C3} and~\ref{lem:finite-infinite} below, the group $\CH^p_{\mathsf{OP}}(X)$ agrees with the $p$-th operational Chow group defined
in~\cite[Definition~C.1]{BSI}.
\end{definition}

Note that there are obvious restriction morphisms
\begin{equation}\label{eqn: restriction-maps}
\CH^*_{\OP}(X \to Y;R) \to \CH^*_{\rep}(X \to Y;R) \to \CH^*_{\algsp}(X \to Y;R) \to \CH^*_{\op}(X \to Y;R)\,.
\end{equation}
These maps will be studied in~\S~\ref{sec:tests}.

\begin{lemma}\label{lem:comp-specialization}
    Let $\mathsf{A} \in \{\OP,\rep,\algsp , \op \}$, let $\theta \in \CH^*_{\mathsf{A}}(X\to Y)$ be any bivariant class, and let $T' \stackrel{r}\to T\to Y$ be any pair of $\aA$-test stacks. Assume that $r$ is of Deligne--Mumford type if $\mathsf A=\OP$, a local immersion if $\mathsf A\in\{\rep,\algsp\}$, and an immersion if $\mathsf A=\op$. Then 
    $$
    \alpha_* \circ \sigma_{X_{T'}/X_T}\circ \theta_{T\to Y} = \theta_{\mathfrak C_{T'/T}\to Y}\circ \sigma_{T'/T} : \CH_m(T;R) \to \CH_{m-*}(\mathfrak C_{T'/T}\times_{T'}X_{T'};R)\,,
    $$
    where $\alpha : \mathfrak C_{X_{T'}/X_T} \to \mathfrak C_{T'/T}\times_{T'}X_{T'}$ is the closed immersion from~\cite[Proposition~2.26]{Man12}, see also~\cite[Proposition~1.2]{Qu18}.
\end{lemma}

As will be clear from the proof, the hypotheses on \(r\) ensure that
\(\mathfrak D_{T'/T}\to Y\) and \(\mathfrak C_{T'/T}\to Y\)
are again \(\mathsf A\)-test morphisms.
\begin{proof}
We may assume that $\theta$ has degree $p$. Assume first that
$X$, $T$, and $T'$ are of finite type. Since $Y$ is
quasi-separated, $f:X\to Y$ is quasi-compact~\cite[\href{https://stacks.math.columbia.edu/tag/075S}{Tag~075S}]{Stacks}. Hence $X_T$ and $X_{T'}$ are also
of finite type. Let $\mathfrak{D}_{T'/T}$ and $ \mathfrak{D}_{X_{T'}/X_T}$ be the deformation spaces of $T'\to T$ and $X_{T'}\to X_T$, respectively. By~\cite[Proposition~1.2]{Qu18}, there is a closed
immersion
\[
    h: \mathfrak{D}_{X_{T'}/X_T}\hookrightarrow \mathfrak{D}_{T'/T}\times_T X_T
\]
which restricts to the identity on $X_T\times\mathbb A^1$ and
to $\alpha$ on the fibre over $\infty$. In particular, the diagram
\[
\begin{tikzcd}
	{\mathfrak C_{X_{T'}/X_T}} & {\mathfrak C_{T'/T}\times_{T'}X_{T'}} & {\{\infty\}} \\
	\mathfrak{D}_{X_{T'}/X_T} & {\mathfrak{D}_{T'/T} \times_T X_T} & {\mathbb P^1}
	\arrow["\alpha", from=1-1, to=1-2]
	\arrow[hook, from=1-1, to=2-1]
	\arrow[from=1-2, to=1-3]
	\arrow["{j_X}", hook, from=1-2, to=2-2]
	\arrow["i", hook, from=1-3, to=2-3]
	\arrow["h", hook, from=2-1, to=2-2]
	\arrow[from=2-2, to=2-3]
\end{tikzcd}
\]
is Cartesian.  We verify that \(\mathfrak D_{T'/T}\to Y\) and
\(\mathfrak C_{T'/T}\to Y\) are \(\mathsf A\)-test morphisms.
First, \(\mathfrak C_{T'/T}\to T'\) is stratified by global
quotients by Lemma~\ref{lem:normal-cone-sgq}. Since \(T'\) is
stratified by global quotients, so is \(\mathfrak C_{T'/T}\),
by~\textup{(\conditionref{itm:SGQ3})}. The deformation stack
\(\mathfrak D_{T'/T}\) is the union of this closed fibre and
the open substack \(T\times\mathbb A^1\). Its geometric
stabilizers are therefore affine, so it also admits a
stratification by global quotients, by
Lemma~\ref{lem:sgq-characterization}. This proves the assertion
when \(\mathsf A=\OP\).

If \(\mathsf A=\op\), we assume that \(r\) is an immersion. In this case, \(\mathfrak D_{T'/T}\) is a scheme.
Indeed, when \(r\) is a closed immersion, the deformation space is the complement of the strict transform of
\(T\times\{\infty\}\) in
\[
    \operatorname{Bl}_{T'\times\{\infty\}}
        (T\times\mathbb P^1);
\]
see~\cite[\href{https://stacks.math.columbia.edu/tag/0FBG}{Tag~0FBG}]{Stacks}. For a locally closed immersion,
choose an open subscheme \(T^\circ\subseteq T\) in which
\(T'\) is closed. Then
\[
    \mathfrak D_{T'/T}
    \cong
    \mathfrak D_{T'/T^\circ}
    \mathop{\cup}_{T^\circ\times\mathbb A^1}
    (T\times\mathbb A^1)\,,
\]
which is a scheme by gluing along open subschemes.
The cone \(\mathfrak C_{T'/T}\) is also a scheme, since it is
affine over the scheme \(T'\). Thus both morphisms are \(\mathsf A\)-test morphisms. 

For the remaining cases, \(r\) is a local immersion. Consequently, \(\mathfrak C_{T'/T}\) is the ordinary normal cone,
and its projection to \(T'\) is affine. Moreover, \(\mathfrak D_{T'/T}\to T\) is representable by algebraic spaces.
Indeed, after a smooth scheme cover of \(T\), the deformation
construction for local immersions is obtained from deformation
spaces of closed immersions by an étale equivalence relation;
see~\cite[\S~3.1]{Kre99} and~\cite[\S~1.2]{Qu18}.

If \(\mathsf A=\rep\), the composites
\[
    \mathfrak D_{T'/T}\longrightarrow T\longrightarrow Y\,,
    \qquad
    \mathfrak C_{T'/T}\longrightarrow T'\longrightarrow Y
\]
are therefore representable. If \(\mathsf A=\algsp\), both
sources are algebraic spaces. Thus both morphisms are \(\mathsf A\)-test morphisms in every case.

Let $\xi\in\CH_m(T)$. Choose
$\widetilde\xi\in\CH_{m+1}(\mathfrak{D}_{T'/T})$ restricting to the flat pullback
of $\xi$ on $T\times\mathbb A^1$. Compatibility with flat pullback~(\conditionref{itm:C2}) shows that
\[
    \theta_{\mathfrak{D}_{T'/T}\to Y}(\widetilde\xi)
    \in\CH_{m+1-p}(\mathfrak{D}_{T'/T}\times_T X_T)
\]
restricts on $X_T\times\mathbb A^1$ to the flat pullback of
$\theta_{T\to Y}(\xi)$. By the excision sequence on $\mathfrak{D}_{X_{T'}/X_T}$~\cite[Proposition~2.3.6]{Kre99}, we can choose
$\widetilde\eta\in\CH_{m+1-p}(\mathfrak{D}_{X_{T'}/X_T})$ restricting to the flat pullback of $\theta_{T\to Y}(\xi)$. From the definition of the specialisation to the normal cone, we have
\[
    i^!\widetilde\eta
    =
    \sigma_{X_{T'}/X_T}
       \bigl(\theta_{T\to Y}(\xi)\bigr)\,.
\]
Because $h$ is the identity over $\mathbb A^1$, the classes
$\theta_{\mathfrak{D}_{T'/T}\to Y}(\widetilde\xi)$ and $h_*\widetilde\eta$
have equal restrictions to $X_T\times\mathbb A^1$.
By the excision sequence~\cite[Proposition~2.3.6]{Kre99},
\[
    \theta_{\mathfrak{D}_{T'/T}\to Y}(\widetilde\xi)-h_*\widetilde\eta
    =(j_X)_*\beta
\]
for some
$\beta\in
\CH_{m+1-p}(\mathfrak C_{T'/T}\times_{T'}X_{T'})$.
The normal line of $i$ is trivial, so $i^!(j_X)_*\beta=0$ and 
$i^!\theta_{\mathfrak D_{T'/T}\to Y}(\widetilde\xi)
    =i^!h_*\widetilde\eta$. 

Using~(\conditionref{itm:C3}), and then compatibility of refined Gysin maps with
the projective pushforward $h_*$, we obtain
\begin{equation*}
\theta_{\mathfrak C_{T'/T}\to Y}
    \bigl(\sigma_{T'/T}(\xi)\bigr)
=
\theta_{\mathfrak C_{T'/T}\to Y}
    \bigl(i^!\widetilde\xi\bigr)
=
i^!\theta_{\mathfrak{D}_{T'/T}\to Y}(\widetilde\xi)
=
i^!h_*\widetilde\eta
=
\alpha_*i^!\widetilde\eta
=
\alpha_*\sigma_{X_{T'}/X_T}
    \bigl(\theta_{T\to Y}(\xi)\bigr)\,.
\end{equation*}
Here~(\conditionref{itm:C3}) applies after restricting to an affine neighbourhood of $\infty$ in $\mathbb P^1$, using~(\conditionref{itm:C2}) for the open restriction.

We now remove the quasi-compactness assumptions. Choose
quasi-compact opens \(W\subseteq X\), \(U\subseteq T\), and
\(V\subseteq T'\) such that \(r(V)\subseteq U\), and let
\(\theta^W\in\CH^p_{\mathsf A}(W\to Y)\) be obtained from
\(\theta\) by open restriction on \(X\).
Applying the finite-type case to \(\theta^W\), \(V\to U\),
and \(\xi|_U\) proves the desired equality after restriction to
\[
    \mathfrak C_{V/U}\times_Y W
    \subseteq
    \mathfrak C_{T'/T}\times_{T'}X_{T'}\,.
\]
Indeed, this follows from~\textup{(\conditionref{itm:C2})} and compatibility of
specialisation and proper pushforward with open restriction.

These finite-type opens are cofinal: any finite-type open of
the target has quasi-compact images in \(X\) and \(T'\),
contained in suitable \(W\) and \(V\), and we can then choose
\(U\) containing \(r(V)\). The equality therefore holds in
the inverse limit by Lemma~\ref{lem:any-directed-system}.
\end{proof}
\begin{lemma}\label{lem:extra-C3}
Consider a diagram
$$
\begin{tikzcd}
	{X_{T'}} & {X_T} & X \\
	{T'} & T & Y \\
	{S'} & S
	\arrow[from=1-1, to=1-2]
	\arrow[from=1-1, to=2-1]
	\arrow[from=1-2, to=1-3]
	\arrow[from=1-2, to=2-2]
	\arrow["f", from=1-3, to=2-3]
	\arrow["v", from=2-1, to=2-2]
	\arrow[from=2-1, to=3-1]
	\arrow["u", from=2-2, to=2-3]
	\arrow[from=2-2, to=3-2]
	\arrow["r", from=3-1, to=3-2]
\end{tikzcd}
$$
with Cartesian squares, where $f$ is stratified by global quotients, $u$ and $u \circ v$ are $\mathsf{A}$-test morphisms. Assume that \(r\) is of Deligne--Mumford type if
\(\mathsf A=\OP\), a local immersion if $\aA \in \{ \rep, \algsp\}$ and an immersion if $\aA= \op$. Suppose that
\(r\) is equipped with a relative perfect obstruction theory
\(\phi\colon E^\bullet\to \LLb^{\bullet}_{S'/S}\) (for instance, l.c.i. morphisms of constant virtual dimension have a natural perfect obstruction theory).  Let $\theta \in \CH^{p}_{\aA}(X\stackrel{f}\to Y;R)$ be a bivariant class. Then
\begin{equation}\label{eq:compatibility}
\theta_{T'\to Y} \circ r^! =r^! \circ \theta_{T\to Y} : \CH_{*}(T;R) \to \CH_{*+\mathrm{vdim}(r)-p}(X_{T'};R)\,.
\end{equation}
\end{lemma}
\begin{proof}
    By~\cite[\S~1.5]{Qu18}, the perfect obstruction theory induces a closed immersion
    \[
        \mathfrak C_{S'/S}\hookrightarrow
    \mathcal E=h^1/h^0((E^\bullet)^\vee)\,.
    \]
    The morphism $\mathfrak C_{T'/T}\to Y$ is an    $\mathsf A$-test morphism by the proof of Lemma~\ref{lem:comp-specialization}. The same holds for $\mathcal E\times_{S'}T'\to Y$: for $\mathsf A=\OP$, this follows because a vector bundle stack over $T'$ is stratified by global quotients. Otherwise, $r$ is a local immersion, so $h^0(E^\bullet)=\Omega_{S'/S}=0$. Thus $\mathcal E$ is the ordinary vector bundle associated with the locally free sheaf $h^{-1}(E^\bullet)^\vee$, which ensures that $\mathcal E\times_{S'}T'\to Y$ is an $\mathsf A$-test morphism.

    We have the following diagram with Cartesian squares.
    $$
    \begin{tikzcd}
	{\mathfrak C_{X_{T'}/X_T}} & {\mathfrak C_{T'/T}\times_{T'}X_{T'}} & {\mathcal E \times_{S'}X_{T'}} & {X_{T'}} & X \\
	& {\mathfrak C_{T'/T}} & {\mathcal E\times_{S'}{T'}} & {T'} & Y
	\arrow["\alpha", from=1-1, to=1-2]
	\arrow["{i_T'}", hook, from=1-2, to=1-3]
	\arrow[from=1-2, to=2-2]
	\arrow["{\pi_X}", from=1-3, to=1-4]
	\arrow[from=1-3, to=2-3]
	\arrow[from=1-4, to=1-5]
	\arrow[from=1-4, to=2-4]
	\arrow[from=1-5, to=2-5]
	\arrow["{i_T}", hook, from=2-2, to=2-3]
	\arrow["\pi", from=2-3, to=2-4]
	\arrow[from=2-4, to=2-5]
\end{tikzcd}
    $$
    The morphisms $\alpha$, $i_T$ and $i_{T}'$ are closed immersions by~\cite[Proposition~1.2]{Qu18}, and $\pi$, $\pi_X$ are vector bundle stacks, and in fact vector bundles when $r$ is a local immersion. Let $i_{X_T} = i_T' \circ \alpha$. The virtual pullbacks are the operations $r^! : \CH_{*}(T)\to \CH_*(T')$ and $r^! : \CH_{*}(X_T)\to \CH_*(X_{T'})$ characterised by
    $$
    \pi^*(r^!(\xi)) = (i_T)_*(\sigma_{T'/T}(\xi))\,, \quad \pi_X^*(r^!(\zeta)) = (i_{X_T})_*(\sigma_{X_{T'}/X_T}(\zeta))\,.
    $$

    By Lemma~\ref{lem:comp-specialization} and compatibility of $\theta$ with proper pushforward and flat pullback, we have
    \begin{align*}
    \pi_X^*(r^!(\theta_{T\to Y}(\xi)))
    &=(i_{X_T})_*\big(\sigma_{X_{T'}/X_T} (\theta_{T \to Y}(\xi))\big)\\
    &=(i_T')_*\big(\alpha_*\sigma_{X_{T'}/X_T} (\theta_{T \to Y}(\xi))\big)\\
    &= (i_T')_* \big(\theta_{\mathfrak C_{T'/T}\to Y}(\sigma_{T'/T}(\xi))\big)\\
    &=\theta_{\mathcal E\times_{S'} T' \to Y}\big((i_T)_*(\sigma_{T'/T}(\xi))\big)\\
    &=\theta_{\mathcal E\times_{S'} T' \to Y}\big(\pi^* r^!(\xi)\big) \\
    &=\pi_{X}^*\big(\theta_{T'\to Y}(r^!(\xi))\big)\,,
    \end{align*}
    and, since $\pi_X^*$ is an isomorphism, we obtain the desired identity.
\end{proof}
For an example of why we restrict ourselves to morphisms $f$ that can be stratified by global quotients, see Remark~\ref{rem:limitations}.

\subsection{Basic operations}\label{subsec:basic-construction}
We recall the three basic operations on bivariant Chow groups~\cite[\S~17.2]{Ful98}. Here $\aA \in \{ \OP,\rep,\algsp,\op\}$.

\begin{enumerate}
\renewcommand{\theenumi}{O\arabic{enumi}}
\renewcommand{\labelenumi}{\textup{(\theenumi)}}

\item\label{eq:O1}
Let
\[
    X\xrightarrow{f}Y\xrightarrow{g}Z
\]
be two morphisms that can be stratified by global quotients. If $\aA= \algsp$, assume that $Y \to Z$ is representable. If $\aA = \op$, assume that $Y \to Z$ is representable by schemes. Then, there is an associative bilinear product
\[
    \circ\colon
    \CH^p_{\aA}(X\xrightarrow{f}Y;R)
    \times
    \CH^q_{\aA}(Y\xrightarrow{g}Z;R)
    \longrightarrow
    \CH^{p+q}_{\aA}(X\xrightarrow{g\circ f}Z;R)\,.
\]
For an $\aA$-test morphism \(T\to Z\), write \(Y_T=Y\times_ZT\)
and \(X_T=X\times_ZT\), and let \(u_Y\colon Y_T\to Y\) be the
projection. Then \(Y_T \to Y\) is an $\aA$-test morphism and, for every
\(\xi\in\CH_k(T)\),
\[
    (\theta\circ \vartheta)_{T\to Z}(\xi)
    =
    \theta_{Y_T \to Y}\bigl(\vartheta_{T\to Z}(\xi)\bigr)
    \in\CH_{k-p-q}(X_T)\,.
\]
For \(X=Y=Z\) and \(f=g=\operatorname{id}_X\), we write \(\theta\cup \vartheta:=\theta\circ \vartheta\). Thus $\CH^*_{\aA}(X)$ is a graded associative ring with identity.

\item\label{eq:O2}
For \(X\xrightarrow{f}Y\xrightarrow{g}Z\) as above, if \(f\) is proper and representable, there is a proper pushforward
\[
    f_*\colon
    \CH^p_{\aA}(X\xrightarrow{g\circ f}Z;R)
    \longrightarrow
    \CH^p_{\aA}(Y\xrightarrow{g}Z;R)\,.
\]
For a test morphism \(T\to Z\), let
\(f_T\colon X_T\to Y_T\) denote the base change of \(f\). Then
\[
    (f_*\theta)_{T\to Z}(\xi)=(f_T)_*\bigl(\theta_{T\to Z}(\xi)\bigr)\,.
\]
If $R=\QQ$, one may more generally allow \(f\) to be
proper and of relative Deligne--Mumford type.
\item\label{eq:O3}
A Cartesian square
\[
\begin{tikzcd}
 X' \arrow[r,"f'"] \arrow[d,"\pi'"'] &
 Y' \arrow[d,"\pi"] \\
 X \arrow[r,"f"'] & Y
\end{tikzcd}
\]
in which \(f\) can be stratified by global quotients induces a
pullback
\[
    \pi^*\colon
    \CH^p_{\aA}(X\xrightarrow{f}Y;R)
    \longrightarrow
    \CH^p_{\aA}(X'\xrightarrow{f'}Y';R)
\]
provided that \(\pi\) is representable when \(\mathsf A=\rep\).
Note that \(f'\) can be stratified by global quotients by~{\rm~(\conditionref{itm:SGQ1})}.
For an $\aA$-test morphism \( T\to Y'\), the composite $T \to Y'\to Y$ is an $\aA$-test. Define
\[
    (\pi^*\theta)_{T\to Y'}:=\theta_{T\to Y}\,.
\]

Applied to the identity morphism of \(Y\), this construction gives
the usual pullback along any morphism \(\pi\colon Y'\to Y\),
\[
    \pi^*\colon\CH^*_{\aA}(Y;R)\longrightarrow\CH^*_{\aA}(Y';R)\,.
\]
\end{enumerate}

As in~\cite[\S~17.2]{Ful98}, whenever well-posed, these operations satisfy the
bivariant axioms \((\mathrm{A}_1)\)--\((\mathrm{A}_{123})\), with
proper representable morphisms as the class of morphisms for
pushforward. If one also imposes~(\conditionref{itm:C1}) for proper morphisms of relative
Deligne--Mumford type with rational coefficients, the same
verification applies to this larger class.

\begin{remark}[Orientation classes]\label{rem:orientations}
Let \(f\colon X\to Y\) be a morphism that can be
stratified by global quotients. We construct three sources of orientation
classes for \(f\). These will live in $\CH_{\OP}^*(X \to Y)$, and thus via the restriction maps in~\eqref{eqn: restriction-maps} in all $\CH_{\aA}^*(X \to Y)$ for $\aA \in \{ \OP, \rep,\algsp,\op\}$.

\begin{itemize}
\item[(a)] If \(f\) is flat of pure relative dimension \(d\), then~(\conditionref{itm:K1}) gives an orientation class
\[
    \theta_f=[f]\in\CH^{-d}_{\OP}(X\xrightarrow{f}Y;R)\,,
    \qquad
    [f]_{T\to Y}(\xi)=(f_T)^*\xi\,,
\]
where \(f_T\colon X_T\to T\) is the base change of \(f\) along the
test morphism \(T\to Y\).
Here~(\conditionref{itm:C1}) is Lemma~\ref{lem:flat-proper-push},~(\conditionref{itm:C2}) is functoriality
of flat pullback, and~(\conditionref{itm:C3}) is compatibility of flat pullback with
refined Gysin pullback for a regular immersion. See~\cite[\S~2.2 and Theorem~2.1.12(ix)]{Kre99} for the finite type case. The locally finite type case also follows from this.

\item[(b)] If \(f\) is representable, locally separated, and l.c.i.\
of virtual relative dimension \(d\), then~(\conditionref{itm:K3}), applied with virtual
codimension \(-d\), gives an orientation class
\[
    \theta_f=[f]\in\CH^{-d}_{\OP}(X\xrightarrow{f}Y;R)\,,
    \qquad
    [f]_{T\stackrel{u}\to Y}=f_u^!\colon\CH_m(T;R)\longrightarrow\CH_{m+d}(X_T;R)\,.
\]
Indeed, \(T\) is stratified by global quotients and \(X_T\to T\) is
representable, so \(X_T\) is stratified by global quotients. Compatibility~(\conditionref{itm:C1}) is
Proposition~\ref{prop:pushforward-compatibilities}. Compatibilities~(\conditionref{itm:C2}) and~(\conditionref{itm:C3}) follow, respectively, from compatibility with flat
pullback and commutativity of refined Gysin maps~\cite[Theorem~2.1.12(xi) and~\S~5.1]{Kre99}. If \(f\) is both
flat and l.c.i., the two orientations agree~\cite[\S~5.1]{Kre99}.

\item[(c)] More generally, let \(f\colon X\to Y\) be of
Deligne--Mumford type and fix a relative perfect obstruction theory
\(\phi\colon E^\bullet\to \LLb^{\bullet}_{X/Y}\) of virtual rank \(d\).
Then~\textup{(\conditionref{itm:K3})} of Proposition~\ref{prop:operations}, applied
with virtual codimension \(-d\), gives an orientation class
\[
    \theta_{f,E^\bullet}=f^!_{E^\bullet}
    \in\CH^{-d}_{\OP}(X\xrightarrow{f}Y;R)\,.
\]
For a test morphism \(u\colon T\to Y\), its action is the virtual
pullback associated with \(\phi\),
\[
    (\theta_{f,E^\bullet})_{T\to Y}
    =f^!_{u,E^\bullet}\colon
    \CH_m(T;R)\longrightarrow\CH_{m+d}(X_T;R)\,.
\]
Indeed, \(X_T\to T\) is of Deligne--Mumford type, so \(X_T\) inherits
a quotient stratification from \(T\).

Compatibility~\textup{(\conditionref{itm:C1})} is precisely
Proposition~\ref{prop:pushforward-compatibilities}. Compatibilities~\textup{(\conditionref{itm:C2})} and~\textup{(\conditionref{itm:C3})} are proved in the proofs of~\cite[Theorem~4.1(ii)]{Man12} and~\cite[Theorem~4.3]{Man12}, respectively. Because Manolache works with rational coefficients and has some further assumptions, we also verify~\textup{(\conditionref{itm:C2})} and~\textup{(\conditionref{itm:C3})} directly from~\eqref{eq:gysin-construction}. For a test morphism \(u:T\to Y\),
write \(\mathfrak{D}_{X_T/T}\) for the deformation space of \(X_T\to T\) and recall
that
\[
    f_u^!=(\pi_T^*)^{-1}(j_T)_*\sigma_T\,,
    \qquad
    j_T:\mathfrak C_{X_T/T}\hookrightarrow \mathfrak{E}_T\,,
\]
where
\[
    \mathfrak E_f=h^1/h^0\bigl((E^\bullet)^\vee\bigr)\,,
    \qquad
    \mathfrak{E}_T=\mathfrak E_f\times_{X}X_T\,,
    \qquad
    \pi_T\colon \mathfrak{E}_T\to X_T\,.
\]
For~\textup{(\conditionref{itm:C2})}, let \(v:T'\to T\) be flat and write
\(\widetilde v:X_{T'}\to X_T\) for its base change. By~\cite[Proposition~1.2]{Qu18}, we have
\[
    \mathfrak{D}_{X_{T'}/T'}=\mathfrak{D}_{X_T /T}\times_TT'\,,
    \qquad
    \mathfrak{C}_{X_{T'}/T'}=\mathfrak C_{X_T/T}\times_TT'\,.
\]
By Equation~\eqref{eq:specialization-flat}, we obtain
\[
    \sigma_{T'}\circ v^*=v_C^*\circ\sigma_T\,,
\]
where \(v_C:\mathfrak{C}_{X_{T'}/T'}\to \mathfrak{C}_{X_T/T}\) is the projection. Applying flat base
change to the closed immersion \(j_T\) and functoriality of flat
pullback to \(\pi_T\) and \(0\hookrightarrow\mathbb A^1\) gives
\[
    f_{u\circ v}^!v^*=\widetilde v^*f_u^!\,.
\]

We verify~\textup{(\conditionref{itm:C3})}. Let \(u:T\to Y\) be a test morphism, and
consider the Cartesian diagram
\[
\begin{tikzcd}
X_{T'} \arrow[r,"\widetilde v"] \arrow[d] & X_T \arrow[d] \\
T' \arrow[r,"v"] \arrow[d] & T \arrow[d,"a"] \\
\{0\} \arrow[r,"i"'] & \mathbb A^1_s .
\end{tikzcd}
\]
Let \(d\) be the virtual rank of the chosen obstruction theory for
\(f\). Since \(\theta_u=f_u^!\), we must prove that, for every
\(\xi\in\CH_m(T)\),
\[
    f_{u\circ v}^!\bigl(i^!\xi\bigr)
    =
    i^!\bigl(f_u^!\xi\bigr)
    \qquad\text{in }\CH_{m+d-1}(X_{T'};R)\,.
\]

Write \(\mathfrak{D}_{X_T/T}\to\mathbb A^1_t\) for the deformation space of \(X_T\to T\), with special fibre \(\mathfrak{C}_{X_T/T}\), and use the analogous notation over \(T'\). Put
\[
    \overline D=\mathfrak D_{X_T/T}\times_TT'\,,
    \qquad
    \overline{\mathfrak{C}}=\mathfrak{C}_{X_T/T}\times_TT'\,.
\]
Note that \(\mathfrak{C}_{X_T/T} \times_T T'\) is the fibre of \(\mathfrak{D}_{X_T/T} \times_T T'\) over \(t=0\).
By~\cite[Proposition~1.2]{Qu18}, there is a canonical closed immersion $k:\mathfrak{D}_{X_{T'}/T'}\hookrightarrow \mathfrak{D}_{X_T/T} \times_T T' $ which restricts to the identity on \(T'\times\mathbb G_{m,t}\).
Its restriction over \(t=0\) is the closed immersion $k_0:\mathfrak{C}_{X_{T'}/T'}\hookrightarrow \mathfrak{C}_{X_T/T} \times_T T'.$

We first prove the specialisation identity
\begin{equation}\label{eq:specialization-test-gysin}
    (k_0)_*\sigma_{T'}\bigl(i^!\xi\bigr)
    =
    i^!\bigl(\sigma_T(\xi)\bigr)
    \qquad\text{in }\CH_{m-1}(\overline{\mathfrak{C}};R)\,.
\end{equation}
Let \(p:T\times\mathbb G_{m,t}\to T\) and \(p':T'\times\mathbb G_{m,t}\to T'\) be the projections.
By the construction of specialisation, we may choose
\[
    A\in\CH_{m+1}(\mathfrak{D}_{X_T/T};R)\,,
    \qquad
    B\in\CH_m(\mathfrak{D}_{X_{T'}/T'};R)
\]
whose restrictions to \(t\ne0\) are \(p^*\xi\) and
\((p')^*i_T^!\xi\), respectively. Write \(0_t^!\) for the refined
Gysin map of \(\{0\}\hookrightarrow\mathbb A^1_t\) on each
deformation space. By definition,
\[
    0_t^!A=\sigma_T(\xi)\,,
    \qquad
    0_t^!B=\sigma_{T'}(i^!\xi)\,.
\]

We compare \(k_*B\) and \(i^!A\), both of which belong to
\(\CH_m(\mathfrak{D}_{X_T/T} \times_T T';R)\). Since \(k\) is the identity over \(t\ne0\),
\[
    (k_*B)|_{t\ne0}=(p')^*i^!\xi\,.
\]
On the other hand, compatibility of refined Gysin pullback with
open restriction and with flat pullback along \(p\) gives
\[
    (i^!A)|_{t\ne0}
    =i^!(p^*\xi)
    =(p')^*i^!\xi
\]
by~\cite[Theorem~2.1.12(ix)]{Kre99}. Thus the two classes have the same restriction to \(T'\times\mathbb G_{m,t}\).

Let \(b:\mathfrak{C}_{X_T/T} \times_T T' \hookrightarrow \mathfrak{D}_{X_T/T} \times_T T'\) denote the inclusion of the fibre \(t=0\). By the excision sequence~\cite[Proposition~2.3.6]{Kre99}, there is a class \(\eta\in\CH_m(\mathfrak{C}_{X_T/T} \times_T T')\) such that
\[
    k_*B-i^!A=b_*\eta\,,
\]
and because the normal bundle of $0 \hookrightarrow \A^1$ is trivial, \(0_t^!(b_*\eta)=0\). It follows that \(0_t^!(k_*B)=0_t^!(i^!A)\). Consequently,
\[
    (k_0)_*\sigma_{T'}(i^!\xi)
    = (k_0)_*0_t^!B = 0_t^!(k_*B) = 0_t^!(i^!A) = i^!(0_t^!A) = i^!\bigl(\sigma_T(\xi)\bigr)\,.
\]
The second equality uses compatibility of \(0_t^!\) with
pushforward along the closed immersion \(k\). The fourth uses
commutativity of the refined Gysin maps associated with \(s=0\)
and \(t=0\)~\cite[Theorem~2.1.12(ix)]{Kre99}. This proves~\eqref{eq:specialization-test-gysin}.

It remains to pass from specialisation to the virtual pullback.
Let \(j_T:\mathfrak{C}_{X_T/T}\hookrightarrow \mathfrak{E}_T\) be the cone embedding for the
chosen obstruction theory and let \(\pi_T:\mathfrak{E}_T\to X_T\) be the projection. Since \(\mathfrak{E}_{T'}=\mathfrak{E}_T\times_TT'\), the base change of
\(j_T\) is a closed immersion
\[
    \overline j:\mathfrak{C}_{X_T/T} \times_T T'\hookrightarrow \mathfrak{E}_{T'}\,,
    \qquad
    j_{T'}=\overline j\circ k_0\,.
\]
Using~\eqref{eq:gysin-construction} and~\eqref{eq:specialization-test-gysin}, we obtain
\[
    \pi_{T'}^*f_{u\circ v}^!(i^!\xi)
    = (\overline j)_*(k_0)_*\sigma_{T'}(i^!\xi) = (\overline j)_*i^!\bigl(\sigma_T(\xi)\bigr) = i^!(j_T)_*\sigma_T(\xi) = i^!\pi_T^*f_u^!(\xi) = \pi_{T'}^*i^!f_u^!(\xi)\,.
\]
The third equality uses compatibility of \(i^!\) with pushforward along the closed immersion \(j_T\), and the last uses compatibility
of \(i^!\) with flat pullback along \(\pi_T\)~\cite[Theorem~2.1.12(ix)]{Kre99}. Since \(\pi_{T'}^*\) is an
isomorphism by vector-bundle-stack homotopy invariance, we conclude
that
\[
    f_{u\circ v}^!(i^!\xi)=i^!f_u^!(\xi)\,,
\]
as required.

\end{itemize}
\end{remark}

\begin{definition}[Gysin pullback associated with an orientation]
\label{con:gysin-pullback}
Let \(f\colon X\to Y\) be a morphism that can be stratified by global quotients, and let
\(\theta_f\in\CH^p_{\aA}(X\to Y;R)\) be an orientation class of degree \(p\). For each test morphism \(u\colon T\to Y\), its component is a homomorphism
\[
    (\theta_f)_{T\to Y}\colon\CH_m(T;R)\longrightarrow\CH_{m-p}(X_T;R)\,.
\]
Suppose that \(Y\) can be stratified by global quotients.
If \(\aA=\algsp\), assume additionally that \(Y\) is an algebraic
space; if \(\aA=\op\), assume that \(Y\) is a scheme. Then \(\operatorname{id}_Y\) is an \(\aA\)-test morphism. Evaluating at
\(\operatorname{id}_Y\) defines the \emph{Gysin pullback associated
with \(\theta_f\)},
\[
    f^!_{\theta_f}:=(\theta_f)_{Y\to Y}\colon
    \CH_m(Y)\longrightarrow\CH_{m-p}(X)\,.
\]
We write \(f^!\) when the orientation is understood. 
\end{definition}

\begin{remark}\label{rem:limitations}
Suppose one assigns a graded bivariant group \(A^*(X\to Y)\) to
\emph{every} morphism of Artin stacks locally of finite type over
\(k\), subject to the following requirements:
\begin{itemize}
\item[(i)] A class for \(X\to Y\) is determined by its operations
\(\CH_*(T)\to\CH_*(X\times_YT)\) on those tests \(T\to Y\) for
which both \(T\) and \(X\times_YT\) are stratified by global quotients.
\item[(ii)] There is an associative bilinear product as in~\textup{(\conditionref{eq:O1})},
with bivariant units \(1_Y\in A^0(Y\xrightarrow{\operatorname{id}_Y}Y)\).
\item[(iii)] Every flat morphism \(f\) of pure relative dimension \(d\) has
an orientation \([f]\in A^{-d}(X\to Y)\). These orientations satisfy
\([\operatorname{id}_Y]=1_Y\) for every \(Y\) and
\([g\circ f]=[f]\circ[g]\) for composable flat morphisms.
\end{itemize}
Then \(A^p(X\to Y)=0\) for every \(X\to Y\) and every \(p\). Indeed, fix any \(Y\) and an elliptic curve \(E\) over \(k\). The
trivial \(E\)-torsor gives a section \(e_Y\) of the projection \(p_Y\),
\[
    Y\xrightarrow{e_Y}Y\times_k BE\xrightarrow{p_Y}Y\,,
    \qquad p_Y\circ e_Y=\operatorname{id}_Y\,.
\]
Both maps are smooth, of pure relative dimensions \(1\) and \(-1\),
respectively. 

For any nonempty quotient-stratified test stack \(T\to Y\), the
base change of \(p_Y\) has source \(T\times_k BE\).
At a geometric point \((t,\mathrm{triv})\) over \(\Omega\), its
stabilizer is \(G_t\times_\Omega E_\Omega\). This contains
\(\{1\}\times E_\Omega\) as a closed subgroup and hence cannot be
affine. By Lemma~\ref{lem:sgq-characterization}, \(T\times_k BE\)
cannot be stratified by global quotients. Thus only the empty test
is admissible for \(p_Y\). Its Chow groups are zero, so the first
requirement gives \( A^*(Y\times_k BE\xrightarrow{p_Y}Y)=0\).
In particular, \([p_Y]=0\). Consequently,
\[
    1_Y=[\operatorname{id}_Y]=[e_Y]\circ[p_Y]=0\,.
\]
For any \(c\in A^p(X\to Y)\), the unit axiom and bilinearity now give
\(c=c\circ1_Y=0\). 
\end{remark}
\begin{construction}[Gysin pushforward]
\label{con:gysin-pushforward}
Let $f\colon X\to Y$ be proper, representable and stratified by global quotients. Suppose that $f$ is
equipped with an orientation class
\[
    \theta_f\in\CH^e_{\aA}(X\xrightarrow{f}Y;R)\,.
\]
When $\aA=\op$, assume that $f$ is representable by schemes. For $\gamma\in\CH^q_{\aA}(X;R)$, define
\begin{equation}\label{eq:gysin-pushforward}
    f_!(\gamma):=f_*\bigl(\gamma\circ\theta_f\bigr)
    \in\CH^{q+e}_{\aA}(Y;R)\,.
\end{equation}
This is the Gysin homomorphism associated with the bivariant class
$\theta_f$; see~\cite[\S~17.4, (G2)]{Ful98}. It is an operational
class by~\eqref{eq:O1} and~\eqref{eq:O2}. Explicitly, let $u\colon T\to Y$, set $X_T=X\times_YT$, and let
$f_T\colon X_T\to T$ be the projection. For $\beta\in\CH_k(T;R)$, one has
\begin{equation}\label{eq:gysin-pushforward-action}
 (f_!\gamma)_u\cap\beta
 = (f_T)_*\bigl(\gamma_{X_T}\cap f_T^!\beta\bigr)\,.
\end{equation}

\end{construction}

\subsection{Basic properties}\label{subsec:basic-properties}

The next two lemmas show that the groups \(\CH^*_{\aA}\) are determined by their actions on quasi-compact tests.

Note that if $U \subset X$ is a quasi-compact open then the morphism $U \to Y$ is quasi-compact by~\cite[\href{https://stacks.math.columbia.edu/tag/075S}{Tag~075S}]{Stacks}. Moreover, we have
\begin{lemma}\label{lem:reduce-PD-qc}
    Let $\iota_U : U \hookrightarrow X$ range over quasi-compact open substacks. Then, for every morphism of stacks $f:X \to Y$ that can be stratified by global quotients, composition with the canonical orientation of the flat morphisms $\iota_U$ yields an isomorphism
    $$
    \varprojlim ([\iota_U]\circ -) : \CH^*_{\aA}(X \stackrel{f}\to Y;R) \to \varprojlim_{U \subset X} \CH^*_{\aA} (U \stackrel{f|_U}\to Y;R)\,.
    $$
\end{lemma}
\begin{proof}
    The fact that the compositions $[\iota_U]\circ -$ extend to the limit is clear from compatibility with flat pullback~(\conditionref{itm:C2}). By the universal property of inverse limits, an element of $\varprojlim_{U \subset X} \CH^m_{\aA}(U \to Y)$ is naturally identified with a collection of linear maps
    \begin{equation}\label{eq:limit-operational}
    \CH_*(T) \to \varprojlim_{U \subset X} \CH_{*-m}(T \times_Y U)
    \end{equation}
    for every $\aA$-test stack $T \to Y$ such that, for each fixed $U$, the collection of induced maps
    $$
    \{\CH_*(T) \to \CH_{*-m}(T \times_Y U)\,, \quad T \to Y \text { test}\}
    $$
    satisfies compatibilities~(\conditionref{itm:C1}),~(\conditionref{itm:C2}) and~(\conditionref{itm:C3}). By Lemma~\ref{lem:any-directed-system}, there is a natural isomorphism
    $$
    \CH_*(X \times_Y T) \stackrel{\sim}\to \varprojlim_{U \subset X} \CH_*(U \times_Y T)\,,
    $$
    so~\eqref{eq:limit-operational} corresponds uniquely with a collection of linear maps
    $\CH_*(T) \to \CH_{*-m}(X\times_YT)$ for every $\aA$-test $T \to Y$, and it is straightforward to check that~(\conditionref{itm:C1}),~(\conditionref{itm:C2}) and~(\conditionref{itm:C3}) hold.
\end{proof}

\begin{lemma}\label{lem:finite-infinite}
    Let $f:X \to Y$ be a  morphism that can be stratified by global quotients. Suppose that $\theta$ is a collection of homomorphisms
    $$
    \theta_{T \to Y} : \CH_k(T;R) \to \CH_{k-p}(X_T;R)
    $$
    for every $\aA$-test morphism $T \to Y$ such that $T$ is quasi-compact (so $\CH_k(T)$ and $\CH_{k-p}(X_T)$ are Kresch's Chow groups), that satisfy conditions~(\conditionref{itm:C1}),~(\conditionref{itm:C2}),~(\conditionref{itm:C3}) from Definition~\ref{def:operational-bivariant-chow}. Then $\theta$ extends (uniquely) to a bivariant class in $\CH^p_{\aA}(X \stackrel{f}\to Y;R)$.
\end{lemma}
\begin{proof}
    First assume that $f$ is quasi-compact. Let $T \to Y$ be an $\aA$-test stack which is not necessarily quasi-compact, and let $U \subset T$ range over quasi-compact open substacks. Since $f$ is quasi-compact, $U \times_Y X$ is also a quasi-compact open substack of $T \times_Y X$. The maps $\theta_{U\to Y} : \CH_*(U) \to \CH_{*-p}(U \times_Y X)$ commute with restriction to any $V \subset U$ that is also quasi-compact, so by Lemma~\ref{lem:any-directed-system}, we obtain a linear map
    $$
    \CH_{*}(T) =\varprojlim_{U \subset T}\CH_*(U) \to \varprojlim_{U \subset T} \CH_{*-p}(U \times_Y X) \cong \CH_{*-p}(T \times_Y X)\,.
    $$
    The verification that~(\conditionref{itm:C1}),~(\conditionref{itm:C2}) and~(\conditionref{itm:C3}) hold is direct using that proper pushforward, flat pullback and Gysin pullback commute with restriction to an open subset.

    Finally, if $f$ is not quasi-compact, for every finite-type open substack \(U\subseteq X\), the restriction \(f|_U\colon U\to Y\) is quasi-compact. The quasi-compact case just proved gives a unique class \(\theta_U\in\CH^p_{\aA}(U\xrightarrow{f|_U}Y)\). These classes are compatible under restriction, so Lemma~\ref{lem:reduce-PD-qc} yields the desired class \(\theta\in\CH^p_{\aA}(X\xrightarrow{f}Y)\).
\end{proof}

If \(T\) is an algebraic stack of finite type, let
\(\mathsf Z_k(T)\) denote the free abelian group generated by its
integral closed substacks of dimension \(k\). Proper representable
pushforward and flat pullback are defined on these cycle groups.

We shall also use the following cycle-level operation. Let
\(q\colon T\to\mathbb A^1\), set \(T_0:=T\times_{\mathbb A^1}\{0\},\) and consider the Cartesian square
\[
\begin{tikzcd}
T_0 \arrow[r,"i_T"] \arrow[d] &
T \arrow[d,"q"]\\
\{0\} \arrow[r,"i"'] &
\mathbb A^1.
\end{tikzcd}
\]
Define
\[
    i_{\mathsf Z}^{!}\colon
    \mathsf Z_k(T;R)\longrightarrow\mathsf Z_{k-1}(T_0;R)
\]
on an integral closed substack \(V\subseteq T\) by
\[
 i_{\mathsf Z}^{!}[V]
 =
 \begin{cases}
  [\operatorname{div}_V(q^*t)]\,,
      & V\not\subseteq T_0\,,\\[2mm]
  0\,,  & V\subseteq T_0\,,
 \end{cases}
\]
where \(t\) is the standard coordinate on \(\mathbb A^1\). The second case is set to be zero because the normal line bundle of \(\{0\}\subset\mathbb A^1\) is trivial. The divisor of $q^*t$ is a finite sum because $T$ is assumed to be of finite type.

\begin{lemma}
\label{lem:reconstruct}
Let \(f\colon X\to Y\) be a morphism that can be stratified by global quotients. Suppose that, for every $\aA$-test morphism \(u\colon T\to Y\) from a finite type stack $T$, every \(k\in\mathbb Z\), and \(X_T=X\times_YT\), we are given a homomorphism
\[
    \theta^{\mathsf Z}_{T\to Y}\colon
    \mathsf Z_k(T;R)\longrightarrow
    \CH_{k-p}(X_T;R)\,.
\]
Assume that these homomorphisms satisfy the cycle-level versions of~\textup{(\conditionref{itm:C1})} and~\textup{(\conditionref{itm:C2})}. Assume moreover that, for every morphism
\(a\colon T\to\mathbb A^1\), they satisfy
\begin{equation}\label{eq:cycle-special-fibre-compatibility}
    i_{a_X}^!\circ\theta^{\mathsf Z}_{T\to Y}
    =
    \theta^{\mathsf Z}_{T_0\to Y}\circ i_{\mathsf Z,a}^!\,,
\end{equation}
where \(i\colon\{0\}\hookrightarrow\mathbb A^1\),
\(T_0=T\times_{\mathbb A^1}\{0\}\), and \(a_X\) is the composite
\(X_T\to T\xrightarrow{a}\mathbb A^1\).  Then there exists a unique class
\(\theta\in\CH_{\aA}^p(X\to Y)\)
such that, for every $\aA$-test \(T\to Y\), the composition
\[
    \mathsf Z_k(T;R)
    \longrightarrow
    \CH_k(T;R)
    \xrightarrow{\ \theta_{T\to Y}\ }
    \CH_{k-p}(X_T;R)
\]
is \(\theta^{\mathsf Z}_{T\to Y}\).
\end{lemma}

\begin{proof}
We first show that \(\theta^{\mathsf Z}_{T\to Y}\) respects naïve rational equivalence. Let
\(
    V\subseteq T\times\mathbb P^1
\)
be an integral closed substack dominant over \(\mathbb P^1\), and
let \(V_0\) and \(V_\infty\) be its refined fibres over \(0\) and
\(\infty\). Write
\[
    i_0\colon\{0\}\hookrightarrow\mathbb P^1\,,
    \qquad
    i_\infty\colon\{\infty\}\hookrightarrow\mathbb P^1\,,
    \qquad
    b\colon X_T\times\mathbb P^1\longrightarrow\mathbb P^1
\]
for the two inclusions and the second projection. Applying~\eqref{eq:cycle-special-fibre-compatibility} on the two standard
affine charts of \(\mathbb P^1\), together with compatibility with
flat pullback along the corresponding open immersions, gives
\[
    \theta^{\mathsf Z}_{T\to Y}([V_0])
    =
    (i_0)_b^!\,
    \theta^{\mathsf Z}_{T\times\mathbb P^1\to Y}([V])
\]
and
\[
    \theta^{\mathsf Z}_{T\to Y}([V_\infty])
    =
    (i_\infty)_b^!\,
    \theta^{\mathsf Z}_{T\times\mathbb P^1\to Y}([V])\,.
\]
Since the divisors \(0\) and \(\infty\) on \(\mathbb P^1\) are
linearly equivalent, the two refined Gysin pullbacks agree after
identifying both fibres of \(b\) with \(X_T\). Hence \(\theta^{\mathsf Z}_{T\to Y}([V_0])
    =
    \theta^{\mathsf Z}_{T\to Y}([V_\infty]).\)
This shows that \(\theta^{\mathsf Z}_{T\to Y}\) descends to a homomorphism
\[
    \overline{\theta}^{\circ}_{T\to Y}\colon
    \CH_k^\circ(T)\longrightarrow
    \CH_{k-p}(X_T)\,,
\]
where \(\CH_*^\circ\) denotes the group of cycles modulo naïve rational equivalence. When \(\aA\in\{\op,\algsp\}\), this is precisely the Chow group of
\(T\)~\cite[Theorem~2.1.12]{Kre99}, and one verifies directly that the resulting homomorphisms satisfy~\textup{(\conditionref{itm:C1})},~\textup{(\conditionref{itm:C2})}, and~\textup{(\conditionref{itm:C3})}. We therefore
assume for the remainder of the proof that \(\aA\notin\{\op,\algsp\}\), which is the
more difficult case.

We now extend this operation to Kresch Chow groups. For any class \(\alpha\in\CH_k(T)\), choose a projective morphism \(g\colon W\longrightarrow T\), a rank-\(e\) vector bundle
\(q\colon E\longrightarrow W\), and a naïve class
\(\beta\in\CH^\circ_{k+e}(E)\) representing \(\alpha\), so that
\[
    \alpha=g_*(q^*)^{-1}[\beta]\,,
\]
where \([\beta]\) denotes the image of \(\beta\) in
\(\CH_{k+e}(E)\). Let \(g_X\colon X_W\to X_T, q_X\colon X_E\to X_W\) be the induced morphisms. Define
\begin{equation}\label{eq:reconstructed-operation}
    \theta_{T\to Y}(\alpha)
    :=
    (g_X)_*(q_X^*)^{-1}
    \overline{\theta}^{\circ}_{E\to Y}(\beta)\,.
\end{equation}

Note that projective morphisms are representable. Thus $E \to Y$ is an $\aA$-test morphism. Compatibility with flat pullback and projective pushforward shows that~\eqref{eq:reconstructed-operation} respects the relations between representatives and defines
\[
    \theta_{T\to Y}\colon
    \CH_k(T)\longrightarrow\CH_{k-p}(X_T)\,.
\]
The same formula proves~\textup{(\conditionref{itm:C2})} by flat base change $T' \to T$ from a finite-type stack $T'$ such that $T' \to T \to Y$ is an $\aA$-test morphism.

For~\textup{(\conditionref{itm:C1})}, let \(h\colon T_1\to T\) be a proper representable
morphism of finite-type $\aA$-tests and let \(\alpha\in\CH_k(T_1)\).
By~\cite[Proposition~B.16]{BSI}, we may choose a representative of
\(\alpha\) relative to \(h\), consisting of a projective morphism
\(\rho\colon P\to T\), a rank-\(e\) vector bundle \(E\to P\), and a
naïve class \(\beta\in\CH^\circ_{k+e}(E_1)\), where
\(E_1=E\times_TT_1\). Writing \(h_E\colon E_1\to E\) for the base change of \(h\), the construction of~\cite[Theorem~B.17]{BSI} gives
\((\rho,E,(h_E)_*\beta)\) as a representative of \(h_*\alpha\). We have:
\begin{align*}
    \theta_{T\to Y}(h_*\alpha)
    &=
    (\rho_X)_*(q_X^*)^{-1}
    \overline{\theta}^{\circ}_{E\to Y}\bigl((h_E)_*\beta\bigr)
    \\
    &=
    (\rho_X)_*(q_X^*)^{-1}(h_{E,X})_*
    \overline{\theta}^{\circ}_{E_1\to Y}(\beta)
    \\
    &=
    (\rho_X)_*(h_{P,X})_*(q_{1,X}^*)^{-1}
    \overline{\theta}^{\circ}_{E_1\to Y}(\beta)
    \\
    &=
    (h_X)_*(\rho_{1,X})_*(q_{1,X}^*)^{-1}
    \overline{\theta}^{\circ}_{E_1\to Y}(\beta)
    \\
    &=
    (h_X)_*\theta_{T_1\to Y}(\alpha)\,.
\end{align*}
The first and last equalities use~\eqref{eq:reconstructed-operation}.
The second is the assumed cycle-level compatibility~\textup{(\conditionref{itm:C1})}. The third
follows from proper--flat base change and the fourth is functoriality of proper pushforwards.

Suppose that \(\alpha\in\CH_k(T)\) is represented by a cycle
\(\beta\) on \(E\to Z\to T\), where
\(p\colon Z\to T\) is projective and \(q\colon E\to Z\) is a
vector bundle. Let \(T'=T\times_{\mathbb A^1}\{0\}\) for a morphism
\(a\colon T\to\mathbb A^1\), and set \(Z'=Z\times_TT'\) and
\(E'=E\times_TT'\). Let \(p'\colon Z'\to T'\) and
\(q'\colon E'\to Z'\) be the base changes of \(p\) and \(q\).
For each stack \(M\) over \(T\), write \(a_M\) for the composite
\(M\to T\xrightarrow{a}\mathbb A^1\), so that \(a_{X_T}=a_X\).
Then \(i_a^!\alpha\) is represented by the naïve Chow class
induced by
\[
    i_{\mathsf Z,a_E}^!\beta
    \in\mathsf Z_{k+\operatorname{rk}(E)-1}(E')
\]
on \(E'\longrightarrow Z'\longrightarrow T'\). Consequently,
\begin{align*}
i_{a_X}^!\bigl(\theta_{T\to Y}(\alpha)\bigr)
&=
i_{a_X}^!\left(
    (p_X)_*(q_X^*)^{-1}
    \theta^{\mathsf Z}_{E\to Y}(\beta)
\right)
\\
&=
(p'_X)_*\,i_{a_{X_Z}}^!\left(
    (q_X^*)^{-1}
    \theta^{\mathsf Z}_{E\to Y}(\beta)
\right)
\\
&=
(p'_X)_*\bigl((q'_X)^*\bigr)^{-1}
i_{a_{X_E}}^!\left(
    \theta^{\mathsf Z}_{E\to Y}(\beta)
\right)
\\
&=
(p'_X)_*\bigl((q'_X)^*\bigr)^{-1}
\theta^{\mathsf Z}_{E'\to Y}\left(i_{\mathsf Z,a_E}^!\beta\right)
\\
&=
\theta_{T'\to Y}\bigl(i_a^!\alpha\bigr)\,.
\end{align*}
Here the second and third equalities use compatibility of refined
Gysin pullback with projective pushforward and flat pullback,
respectively. The fourth is~\eqref{eq:cycle-special-fibre-compatibility} applied to the test
\(E\to Y\) and the morphism \(a_E\colon E\to\mathbb A^1\).
This proves~\textup{(\conditionref{itm:C3})} for \(\{0\}\hookrightarrow\mathbb A^1\).

By Lemma~\ref{lem:finite-infinite}, we obtain an operational class $\theta \in \CH_{\aA}^p(X\to Y)$. Any bivariant class extending \(\theta^{\mathsf Z}\) must satisfy~\eqref{eq:reconstructed-operation} on finite-type $\aA$-tests, by~\textup{(\conditionref{itm:C1})} for \(g\) and~\textup{(\conditionref{itm:C2})} for \(q\). By the uniqueness in Lemma~\ref{lem:finite-infinite}, the uniqueness of $\theta$ follows.
\end{proof}

\begin{corollary}\label{cor:equality}
    Let $f:X \to Y$ be a morphism that can be stratified by global quotients. Consider two bivariant classes $\theta_1,\theta_2 \in \CH_{\aA}^*(X \to Y;R)$, and suppose that, for every $\aA$-test morphism $T \to Y$, where $T$ is an integral stack of finite type, we have $\theta_1([T]) = \theta_2([T])$. Then $\theta_1 = \theta_2$ as bivariant classes.
\end{corollary}

\begin{proof}
Let \(u\colon T\to Y\) be a finite-type test morphism. For every integral closed substack \(\iota\colon Z\hookrightarrow T\), the
stack \(Z\) is again a finite-type test stack stratified by global
quotients. Writing \(\iota_X\colon X_Z\hookrightarrow X_T\) for the
induced closed immersion, we obtain by~\textup{(\conditionref{itm:C1})} and the hypothesis
\[
    (\theta_1)_{T\to Y}(\iota_*[Z])
    =(\iota_X)_*(\theta_1)_{Z\to Y}([Z])
    =(\iota_X)_*(\theta_2)_{Z\to Y}([Z])
    =(\theta_2)_{T\to Y}(\iota_*[Z])\,.
\]
Thus \(\theta_1\) and \(\theta_2\) agree on cycle classes for every
finite-type test. The conclusion follows from uniqueness in Lemma~\ref{lem:reconstruct}. 
\end{proof}

\begin{lemma}[Projection formula]\label{lem:projection-form}
Let \(\aA\in\{\OP,\rep,\algsp,\op\}\), and let
\(f\colon X\to Y\) be a proper, representable morphism that can be
stratified by global quotients. If \(\aA=\op\), assume additionally
that \(f\) is representable by schemes. Let
\(\theta_f\in\CH^d_{\aA}(X\xrightarrow{f}Y;R)\) be an orientation
class. For \(\alpha\in\CH^p_{\aA}(Y;R)\) and
\(\gamma\in\CH^q_{\aA}(X;R)\), one has
\[
    f_!\bigl(f^*\alpha\cup\gamma\bigr)
    =
    \alpha\cup f_!(\gamma)
    \qquad\text{in }\CH^{p+q+d}_{\aA}(Y)\,.
\]
\end{lemma}

\begin{proof}
Using associativity of the bivariant product~\cite[\S~17.2, axiom~$(\mathrm{A}_{1})$]{Ful98} and the projection formula for proper pushforward of bivariant products~\cite[\S~17.2, axiom~$(\mathrm{A}_{123})$]{Ful98}, we obtain
\begin{equation*}
    f_! (f^* \alpha \cup \gamma) = f_*((f^* \alpha \circ \gamma) \circ \theta_f)= f_*(f^*\alpha \circ (\gamma \circ \theta_f))= \alpha \circ f_*(\gamma \circ \theta_f)=\alpha \circ f_!(\gamma)\,.
\end{equation*}

\end{proof}

\begin{lemma}[Base change]\label{lem:gysin-base-change}
Let \(\aA\in\{\OP,\rep,\algsp,\op\}\), and consider a Cartesian square
\[
\begin{tikzcd}
 X' \arrow[r,"\pi_X"] \arrow[d,"f'"'] &
 X \arrow[d,"f"] \\
 Y' \arrow[r,"\pi_Y"'] & Y,
\end{tikzcd}
\]
where \(f\) is proper, representable, and can be stratified by
global quotients. If \(\aA=\op\), assume additionally that \(f\)
is representable by schemes. If \(\aA=\rep\), assume that
\(\pi_Y\) is representable.

Let \(\theta_f\in\CH^d_{\aA}(X\to Y;R)\) be an
orientation class, and equip \(f'\) with the pulled-back class
\(
    \theta_{f'}:=\pi_Y^*\theta_f
\).
Then
\[
    \pi_Y^*\circ f_!
    =
    (f')_!\circ\pi_X^*
    \colon
    \CH_{\aA}^*(X;R)\longrightarrow\CH_{\aA}^{*+d}(Y';R)\,.
\]
\end{lemma}

\begin{proof}
For any $\gamma \in \CH^*_{\aA}(X;R)$, compatibility of bivariant proper pushforward with pullback~\cite[\S~17.2, axiom~$(\mathrm{A}_{23})$]{Ful98} and
compatibility of products with pullback~\cite[\S~17.2, axiom~$(\mathrm{A}_{13})$]{Ful98} give
\begin{equation*}
 \pi_Y^*f_!(\gamma)
 =\pi_Y^*f_*\bigl(\gamma\circ \theta_f\bigr)=f'_*\pi_Y^*\bigl(\gamma\circ \theta_f\bigr)=f'_*\bigl(\pi_X^*\gamma\circ\pi_Y^*\theta_f\bigr)=(f')_!\bigl(\pi_X^*\gamma\bigr)\,.
\end{equation*}
\end{proof}

In Corollary~\ref{cor:bir-squares}, we prove a stronger form of the
preceding lemma that is particularly useful in applications,
notably in Gromov--Witten theory.

\subsection{Poincar\'e duality}\label{subsec:PD}
If $Y$ is a smooth algebraic stack of dimension $n$, stratified by global quotients, it is shown in~\cite[Theorem~C.6]{BSI} that intersecting with the fundamental class yields an isomorphism
$$
\CH^*_{\OP} (Y;\mathbb Q) \stackrel{\sim}\to \CH_{n-*}(Y;\mathbb Q)\,, \quad \alpha \mapsto \alpha \cap [Y]\,.
$$
We will prove the relative version, with integral coefficients following~\cite[Proposition~17.4.2]{Ful98}.

\begin{construction}\label{con:fundamental-class}
Let \(\aA\in\{\OP,\rep,\algsp,\op\}\), let \(Y\) be an
equidimensional stack of dimension \(d\), and let
\(f\colon X\to Y\) be a morphism that can be stratified by global
quotients. Assume that:
\begin{itemize}
    \item if \(\aA=\OP\) or \(\aA=\rep\), then \(Y\) can be
    stratified by global quotients;
    \item if \(\aA=\algsp\), then \(Y\) is an algebraic space;
    \item if \(\aA=\op\), then \(Y\) is a scheme.
\end{itemize}
Thus \(\operatorname{id}_Y\) is an \(\aA\)-test morphism.
The \emph{Poincar\'e duality} map is defined by
\begin{equation}\label{eq:PD}
    \mathrm{PD}^{\aA}_{X\to Y}\colon
    \CH^p_{\aA}(X\xrightarrow{f}Y;R)
    \longrightarrow
    \CH_{d-p}(X;R)\,,
    \qquad
    \theta\longmapsto
    \theta_{\operatorname{id}_Y}([Y])
    =f_\theta^![Y]\,.
\end{equation}
See Example~\ref{ex:fund-class} and
Definition~\ref{con:gysin-pullback}.
We omit the superscript \(\aA\) when the theory is understood.
\end{construction}

The Poincar\'e duality maps are compatible with the natural restriction maps
\[
    \CH^p_{\OP}(X\to Y;R)
    \longrightarrow
    \CH^p_{\rep}(X\to Y;R)
    \longrightarrow
    \CH^p_{\algsp}(X\to Y;R)
    \longrightarrow
    \CH^p_{\op}(X\to Y;R)
\]

as well as with the operations constructed in~\S~\ref{subsec:basic-construction}.

\noindent
Consider a factorisation
\[
    X\xrightarrow{g}X'\xrightarrow{f'}Y\,,
    \qquad f=f'\circ g\,,
\]
where \(f\) and \(f'\) can be stratified by global quotients
and \(Y\) satisfies the hypotheses of
Construction~\ref{con:fundamental-class} for the chosen \(\aA\).

\begin{enumerate}
\renewcommand{\theenumi}{PD\arabic{enumi}}
\renewcommand{\labelenumi}{\textup{(\theenumi)}}
    \item\conditionlabel{itm:PD1}
    If \(g\) is proper and representable, then
    \[
        \mathrm{PD}_{X'\to Y}\circ g_*
        =
        g_*\circ\mathrm{PD}_{X\to Y}
        \colon
        \CH^p_{\aA}(X\xrightarrow{f}Y;R)
        \longrightarrow
        \CH_{d-p}(X';R)\,.
    \]

    \item\conditionlabel{itm:PD2}
    Suppose that \(g\) is flat of pure relative dimension \(e\).
    Assume additionally that \(f'\) is representable if
    \(\aA=\algsp\), and representable by schemes if
    \(\aA=\op\). Then, for every
    \(\theta\in\CH^p_{\aA}(X'\xrightarrow{f'}Y;R)\),
    \[
        \mathrm{PD}_{X\to Y}([g]\circ\theta)
        =
        g^*\mathrm{PD}_{X'\to Y}(\theta)
        \qquad\text{in }\CH_{d+e-p}(X;R)\,.
    \]

    \item\conditionlabel{itm:PD3}
    Suppose that \(g\) is of Deligne--Mumford type and is equipped
    with a relative perfect obstruction theory of constant
    virtual codimension \(e\). Assume the same additional
    hypotheses on \(f'\) as in~\textup{(\conditionref{itm:PD2})}, and let \([g]\)
    denote the orientation associated with this obstruction
    theory. Then, for every
    \(\theta\in\CH^p_{\aA}(X'\xrightarrow{f'}Y;R)\),
    \[
        \mathrm{PD}_{X\to Y}([g]\circ\theta)
        =
        g^!\mathrm{PD}_{X'\to Y}(\theta)
        \qquad\text{in }\CH_{d-e-p}(X;R)\,.
    \]
\end{enumerate}

The additional hypotheses in~\textup{(\conditionref{itm:PD2})} and~\textup{(\conditionref{itm:PD3})}
ensure that \(X'\times_YT\to X'\) is an \(\aA\)-test morphism
for every \(\aA\)-test morphism \(T\to Y\), so that the
bivariant product \([g]\circ\theta\) is defined.

\noindent
Now consider a Cartesian square
\[
\begin{tikzcd}
    X' \arrow[r,"g'"] \arrow[d,"f'"'] &
    X \arrow[d,"f"] \\
    Y' \arrow[r,"g"'] & Y.
\end{tikzcd}
\]
Assume that \(f\) can be stratified by global quotients,
that \(Y\) is equidimensional of dimension \(d\), and that
both \(\operatorname{id}_Y\) and \(\operatorname{id}_{Y'}\)
are \(\aA\)-test morphisms. If \(\aA=\rep\), assume additionally
that \(g\) is representable, so that the bivariant pullback
\(g^*\) is defined.

\begin{enumerate}
\renewcommand{\theenumi}{PD\arabic{enumi}}
\renewcommand{\labelenumi}{\textup{(\theenumi)}}
\setcounter{enumi}{3}
    \item\conditionlabel{itm:PD4}
    If \(g\) is flat of pure relative dimension \(e\), then
    \(Y'\) is equidimensional of dimension \(d+e\), and
    \[
        \mathrm{PD}_{X'\to Y'}\circ g^*
        =
        (g')^*\circ\mathrm{PD}_{X\to Y}
        \colon
        \CH^p_{\aA}(X\xrightarrow{f}Y;R)
        \longrightarrow
        \CH_{d+e-p}(X';R)\,.
    \]

    \item\conditionlabel{itm:PD5}
    Suppose that \(g\) is representable and l.c.i.\ of constant
    virtual codimension \(e\), equipped with its canonical
    obstruction theory. If \(\aA\in\{\rep,\algsp\}\), assume additionally that \(g\) is a local immersion; if \(\aA=\op\), assume additionally that \(g\) is an immersion. 
    Then \(Y'\) is equidimensional of dimension \(d-e\), and
    \[
        \mathrm{PD}_{X'\to Y'}\circ g^*
        =
        g^!\circ\mathrm{PD}_{X\to Y}
        \colon
        \CH^p_{\aA}(X\xrightarrow{f}Y;R)
        \longrightarrow
        \CH_{d-e-p}(X';R)\,,
    \]
    where
    \(g^!\colon\CH_*(X;R)\to\CH_{*-e}(X';R)\)
    is the refined Gysin pullback.
\end{enumerate}

We will show that $\mathrm{PD}^{\aA}_{X \to Y}$ is an isomorphism if $Y$ is smooth, following the approach in~\cite[\S~17.4]{Ful98}.

\begin{lemma}\label{lem:homology-cohomology}
    Let $\aA \in \{\OP, \rep,\algsp, \op\}$. If $X$ is stratified by global quotients, then
    $$
    \mathrm{PD}_{X \to \mathrm{pt}} : \CH^{-*}_{\aA}(X\to \mathrm{pt};R) \to \CH_{*}(X;R)
    $$
    is an isomorphism.
\end{lemma}

\begin{remark}
    Since the Poincar\'e duality map commutes with the restriction maps~\eqref{eqn: restriction-maps}, all these restriction maps are isomorphisms when the target $Y$ is a point. See~\S~\ref{sec:tests} for a more detailed study of the restriction maps.
\end{remark}
\begin{proof}[Proof of Lemma~\ref{lem:homology-cohomology}]
    The isomorphism in Lemma~\ref{lem:reduce-PD-qc} commutes with the Poincar\'e duality maps, so it is enough to treat the case where $X$ is quasi-compact. The inverse map assigns to $\beta \in \CH_d(X)$ the operational class
    $$
    \Psi(\beta)_{T \to \mathrm{pt}} : \gamma \in \CH_{*}(T) \mapsto \gamma \times \beta\in \CH_{*+d}(T\times X)\,.
    $$
    Here, $\times$ is the exterior product constructed in~\cite[Proposition~3.2.1]{Kre99}. Note that it is enough to consider test stacks that are quasi-compact by Lemma~\ref{lem:finite-infinite}. Compatibilities~\textup{(\conditionref{itm:C2})} and~\textup{(\conditionref{itm:C3})} follow because exterior product with $\beta$ commutes with flat pullback and special-fibre Gysin pullback in the test factor.

    For~\textup{(\conditionref{itm:C1})}, we must show that
    \[(h\times\operatorname{id}_X)_*(\gamma\times\beta)
    =(h_*\gamma)\times\beta
    \]
    for every proper representable morphism of tests $h:T_1\to T$ and every $\gamma\in\CH_*(T_1)$. When $\beta=[Z]$, with $Z\hookrightarrow X$ integral, exterior product with $[Z]$ is flat pullback along $T_1\times Z\to T_1$, followed by closed-immersion pushforward. The identity therefore follows from Lemma~\ref{lem:flat-proper-push} and functoriality of proper pushforward.

    In general, write $\beta=g_*(\pi^*)^{-1}\eta$, where
    $g:W\to X$ is projective, $\pi:E\to W$ is a vector bundle, and $\eta=\sum_i n_i[Z_i]$ is represented by a cycle on $E$. Exterior products commute with projective pushforward and vector-bundle pullback by their construction. Proper--flat base change and functoriality of pushforward therefore reduce the assertion to the preceding case.

    It is clear that $\mathrm{PD}\circ\Psi=\operatorname{id}$. To prove that $\Psi\circ\mathrm{PD}=\operatorname{id}$, we show that, for every $\theta\in\CH^{-m}_{\aA}(X\to\mathrm{pt})$, every $\aA$-test morphism $T\to\mathrm{pt}$, and every $\alpha\in\CH_*(T)$, we have
    \begin{equation}\label{eq:proof-of-PD}
    \theta_{T\to\mathrm{pt}}(\alpha)
    =
    \alpha\times
    \theta_{\mathrm{pt}\to\mathrm{pt}}([\mathrm{pt}])\,.
\end{equation}
    Let $Z\stackrel{i}\hookrightarrow T$ be an integral substack, and let $i_X : Z \times X \hookrightarrow T \times X = X_T$ be the induced map. Then, $u: Z \to \mathrm{pt}$ is an $\aA$-test morphism and it is flat; let $u_X : Z \times X \to X$ be its base change. We have
    $$
    \begin{aligned}
    \theta_{T\to \mathrm{pt}}(i_*([Z])) &= (i_X)_*(\theta_{Z\to \mathrm{pt}}([Z])) & (\text{by~(\conditionref{itm:C1})})\\
    &= (i_X)_*(\theta_{Z \to \mathrm{pt}}(u^*[\mathrm{pt}]))&\\
    &= (i_X)_*(u_X^* \theta_{\mathrm{pt}\to\mathrm{pt}}([\mathrm{pt}]))&(\text{by~(\conditionref{itm:C2})})\\
    &=(i_X)_* ([Z]\times \theta_{\mathrm{pt}\to \mathrm{pt}}([\mathrm{pt}]))&(\text{by definition of }\times )\\
    &=i_*[Z]\times \theta_{\mathrm{pt}\to \mathrm{pt}}([\mathrm{pt}])\,, & 
    \end{aligned}
    $$
    where we have used in the last equality the compatibility of pushforward with exterior product.
    For a general $\alpha\in\CH_*(T)$, we argue as at the beginning of the proof, writing
    \[
    \alpha=g_*(\pi^*)^{-1}\left(\sum_i n_i[Z_i]\right)\,,
    \]
    where $g:W\to T$ is projective, $\pi:E\to W$ is a vector bundle, and the $Z_i\subseteq E$ are integral closed substacks. Using~\textup{(\conditionref{itm:C1})} and~\textup{(\conditionref{itm:C2})}, together with the compatibility of exterior products with projective pushforward and vector-bundle pullback, reduces the desired identity to the case already proved.
\end{proof}

\begin{theorem}\label{thm:Poincare-duality}
Let $\aA\in\{\OP,\rep,\algsp,\op\}$, and let $f:X\to Y$
be a morphism that can be stratified by global quotients.
Assume that $Y$ is smooth of pure dimension $d$ and stratified
by global quotients. If $\aA=\algsp$, assume moreover that
$Y$ is an algebraic space; if $\aA=\op$, assume that $Y$ is
a scheme. Then the Poincar\'e duality map
\[
    \mathrm{PD}_{X\to Y}\colon
    \CH^p_{\aA}(X\xrightarrow{f}Y;R)
    \longrightarrow
    \CH_{d-p}(X;R)
\]
is an isomorphism for every $p\in\mathbb Z$.
\end{theorem}
\begin{proof}
    Throughout the proof, we assume that $\aA\neq\rep$. The case $\aA=\rep$ will follow from the case $\aA= \OP$ and Proposition~\ref{thm:comparison-1}.
    Just as in~\cite[Proof of Proposition~17.4.2]{Ful98}, one shows that composition with the canonical orientation of the flat morphism $g: Y \to \mathrm{pt}$ yields an isomorphism
    $$
    -\circ [g] : \CH^*_{\aA}(X\stackrel{f}\to Y) \to \CH^{*-d}_{\aA}(X\to \mathrm{pt})\,.
    $$
    The inverse is constructed using the canonical orientation of the diagonal $\Delta_Y:Y\to Y\times Y$. Since $Y$ is smooth, $\Delta_Y$ is l.c.i.; moreover, it is a regular local immersion when $Y$ is an algebraic space and a regular immersion when $Y$ is a scheme. Therefore, $[\Delta_Y]$ commutes with any $\aA$-operational class by Lemma~\ref{lem:extra-C3}. The proof uses formal properties of bivariant groups, together with the identities
    $$
[\Delta_Y]\circ[g_i]=1_Y\,,\qquad i=1,2\,,
    $$
    where $g_i : Y \times Y \to Y$ are the projections. The composition $\mathrm{PD}_{X \to \mathrm{pt}}\circ (-\circ [g])$ is $\mathrm{PD}_{X\to Y}$, so we conclude by Lemma~\ref{lem:homology-cohomology}.
\end{proof}
Combining Lemma~\ref{lem:homology-cohomology} and Theorem~\ref{thm:Poincare-duality}, we see that if $Y$ is smooth, the inverse of Poincar\'e duality is given by
\begin{equation}\label{eq:PD-inverse}
    \big((\mathrm{PD}_{X\to Y})^{-1} (\alpha)\big)_{T \to Y} (\gamma) = \Delta_{Y}^! (\gamma \times \alpha)\,,
\end{equation}
where $\gamma \in \CH_{*}(T)$ and $\Delta_Y^!$ is the refined Gysin pullback along the Cartesian diagram
$$
\begin{tikzcd}
	{X_T} & {T \times X} \\
	Y & {Y \times Y}
	\arrow[from=1-1, to=1-2]
	\arrow[from=1-1, to=2-1]
	\arrow[from=1-2, to=2-2]
	\arrow[from=2-1, to=2-2]
\end{tikzcd}
$$

\begin{proposition}[Commutativity]
\label{prop:orientation-centrality}
Assume that the ground field $k$ satisfies the following
resolution property: every integral finite-type algebraic
stack $T$ over $k$ stratified by global quotients admits a
proper birational morphism $\rho:\widetilde T\to T$,
representable by schemes, with $\widetilde T$ smooth and
integral.\footnote{This hypothesis holds in characteristic
zero; see the proof of~\cite[Corollary~C.7(b)]{BSI}.
Over a perfect field of positive characteristic, it would
also follow from the smooth-functorial
resolution theorem announced anonymously in December 2026;
see \emph{An overview of the Resolution Lean project:
statements and structure of the proofs}, available from
\url{https://www.math.ias.edu/~bhatt/resolutions/}.}
Let $\aA\in\{\OP,\rep,\algsp,\op\}$, and let
$f_i:X_i\to Y$, for $i=1,2$, be morphisms that can be
stratified by global quotients. Assume moreover that $f_1$
and $f_2$ are representable if $\aA\in\{\rep,\algsp\}$,
and representable by schemes if $\aA=\op$.

For any pair of classes
\[
    \theta_i\in\CH^{d_i}_{\aA}(X_i\xrightarrow{f_i}Y;R),
    \qquad i=1,2,
\]
one has
\[
    f_1^*(\theta_2)\circ \theta_1
    =
    f_2^*(\theta_1)\circ \theta_2
    \quad\text{in }
    \CH^{d_1+d_2}_{\aA}(X_1\times_Y X_2\to Y;R),
\]
where the two fibre products are identified by exchanging
their factors. In particular, $\CH^*_{\aA}(X)$ is a
commutative ring.
\end{proposition}

\begin{proof}
Write \(X_{12}:=X_1\times_Y X_2\). By
Lemma~\ref{lem:sgq-properties}, the morphism \(X_{12}\to Y\)
can be stratified by global quotients. By Corollary~\ref{cor:equality}, it suffices to prove that
the two classes agree on \([T]\) for every integral finite-type
\(\aA\)-test morphism \(u:T\to Y\). 

Suppose first that \(T\) is smooth, of dimension \(n\). Set
\[
    T_i:=X_i\times_Y T\,,\qquad
    p_i:T_i\to T\,,\qquad
    b_i:=u^*\theta_i\,,
\]
and write
\[
    \alpha_i:=(b_i)_{T\to T}([T])
        \in\CH_{n-d_i}(T_i)\,.
\]
The stacks \(T_i\) need not be of finite type. Exterior products
on these stacks are understood by restriction to finite-type
open substacks: for such opens \(U_i\subseteq T_i\),
\[
    (\alpha_1\times\alpha_2)|_{U_1\times U_2}
    =
    (\alpha_1|_{U_1})\times(\alpha_2|_{U_2})\,.
\]
The opens \(U_1\times U_2\) are cofinal among the finite-type
opens of \(T_1\times T_2\), so these prescriptions determine
the exterior product uniquely.

The inverse Poincar\'e duality construction in~\eqref{eq:PD-inverse} gives, for every \(\aA\)-test
morphism \(v:V\to T\) and every \(\gamma\in\CH_m(V)\),
\begin{equation}\label{eq:commutativity-diagonal}
    (b_i)_{V\to T}(\gamma)
    =
    \Delta_T^!(\gamma\times\alpha_i)
    \in\CH_{m-d_i}(V\times_T T_i)\,.
\end{equation}
Here \(\Delta_T^!\) denotes the refined Gysin pullback
of the representable l.c.i.\ morphism \(\Delta_T\),
associated with the Cartesian square
\[
\begin{tikzcd}
V\times_T T_i \arrow[r] \arrow[d] &
T \arrow[d,"\Delta_T"]\\
V\times T_i \arrow[r,"v\times p_i"'] &
T\times T.
\end{tikzcd}
\]
By the hypotheses on \(f_1\) and \(f_2\), the projections
\(p_i:T_i\to T\) are \(\aA\)-test morphisms.
Applying~\eqref{eq:commutativity-diagonal} with
\(V=T_1\), \(v=p_1\), and \(\gamma=\alpha_1\), and then
with \(V=T_2\), \(v=p_2\), and \(\gamma=\alpha_2\), gives
\begin{align*}
    \bigl(f_1^*(\theta_2)\circ \theta_1\bigr)_{T\to Y}([T])
    &=(b_2)_{T_1\to T}(\alpha_1)
      =\Delta_T^!(\alpha_1\times\alpha_2)\,,\\
    \bigl(f_2^*(\theta_1)\circ \theta_2\bigr)_{T\to Y}([T])
    &=(b_1)_{T_2\to T}(\alpha_2)
      =\Delta_T^!(\alpha_2\times\alpha_1)\,.
\end{align*}
Exchanging the factors of \(T\times T\) preserves
\(\Delta_T\), while exchanging the factors of
\(T_1\times T_2\) takes \(\alpha_1\times\alpha_2\) to
\(\alpha_2\times\alpha_1\). By invariance of refined Gysin
pullback under these isomorphisms, the two expressions agree
under the canonical identification $ T_1\times_T T_2
    \simeq T_2\times_T T_1
    \simeq X_{12}\times_Y T.$

Now let \(T\) be an arbitrary integral finite-type
\(\aA\)-test stack, not necessarily smooth.
By our assumptions on $k$, there exists a proper birational morphism representable by schemes
\[
    \rho:\widetilde T\longrightarrow T
\]
with \(\widetilde T\) smooth and integral. The stack \(\widetilde T\)
is also of finite type, since \(\rho\) is proper. The map $\rho$ is representable, so \(\widetilde{T}\) is stratified by quotient stacks by Lemma~\ref{lem:sgq-properties}  and \(\widetilde T\to Y\) is again an \(\aA\)-test morphism in every case. 

Since \(\rho\) is an isomorphism over a dense open substack, $\rho_*[\widetilde T]=[T].$
Let
\[
    \eta:=f_1^*(\theta_2)\circ \theta_1-f_2^*(\theta_1)\circ \theta_2\,,
\]
and denote the base change of \(\rho\) by \( \rho_{12}:X_{12}\times_Y\widetilde T
        \longrightarrow X_{12}\times_Y T.\)
Compatibility~\textup{(\conditionref{itm:C1})} and the smooth case give
\[
    \eta_{T\to Y}([T])
    =
    \eta_{T\to Y}\bigl(\rho_*[\widetilde T]\bigr)
    =
    (\rho_{12})_*
        \bigl(\eta_{\widetilde{T}\to Y}([\widetilde T])\bigr)
    =
    0\,.
\]
Corollary~\ref{cor:equality} therefore implies \(\eta=0\).
Taking \(f_1=f_2=\operatorname{id}_X\) proves the final
assertion.
\end{proof}

\section{Comparison of test theories}\label{sec:tests}

Fix $\aA,\aA' \in \{\OP,\rep,\algsp,\op\}$ with
$\aA'\subseteq\aA$, meaning that every $\aA'$-test morphism is an
$\aA$-test morphism. For a morphism $X\to Y$ that can be stratified
by global quotients, write
\[
    \mathsf{res}_{\mathsf{A}\to\mathsf{A}'}\colon
    \CH^*_{\aA}(X\to Y;R)\longrightarrow
    \CH^*_{\aA'}(X\to Y;R)
\]
for the restriction map. It is easy to verify that it satisfies the following compatibilities
with the operations~\eqref{eq:O1},~\eqref{eq:O2}, and~\eqref{eq:O3} constructed in~\S~\ref{subsec:basic-construction}

\begin{enumerate}
\renewcommand{\theenumi}{R\arabic{enumi}}
\renewcommand{\labelenumi}{\textup{(\theenumi)}}

\item\label{itm:res-product}
Let $X\to Y\to Z$ be composable morphisms that can be stratified
by global quotients. Assume that $Y\to Z$ is representable if
$\algsp\in\{\aA,\aA'\}$ and representable by schemes if
$\op\in\{\aA,\aA'\}$. Then for
$a\in\CH^*_{\aA}(X\to Y;R)$ and $b\in\CH^*_{\aA}(Y\to Z;R)$
one has
\[
    \mathsf{res}_{\mathsf{A}\to\mathsf{A}'}(a\circ b)
    =\mathsf{res}_{\mathsf{A}\to\mathsf{A}'}(a)
     \circ\mathsf{res}_{\mathsf{A}\to\mathsf{A}'}(b)\,.
\]

\item\label{itm:res-pushforward}
If $p\colon X\to W$ is proper and representable over $Y$, and
$X\to Y$ and $W\to Y$ can be stratified by global quotients, then
for $a\in\CH^*_{\aA}(X\to Y;R)$ one has
\[
    \mathsf{res}_{\mathsf{A}\to\mathsf{A}'}(p_*a)
    =p_*\mathsf{res}_{\mathsf{A}\to\mathsf{A}'}(a)\,.
\]

\item\label{itm:res-pullback}
Let $X\to Y$ be a morphism that can be stratified by global
quotients, let $g\colon Y'\to Y$ be a morphism, and set
$X'=X\times_Y Y'$. Assume that $g$ is representable if
$\rep\in\{\aA,\aA'\}$. Then for $a\in\CH^*_{\aA}(X\to Y;R)$
one has
\[
    \mathsf{res}_{\mathsf{A}\to\mathsf{A}'}(g^*a)
    =g^*\mathsf{res}_{\mathsf{A}\to\mathsf{A}'}(a)\,.
\]
\end{enumerate}

\begin{remark}
    Suppose that $f:X\to Y$ is a morphism and $\mathsf{A} \in \{\rep,\algsp,\op\}$ is such that the restriction map
    $$
    \mathsf{res}_{\OP\to \mathsf{A}} : \CH_\OP^*(X\stackrel{f}\to Y;R)\to \CH^*_{\mathsf{A}}(X\stackrel{f}\to Y;R)
    $$
    is an isomorphism. We obtain the following consequences, which a priori would not be clear from the definitions
    \begin{itemize}
        \item[(i)] Any bivariant class $\theta \in \CH^*_{\mathsf{A}}(X\stackrel{f}\to Y)$ satisfies compatibility~(\conditionref{itm:C3}) with any virtual pullback along a morphism of DM type (cf. Lemma~\ref{lem:extra-C3}).
        \item[(ii)] Any bivariant class $\theta \in \CH^p_{\mathsf{A}}(X\stackrel{f}\to Y)$ determines a Gysin pullback
        $$
        f^!_{\theta} : \CH_*(Y;R) \to \CH_{*-p}(X;R)\,.
        $$
        In particular, the Poincar\'e duality map~\eqref{eq:PD} can be defined, and it is an isomorphism whenever $Y$ is smooth.
    \end{itemize}
\end{remark}

\subsection{Auxiliary lemmas}

In~\cite[Proposition~3.4.2]{Kre99} it is shown that if $X$ is an algebraic stack of dimension $d$, then $\CH_{>d}(X) =0$ (even though cycles can live on a vector bundle over a projective morphism to $X$). We show that the analogous expectation holds in degree $d$, i.e. that the dimension $d$ cycle classes should be the irreducible components of $X$.

\begin{lemma}\label{lem:top-dim}
    Let $X$ be an equidimensional quasi-compact stack of dimension $d$, stratified by global quotients. Then for any coefficient ring $R$, all the maps
    $$
    \bigoplus_{\substack{X_ i \subset X\\\text{ irr. comp.}}}R[X_i] = \mathsf{Z}_{d}(X;R) \to \CH^\circ_{d}(X;R) \to \CH_{d}(X;R)
    $$
    are isomorphisms. In particular, if $q: U \to X$ is flat and surjective of relative dimension $e$, the pullback
    $$
    q^*: \CH_{d}(X;R) \to \CH_{d+e}(U;R)
    $$
    is injective when $R = \mathbb Z, \mathbb Q$.
\end{lemma}
\begin{proof}
    Let $Z\subset X$ be the locus of points that belong to at least two irreducible components. Then $Z$ has dimension $<d$, so $\CH_d(Z)=0$ by~\cite[Proposition~3.4.2]{Kre99}, and by the excision sequence~\cite[Proposition~2.3.6]{Kre99}, we see that $\CH_d(X)\to \CH_d(X\smallsetminus Z)$ is an isomorphism. Then, we can break $X\smallsetminus Z$ into its connected components, so we may assume that $X$ is integral, and it is enough to prove that $\CH_d(X;R) = R[X]$ in this case. In fact, by the same argument, one can assume that $X$ is a global quotient. In this case, by~\cite[Theorem~2.1.12(iii)]{Kre99}, the Chow groups agree with those defined by Edidin--Graham in~\cite{EdidinGraham1998}, and Lemma~\ref{lem:top-dim} is clear.

    Injectivity follows because under the identifications of the Lemma, pullback is induced by multiplication by multiplicities, which are non-zero in $\mathbb Z$ or $\mathbb Q$.
\end{proof}

\begin{lemma}\label{lem:generalized-bir}
    Suppose that $S$ is a pure-dimensional stack that can be stratified by global quotients, and $f: X \to S$, $g:Y \to S$ are flat morphisms of relative dimensions $d$ and $e$ respectively, that can be stratified by global quotients. Suppose that there exists a proper representable morphism $\nu : X \to Y$ over $S$. Then, for every $\mathsf{A} \in \{\OP,\rep,\algsp,\op\}$
    \begin{itemize}
        \item[(a)] If $d>e$, then $\nu_* \theta_f=0$ in $\CH^{-d}_{\aA}(Y \stackrel{g}\to S;R)$ for any $R$.
        \item[(b)] If $d=e$ and $\nu_*[X] = k[Y]$ in $\CH_{\dim(Y)}(Y; \mathbb Z)$ where $k \in \Z$, then $\nu_* \theta_f = k\theta_g$ in $\CH^{-d}_{\aA}(Y \stackrel{g}\to S;R)$ for any $R$.
    \end{itemize}
    If $\nu$ is proper, of DM type (so $k$ might be rational), the same conclusions hold with $R= \mathbb Q$.
\end{lemma}
\begin{proof}
Since the canonical orientation of a flat pullback sends fundamental classes to fundamental classes, by Corollary~\ref{cor:equality}, it is enough to check that for every quasi-compact integral test stack $V\to S$,
\begin{equation}\label{eq:universal-degree}
    (\nu_V)_*[X_V]=k[Y_V]
\end{equation}
as cycles on $Y_V$ (where $k=0$ covers case (a)). Since $V \to S$ factors through a quasi-compact open of $S$, we can assume that $S$ is quasi-compact, and by the definition of $\CH_*$ as a limit and Lemma~\ref{lem:reduce-PD-qc}, we can also assume that $Y$ is quasi-compact, so $X$ is also quasi-compact because $\nu$ is proper.

Since $f$ and $g$ are flat of relative dimensions $d$ and $e$, $X_V$ and $Y_V$ are equidimensional of dimensions $\dim(V)+d$ and $\dim(V)+e$. Therefore, if $d>e$, we have
$$
(\nu_V)_*[X_V] \in \CH_{\dim(V) +d} (Y_V;R)\,,
$$
which vanishes by~\cite[Proposition~3.4.2]{Kre99}.

If $d=e$, note that the hypothesis $\nu_*[X] = k[Y]$ holds on $\mathsf{Z}_{\dim(S) + d}(Y)$ by Lemma~\ref{lem:top-dim}. 
Since $f$ and $g$ are flat of constant relative dimension $d$, any generic point of $X$ or $Y$ maps to a generic point of $S$, so by Lemma~\ref{lem:top-dim}, we can write
$$
\CH_{\dim(S)+d}(Y) = \bigoplus_{\substack{S_i \subset S\\\text{irr. comp.}}} \bigoplus_{\substack{Y \supset Y_j \mapsto S_i\\\text{irr. comp.}}} \mathbb Z[Y_j] = \bigoplus_{\substack{S_i \subset S\\\text{irr. comp.}}}\CH_{\dim(S)+d}(Y_{S_i})\,.
$$
Therefore, the equality~\eqref{eq:universal-degree} holds when $V$ is the reduction of an irreducible component of $S$. Since every integral test $V$ maps into one of the irreducible components, and the map factors through the reduction, we can assume that $S$ is integral.

Now suppose that $Z\subsetneq  S$ is an integral subvariety, and let $\widetilde{S} = \mathrm{Bl}_Z S$, and call $i:E\hookrightarrow \widetilde{S}$ the exceptional divisor. Since $\widetilde{S}\to S$ is birational, it is clear that~\eqref{eq:universal-degree} holds for $V = \widetilde{S}$. If we apply refined Gysin pullback $i^!$ to this equality and use compatibility of Gysin pullback with flat pullback and proper pushforward,~\eqref{eq:universal-degree} holds for $V=E$ (although $E$ need not be integral, it is equidimensional, so the equality makes sense). Again, since $f$ and $g$ are flat~\eqref{eq:universal-degree} holds when $V$ is any irreducible component of $E$. There is one irreducible component $E'$ of $E$ that dominates $Z$. By generic flatness~\cite[\href{https://stacks.math.columbia.edu/tag/06QS}{Tag~06QS}]{Stacks}, there are (dense) open subschemes $U_{E'}\subset E'$ and $U_Z\subset Z$ such that $U_{E'}\to U_Z$ is flat. We know that~\eqref{eq:universal-degree} holds for $U_{E'}$, so it holds for $U_Z$ by Lemma~\ref{lem:top-dim} and the compatibility of flat pullback and proper pushforward. Since $U_Z\subset Z$ is dense and $f,g$ are flat, every irreducible component of $X_Z$ and $Y_Z$ meets an irreducible component of $X_{U_Z}$ and $Y_{U_Z}$, respectively, so~\eqref{eq:universal-degree} holds for $V=Z$. For any integral $V$, let $Z \subset S$ be the closure of its image, which is a subvariety since $V$ is integral. By the same argument using generic flatness,~\eqref{eq:universal-degree} holds on a dense open subset of $V$, so it holds on all of $V$.
\end{proof}

\begin{corollary}\label{cor:bir-squares}
    Consider a commutative diagram
    \begin{equation}\label{eq:first-square}
    \begin{tikzcd}
	{  {W}} & { {X}} \\
	{ {Y}} & { {Z}}
	\arrow["q", from=1-1, to=1-2]
	\arrow["p"', from=1-1, to=2-1]
	\arrow["f", from=1-2, to=2-2]
	\arrow["g"', from=2-1, to=2-2]
    \end{tikzcd}
    \end{equation}
    where $f$ and $p$ are flat, proper, representable of relative dimension $d$ and can be stratified by global quotients, and $Y$ is equidimensional and can be stratified by global quotients. In this case, the fibre product $X\times_Z Y$ is equidimensional of dimension $\dim(Y) +d$. Assume that the map to the fibre product
    $$
    \nu : W \to X \times_Z Y
    $$
    is proper, representable and \emph{birational}, in the sense that $\nu_*[W] = [X \times_Z Y]$. Let
        \begin{equation*}
        \begin{tikzcd}
    	{  {W'}} & { {X'}} \\
    	{ {Y'}} & { {Z'}}
    	\arrow["q'", from=1-1, to=1-2]
    	\arrow["p'"', from=1-1, to=2-1]
    	\arrow["f'", from=1-2, to=2-2]
    	\arrow["g'"', from=2-1, to=2-2]
        \end{tikzcd}
        \end{equation*}
        be the base change of~\eqref{eq:first-square} by any map $\pi_{Z} :   Z' \to   Z$. Then, the base change identity
        $$
        (g')^* \circ (f')_! = (p')_! \circ (q')^* : \CH_{\OP}^*(X';R) \to \CH^*_{\OP}(Y';R)
        $$
        holds, where $(f')_!$ and $(p')_!$ are the Gysin pushforwards naturally associated to the proper, flat and representable maps $f'$ and $p'$, respectively, see Construction~\ref{con:gysin-pushforward}.
\end{corollary}
\begin{proof}
    Denote the induced map $X\times_Z Y \to Y$ by $r$. Let $\theta_f \in \CH^*_{\OP}(X \stackrel{f}\to Z)$, $\theta_p \in \CH^*_{\OP}(W\to Y)$ be the canonical orientation classes of $f$ and $p$. By Lemma~\ref{lem:generalized-bir}, $\nu_*\theta_p = g^* \theta_f$.

    Let $\pi_{  Y}:   Y' \to   Y$ be the base change of $\pi_{  Z}$. We have
    $$
    (g')^*\theta_{f'} = (g')^*(\pi_{  Z}^*\theta_f) = \pi_Y^* g^* \theta_f = \pi_Y^* \nu_* \theta_p = (\nu')_*\pi_Y^*\theta_p = (\nu')_* \theta_{p'}\,,
    $$
    where $\nu' : W' \to X' \times_{Z'} Y'$.
    Let $r' : X' \times_{Z'}Y' \to Y'$ and $s' :X' \times_{Z'}Y' \to X'$ be the natural maps. Unravelling the definitions and using the axioms in~\cite[\S~17.2]{Ful98}, for any $\gamma \in \CH^*_{\OP}(X')$, we have
    $$
    \begin{aligned}
    (g')^*\circ (f')_! (\gamma) & = (g')^*((f')_*(\gamma \circ \theta_{f'}))&(\text{by definition})\\
    &= (r')_*(g')^* (\gamma \circ \theta_{f'})& (\text{by $\mathrm{A}_{23}$})\\
    &= (r')_*((s')^* \gamma \circ (g')^*\theta_{f'})& (\text{by $\mathrm{A}_{13}$})\\
    &= (r')_*((s')^* \gamma \circ (\nu')_* \theta_{p'})& (\text{by above})\\
    &= (r')_*(\nu')_*((\nu')^*(s')^* \gamma \circ  \theta_{p'})& (\text{by $\mathrm{A}_{123}$})\\
    &=(p')_*((q')^*\gamma \circ \theta_{p'}) & (\text{by $\mathrm{A}_2$ and $\mathrm{A}_3$})\\
    &=(p')_! \circ (q')^* (\gamma) & (\text{by definition})\,.
    \end{aligned}
    $$
\end{proof}

\subsection{Flatification by blowups}
In this section, we use flatifications to show that $\mathsf{res}_{\OP\to \rep}$ is an isomorphism. We review the construction.
\begin{construction}\label{con:flatification}
    Suppose that $f:W \to Z$ is a dominant morphism, where $W$ is an algebraic stack and $Z$ is a reduced stack, and both are quasi-separated and of finite type over $k$. By generic flatness~\cite[\href{https://stacks.math.columbia.edu/tag/06QS}{Tag~06QS}]{Stacks}, there is a dense open $U \subset Z$ such that $f$ is flat on $U$. A \emph{flatification} of $W \to Z$ is a blowup $Z' \to Z$ whose centre is disjoint from $U$ such that the strict transform\footnote{The strict transform is the schematic closure (\cite[\href{https://stacks.math.columbia.edu/tag/0CMI}{Tag~0CMI}]{Stacks}) of $W\times_ZU$ inside $W\times_Z Z'$} $W'$ of $W$ in $Z'$ is flat over $Z'$.
    We say that the blowup $Z'\to Z$ \emph{flatifies} $W$. By a celebrated theorem of Raynaud--Gruson~\cite[Theorem~5.2.2]{RaynaudGruson}, flatifications always exist when $W$ and $Z$ are schemes. The same result holds in our setup by~\cite[Theorem~2.2]{HoyoisKrishna2019}; see also~\cite[\href{https://stacks.math.columbia.edu/tag/0CQ4}{Tag~0CQ4}]{Stacks} for the case when $Z$ is an algebraic space.
    
    Note that, once $W'\to Z'$ is flat, any further blowup
    $Z''\to Z'$ whose centre is disjoint from the inverse image of $U$
    leaves the base change $W'\times_{Z'}Z''\to Z''$ flat.
    By~\cite[\href{https://stacks.math.columbia.edu/tag/0865}{Tags~0865} and~\href{https://stacks.math.columbia.edu/tag/0868}{0868}]{Stacks}, this fibre product coincides with the strict transform of
    $W$ over $Z''$. Since any two $U$-admissible blowups of $Z$
    are dominated by a third $U$-admissible blowup, any two flatifications have a common roof.
\end{construction}

\begin{proposition}\label{thm:comparison-1}
    For any morphism $f:X \to Y$, where $X$ and $Y$ are stratified by global quotients, the restriction
    $$
    \mathsf{res}_{\OP\to \rep} : \CH^*_{\OP}(X\stackrel{f}\to Y;R) \to \CH^*_{\rep}(X\stackrel{f}\to Y;R)
    $$
    is an isomorphism. If $Y$ is a scheme, then $\mathsf{res}_{\algsp \to \op}$ is also an isomorphism.
\end{proposition}

The main idea of the proof is that by Construction~\ref{con:flatification}, for every test stack $T \to Y$, there is a (proper, birational) modification $T'\to T$ such that $T' \to Y$ factors through a flat morphism onto a representable test $Z \to Y$. Therefore, compatibilities with flat pullback and proper pushforward uniquely determine how an operational class with representable tests can be extended to $T$.

\begin{proof}
    We prove that $\mathsf{res}_{\OP\to \rep}$ is an isomorphism. The proof of the second part follows the same path, see the end of the proof.
    
    Fix a bivariant class $\theta \in \CH^{p}_{\rep}(X\stackrel{f}\to Y)$. By Lemma~\ref{lem:finite-infinite}, we only need to consider test stacks $T \to Y$ of finite type and stratified by global quotients. If $V\subset T$ is an integral substack, let $Z \subset Y$ be the reduced closure of the image of $V\to Y$. Form a diagram
    $$\begin{tikzcd}
	& {V_X} & {V_X'} && V & {V'} \\
	{T_X} & {Z_X} & {Z_X'} & T & Z & {Z'} \\
	& X &&& Y
	\arrow["{i_X}"', hook, from=1-2, to=2-1]
	\arrow[from=1-2, to=2-2]
	\arrow["{\rho_X}"', from=1-3, to=1-2]
	\arrow["{h'_X}", from=1-3, to=2-3]
	\arrow["i"', hook, from=1-5, to=2-4]
	\arrow[from=1-5, to=2-5]
	\arrow["\rho"', from=1-6, to=1-5]
	\arrow["{h'}", from=1-6, to=2-6]
	\arrow[from=2-1, to=3-2]
	\arrow[hook, from=2-2, to=3-2]
	\arrow[from=2-3, to=2-2]
	\arrow[from=2-3, to=3-2]
	\arrow[from=2-4, to=3-5]
	\arrow[hook, from=2-5, to=3-5]
	\arrow[from=2-6, to=2-5]
	\arrow[from=2-6, to=3-5]
	\arrow["f"', from=3-2, to=3-5]
\end{tikzcd}
    $$
    where $h' : V' \to Z'$ is a flatification of $V \to Z$, and the maps on the left are the base change of the corresponding maps on the right along $f$. Crucially, $Z'$ is representable over $Y$, and since $Y$ is stratified by global quotients, $Z'$ is also stratified by global quotients by~(\conditionref{itm:SGQ3}). Throughout the rest of the proof, we will perform several constructions over $Y$. We will denote the base change along \(f\) of these constructions (whether it is a stack over $Y$ or a morphism of stacks over $Y$) with a subscript $X$ (contrary to the notation in the rest of the paper, where the base change of $T\to Y$ was denoted by $X_T$).
    
    We define
    \begin{equation}\label{eq:assignement}
    \theta^{\OP}_{T \to Y} ([V]) := (i_X)_* (\rho_X)_* (h'_X)^*(\theta_{Z' \to Y}([Z']))\in \CH_{\dim(V)-p}(T_X)\,.
    \end{equation}
    Note that if \(\theta\) in fact comes from an operational Chow class defined on test stacks, then it automatically satisfies Equation~\eqref{eq:assignement}. Together with Claims~1--5 below, this shows that the assignment in~\eqref{eq:assignement} defines an inverse to $\mathsf{res}_{\OP \to \rep}$.
    
    \textbf{Claim 1:} The definition does not depend on the choice of flatification.

    \noindent By the remark at the end of Construction~\ref{con:flatification}, it is enough to consider the case when $\nu: Z'' \to Z'$ is a further blowup. Let $h'' : V'' = V' \times_{Z'}Z''\to Z''$. Then
    $$
    \theta_{Z' \to Y}([Z']) = \theta_{Z'\to Y}(\nu_*[Z'']) = (\nu_X)_*(\theta_{Z''\to Y}([Z'']))
    $$
    because $\theta$ satisfies compatibility~(\conditionref{itm:C1}) with pushforward. By the commutativity of flat pullback and proper pushforward (Lemma~\ref{lem:flat-proper-push}), we have
    $$
    \begin{aligned}
        (i_X)_* (\rho_X)_* (h'_X)^*(\theta_{Z' \to Y}([Z'])) &= (i_X)_* (\rho_X)_* (h'_X)^* (\nu_X)_*\theta_{Z''\to Y}([Z''])\\
        &=(i_X)_*(\rho_X)_*(\nu_{V,X})_* (h''_X)^* \theta_{Z''\to Y}([Z''])\,,
    \end{aligned}
    $$
    where $\nu_{V,X} : V''_X \to V'_X$, and the claim follows from functoriality of proper pushforward.

    \smallskip Therefore,~\eqref{eq:assignement} extends linearly to a collection of well-defined linear maps
    $$
    \theta^{\OP}_{T\to Y} : \mathsf{Z}_*(T) \to \CH_{*-p}(T_X)\,.
    $$
    
    \smallskip \textbf{Claim 2:} If $T\to Y$ is representable and $T$ is quasi-compact, then $(\theta^{\OP})_{T\to Y}([V]) = \theta_{T \to Y}([V])$.
    
    \noindent This is clear since $i_* \rho_* (h')^* [Z'] = [V]$, and $\theta$ satisfies compatibilities~(\conditionref{itm:C1}) and~(\conditionref{itm:C2}) with proper pushforward and flat pullback of representable tests.

    \smallskip\textbf{Claim 3:} The maps \(\theta^{\OP}\) satisfy
    cycle-level compatibility with pushforward along closed immersions.
    More precisely, let \(i:T_0\hookrightarrow T\) be a closed immersion
    of finite-type test stacks over \(Y\), and let
    \(i_X:(T_0)_X\hookrightarrow T_X\) be its base change. Then
    \[
    \theta^{\OP}_{T\to Y}\circ i_*
    =
    (i_X)_*\circ\theta^{\OP}_{T_0\to Y}
    \colon
    \mathsf Z_k(T_0)\longrightarrow\CH_{k-p}(T_X)\,.
    \]
    Here \(i_*\) is pushforward on cycle groups.

    \noindent It suffices to check this on \([V]\), where
    \(j:V\hookrightarrow T_0\) is an integral closed substack.
    The morphism \(V\to Y\) is the same whether \(V\) is viewed as a
    substack of \(T_0\) or of \(T\), so we may use the same flatification
    in both applications of~\eqref{eq:assignement}.

    \smallskip \textbf{Claim 4:} Suppose $U \to S \to Y$ are morphisms, where $S$ is of finite type, $S \to Y$ is representable, $U$ is a finite type stack, stratified by global quotients and $h :U \to S$ is flat of relative dimension $d$. Then 
    \begin{equation}\label{eq:partial-flat-pull}
    \theta^{\OP}_{U\to Y}\circ h^* = h_X^*\circ \theta_{S\to Y} :  \mathsf{Z}_{*}(S)\to \CH_{*+d-p}(U_X)\,,
    \end{equation}
    where $h^* : \mathsf{Z}_* (S) \to \mathsf{Z}_{*+d}(U)$ is the cycle-valued pullback.
    
    \noindent By commutativity of proper pushforward and flat pullback (Lemma~\ref{lem:flat-proper-push}), Claim 3 and compatibility~(\conditionref{itm:C1}) for $\theta$, we can assume that $S$ is integral, and that we only need to check $\eqref{eq:partial-flat-pull}$ on $[S] \in \mathsf{Z}_*(S)$. Let $Z$ be the closure of the reduced image of $S$ in $Y$. Let $U_1, \ldots , U_k$ be the reduced stacks underlying the irreducible components of $U$, and let $m_1, \ldots , m_k$ be their multiplicities, so that $h^*[S] = \sum m_i [U_i]$. By the hypothesis on $h$, each of them has dimension $\dim(S)+d$ and dominates $S$, so they dominate $Z$. 
    Let $Z' \to Z$ be a blowup which flatifies $S$ and each $U_i$, and denote by $S'$ and $U_i'$ their strict transforms. Let $U'$ be the strict transform of $U$ under $Z'\to Z$, viewed as
a closed substack of $U\times_Z Z'$, so that there are inclusions
$j_i : U'_i \hookrightarrow U'$.
Let $q_i : U_i' \to S'$ be the resulting morphisms.
Let $Z^\circ\subseteq Z$ be the common dense open used in the
flatification. By definition, $S'$ and $U'$ are the schematic
closures of $S\times_Z Z^\circ$ and $U\times_Z Z^\circ$ inside
$S\times_Z Z'$ and $U\times_Z Z'$, respectively.
The morphism
\[
    h\times_Z Z' : U\times_Z Z'\longrightarrow S\times_Z Z'
\]
is flat, being a base change of $h$, and the inverse image of
$S\times_Z Z^\circ$ is $U\times_Z Z^\circ$.
Since schematic closure commutes with flat base change~\cite[\href{https://stacks.math.columbia.edu/tag/0CMK}{Tag~0CMK}]{Stacks}, the inverse image of $S'$ is therefore
$U'$. Thus
\[
    U'
    =
    (U\times_Z Z')\times_{S\times_Z Z'}S'
    \cong U\times_S S'\,,
\]
so $h': U'\to S'$ is flat, being a base change of $h$.
Moreover, $U_i'$ are the (reduced) irreducible components of $U'$,
and they have the same multiplicities $m_i$ (since these can be read
off away from the centre of the blowup $Z'\to Z$).
    Denote by $\rho : U' \to U$, $\varrho : S' \to S$ and $g:S'\to Z'$ the obvious maps, and let
    $$
    j : U'' :=\bigsqcup_{i=1}^{k}\bigsqcup_{j=1}^{m_i} U_i'\to U'\,, \quad q : U'' \to Z'
    $$
    be the morphisms induced by the $j_i$ and $q_i$. Then $j_*[U''] = [U']$, so we can apply Lemma~\ref{lem:generalized-bir}. We base change all these maps to $X$ and denote the resulting spaces and morphisms with an $X$ subscript. Then, we have
    \begin{align*}
    \theta^{\mathsf{OP}}_{U\to Y}(h^*[S])
    &=(\rho_X)_* (j_X)_* q_X^* \theta_{Z'\to Y}([Z']) & (\text{by  definition of }\theta^{\OP})\\
    &=(\rho_X)_* (g_X\circ h'_X)^* \theta_{Z'\to Y}([Z'])&(\text{by Lemma~}\ref{lem:generalized-bir})\\&=(\rho_X)_*(h'_X)^*g_X^*\theta_{Z'\to Y}([Z']) & (\text{by functoriality of pullback})\\
    &=h_X^*(\varrho_X)_*g_X^*\theta_{Z'\to Y}([Z'])&(\text{by Lemma~}\ref{lem:flat-proper-push})\\
    &=h_X^*\theta_{S\to Y}([S])&(\text{by~(\conditionref{itm:C1}),~(\conditionref{itm:C2}) for }\theta)\,.
    \end{align*}
    
    \textbf{Claim 5:} The construction satisfies the hypotheses of Lemma~\ref{lem:reconstruct}.
    
    \noindent We check compatibility~(\conditionref{itm:C1}) with proper pushforward. Let $a:W\to T$ be a proper representable morphism of test stacks. Since $\theta^{\OP}$ and proper pushforward are linear on cycle groups, it is enough to verify~(\conditionref{itm:C1}) on a cycle $j_*[W_0]$, where $j:W_0\hookrightarrow W$ is an integral closed substack. Let $i:V\hookrightarrow T$ be the reduced closure of the image of $a\circ j$. Let $b: W_0 \to V$ be the induced map and assume compatibility~(\conditionref{itm:C1}) for $b$ and $[W_0]$. By Claim~3, applied to the closed immersions
$j:W_0\hookrightarrow W$ and $i:V\hookrightarrow T$, and using
$a\circ j=i\circ b$, we have
\begin{align*}
(a_X)_*\theta^{\OP}_{W\to Y}\bigl(j_*[W_0]\bigr)
&=(a_X)_*(j_X)_*
  \theta^{\OP}_{W_0\to Y}([W_0])
  &(\text{by Claim~3})\\
&=(i_X)_*(b_X)_*
  \theta^{\OP}_{W_0\to Y}([W_0])
  &(\text{by functoriality of pushforward})\\
&=(i_X)_*
  \theta^{\OP}_{V\to Y}\bigl(b_*[W_0]\bigr)
  &(\text{by~(\conditionref{itm:C1}) for $b$ and $[W_0]$})\\
&=\theta^{\OP}_{T\to Y}
  \bigl(i_*b_*[W_0]\bigr)
  &(\text{by Claim~3})\\
&=\theta^{\OP}_{T\to Y}
  \bigl(a_*j_*[W_0]\bigr)&(\text{by functoriality of pushforward}).
\end{align*}
Since the cycles $j_*[W_0]$, with
$W_0\subseteq W$ integral, generate $\mathsf Z_*(W)$, we conclude~(\conditionref{itm:C1}) in general. We may therefore
assume that $W$ and $V=T$ are integral, that $a:W\to V$ is dominant,
and that the cycle under consideration is $[W]$. Write $a_*[W]=d[V]$ for some $d\in\mathbb Z_{\geq 0}$.
Both $V$ and $W$ have the same closed reduced image $Z$ in $Y$, so we can find a blowup $Z' \to Z$ and flatifications $h: V' \to Z'$, $g: W' \to Z'$. Let $\rho:V' \to V$ and $\varrho : W'\to W$ be the induced birational maps. The morphism $a$ extends to $a' : W'\to V'$ and $(a')_*[W'] = d[V']$. 
    Then
    \begin{align*}
    (a_X)_*\theta^{\OP}_{W\to Y} ([W]) &= (a_X)_*(\varrho_X)_*(g_X)^*\theta_{Z'\to Y}([Z']) &(\text{by definition \eqref{eq:assignement} of $\theta^\OP$})\\
    &=(\rho_X)_*(a'_X)_*(g_X)^*\theta_{Z'\to Y}([Z'])&(\text{by functoriality of pushforwards})\\
    &= d\,(\rho_X)_* (h_X)^*\theta_{Z'\to Y}([Z'])&(\text{by Lemma \ref{lem:generalized-bir}})\\
    &=d \theta^{\OP}_{V \to Y}([V])&(\text{by definition \eqref{eq:assignement} of $\theta^\OP$})\\
    &= \theta_{V\to Y}^{\OP}(a_*[W])\,.
    \end{align*}

    \noindent Now we check compatibility~(\conditionref{itm:C2}) with flat pullback. Let $f:T \to V$ be a flat morphism of test stacks of finite type, and let $f_X : T_X\to V_X$ be its base change along $f$. By Claim 3, we can assume that $V$ is integral, and test on $[V] \in \mathsf{Z}_{\dim(V)}(V)$. Let $Z \subset Y$ be the reduced image of $T\to Y$, write $g: T \to Z$ for the induced map, and let $Z' \to Z$ flatify $V$. Let $V'$ and $T'$ be the strict transforms of $V$ and $T$ in $Z'$. Using~\cite[\href{https://stacks.math.columbia.edu/tag/0CMK}{Tag~0CMK}]{Stacks}, as above we see that $f' : T'\to V'$ is flat, the square
    $$
    \begin{tikzcd}
	T & V \\
	{T'} & {V'}
	\arrow["f", from=1-1, to=1-2]
	\arrow["\rho", from=2-1, to=1-1]
	\arrow["{f'}", from=2-1, to=2-2]
	\arrow["\varrho"', from=2-2, to=1-2]
\end{tikzcd}
    $$
    is Cartesian and the composite  $h = g'\circ f' : T'\to Z'$ is flat. Denote the base changes of the constructions made so far with the subscript $X$. We have
    \begin{align*}
        \theta^{\OP}_{T\to Y}(f^*[V]) & = \theta_{T\to Y}^{\OP} (\rho_*(h^*[Z']))&(\text{since }T'\to T\text{ is birational})\\&=(\rho_X)_*\theta^{\OP}_{T'\to Y} (h^*[Z'])&(\text{by~(\conditionref{itm:C1}) for }\theta^{\OP}) \\
        &=(\rho_X)_*h_X^* (\theta_{Z'\to Y}([Z']))&(\text{by Claim 4})\\
        &= (\rho_X)_*(f'_X)^*(g'_X)^* (\theta_{Z'\to Y}[Z'])&(\text{by functoriality of pullback})\\
        &= f_X^* (\varrho_X)_*(g'_X)^*(\theta_{Z'\to Y}[Z'])&(\text{by Lemma~}\ref{lem:flat-proper-push})\\
        &= f_X^* \theta^{\OP}_{V\to Y}([V]) & (\text{by definition \eqref{eq:assignement} of }\theta^{\OP})\,.
    \end{align*}

    \noindent We check compatibility~(\conditionref{itm:C3}). By Claim 3, it is enough to consider an integral test $V \to Y$ with a morphism $V \to \mathbb A^1$. Let $V_0$ be the fibre over $i:\{0\}\hookrightarrow \mathbb A^1$. We want to show that
    \begin{equation}\label{eq:goal-C3-schemes}
        i^! \theta_{V\to Y}^{\OP}([V]) = \theta_{V_0\to Y}^{\OP}(i_{\mathsf{Z}}^![V])\,.
    \end{equation}
    If $V$ is contained in the fibre over $0$, then
$i_{\mathsf Z}^![V]=0$ by definition. The left-hand side is also supported over the special fibre over $0$ and thus vanishes
by the excess-intersection formula, since the normal bundle of $\{0\}\hookrightarrow\mathbb A^1$ is trivial. We may therefore
assume that $V$ is not contained in the fibre over $0$.

     Let $Z$ be the schematic image of $V$ in $Y\times \mathbb A^1$ (which is not contained in the fibre over $0$ by the assumption on $V$), and let $Z'\to Z$ be a blowup that flatifies $V$. Note that $Z'\to Y$ is representable. 
    Let $h:V'\to Z'$ be the strict transform of $V$, and let $V'_0$ and $Z_0'$ be the fibres over $0$. Write $\rho : V' \to V$, $\rho_0 :V_0'\to V_0$ and $h_0 : V_0'\to Z_0'$ for the induced maps. We have cycle-theoretic Gysin pullback maps
    $$
    i_{\mathsf{Z}}^! : \mathsf{Z}_*(V) \to \mathsf{Z}_{*-1}(V_0)\,,\quad i_{\mathsf{Z}}^! : \mathsf{Z}_*(V') \to \mathsf{Z}_{*-1}(V_0')\,, \quad i_{\mathsf{Z}}^! : \mathsf{Z}_*(Z') \to \mathsf{Z}_{*-1}(Z'_0)\,,
    $$
    and $(\rho_0)_*[V'_0] =(\rho_0)_*i_{\mathsf{Z}}^!([V']) = i_{\mathsf{Z}}^!([V]) $, see~\cite[\href{https://stacks.math.columbia.edu/tag/02TA}{proof of Tag~02TA}]{Stacks}; the relevant commutative algebra fact is~\cite[\href{https://stacks.math.columbia.edu/tag/02ST}{Tag~02ST}]{Stacks}. We obtain
    \begin{equation}\label{eq:pull-middle-step}
        (\rho_0)_*h_0^*\,i_{\mathsf Z}^![Z']=(\rho_0)_*h_0^*[Z'_0]=i_{\mathsf Z}^![V]\,.
    \end{equation}
    Then,
    \begin{align*}
    i^!\theta^{\OP}_{V \to Y}([V]) &= i^! (\rho_X)_* h_X^* \theta_{Z'\to Y}([Z'])&(\text{by Claim 4 and~(\conditionref{itm:C1}) for }\theta^{\OP})\\
    &= (\rho_{0,X})_*h_{0,X}^* i^! \theta_{Z'\to Y}([Z']) \\
    &=(\rho_{0,X})_*h_{0,X}^*\theta_{Z'_0\to Y}(i_{\mathsf{Z}}^![Z'])&(\text{by~(\conditionref{itm:C3}) for } \theta)\\
    &= \theta_{V_0\to Y}^{\OP}\big((\rho_0)_* h_0^* i_{\mathsf{Z}}^![Z']\big) & (\text{by~(\conditionref{itm:C1}),~(\conditionref{itm:C2}) for }\theta^{\OP})\\
    &=\theta^{\OP}_{V_0\to Y}(i_{\mathsf{Z}}^![V]) & (\text{by~}\eqref{eq:pull-middle-step})\,.
    \end{align*}

    To construct an inverse of $\mathsf{res}_{\algsp\to \op}$ when $Y$ is a scheme, we follow the same construction. Starting with a class $\theta \in \CH^*_{\op}(X\to Y)$, we define a lift $\theta^{\algsp} \in \CH^*_{\algsp}(X\to Y)$ by the formula~\eqref{eq:assignement}, where now, crucially, $Z'$ is a scheme, and follow the same steps to verify that it satisfies the needed compatibilities.
\end{proof}

In particular, if $Y$ is a scheme, $\CH_{\rep}^*(X\to Y;R) = \CH^*_{\algsp}(X\to Y;R)$, so all the bivariant theories
$$
\CH^*_{\OP}(X\to Y;R)\,, \quad \CH^*_{\rep}(X\to Y;R)\,, \quad \CH^*_{\algsp}(X\to Y;R)\,,\quad \CH^*_{\op}(X\to Y;R)
$$
agree. Moreover, following the proof of Proposition~\ref{thm:comparison-1}, one sees that if $Y$ is separated, then we can further assume that all tests are separated. We do not know if this is the case for any $Y$.

\subsection{The resolution property}

We first study the restriction maps between bivariant theories when $Y$ has the resolution property. Recall that $Y$ has the
\emph{resolution property} if every quasi-coherent sheaf of finite
type on $Y$ is a quotient of a finite locally free sheaf~\cite[\href{https://stacks.math.columbia.edu/tag/04UZ}{Tag~04UZ}]{Stacks}. The study of these stacks can be reduced to schemes by the following Construction, following ideas of Edidin--Graham~\cite{EdidinGraham1998}.
\begin{construction}\label{con:EG}
    Let $Y$ be a quasi-compact stack that has the resolution property and is stratified by global quotients. By~\cite[Theorem~1.1]{Gross2017}, we can write  $Y = [U/\mathrm{GL}_n]$ for some quasi-affine scheme $U$. In particular, there is a rank $n$ vector bundle $E \to Y$ whose frame bundle (i.e. the subspace of $\mathcal Hom  (\mathcal O_Y^{\oplus n}, E)$ given by surjections) is a scheme. Take for instance $E=[U\times\mathbb A^n/\mathrm{GL}_n]$ to be the rank-$n$ vector bundle associated with the standard representation of $\mathrm{GL}_n$; its frame bundle is isomorphic to $U$. For $N \geq n$, let $E_N = \mathcal Hom (\mathcal O_Y^{\oplus N}, E)$ and let $U_N\subset E_N$ be the locus of surjections. It is covered by the open subsets where a fixed set of $n$ sections generates $E$. Each such open subset is isomorphic to the frame bundle times $\mathbb A^{n(N-n)}$. Therefore, $U_N$ is a scheme. Moreover, the dimension of the locus of non-surjective maps is bounded by the sum of the dimensions of the Grassmannian of hyperplanes $H\subset E$ and the space of maps $k^{\oplus N}\twoheadrightarrow H$. Therefore, its codimension is at least $Nn - N(n-1)-(n-1) = N-n+1$. This bound persists after any base change
    :\begin{equation}\label{eq:bound}
    \dim ((E_N)_T) - \dim((E_N)_T\smallsetminus (U_N)_T) \geq N -n+1\,,
    \end{equation}
\end{construction}

\begin{lemma}\label{lem:excise-OP}
    Let $Y$ be an algebraic stack, and suppose we are given a vector bundle $E \to Y$ of constant rank and an open substack $U\subset E$ such that for all quasi-compact test stacks $T \to Y$, we have
    $$
    \dim (E_T)- \dim (E_T\smallsetminus U_T) \geq c\,, \quad E_T = E\times_Y T\,, \ U_T = U\times_Y T
    $$
    for some fixed $c \in \mathbb N$. Let $X\to Y$ be any morphism such that the geometric fibres of $X \to Y$ have dimension bounded by some constant $d$. Then, for any $\mathsf{A} \in \{\OP,\rep,\algsp,\op\}$ the pullback along the representable map $\pi : U \to Y$
    \begin{equation}\label{eq:exc-pull-OP}
    \pi^* : \CH^m_{\mathsf{A}}(X\to Y;R) \longrightarrow\CH^m_{\mathsf{A}}(X\times_Y U \to U;R)
    \end{equation}
    is an isomorphism for all $m < c-d$.
\end{lemma}
\begin{proof}
    By Lemma~\ref{lem:reduce-PD-qc}, we can assume that $X$ is quasi-compact, and so the morphism $X\to Y$ is also quasi-compact, since $Y$ is quasi-separated. We construct the inverse map to~\eqref{eq:exc-pull-OP}. For every integral, quasi-compact $\mathsf{A}$-test stack $T \to Y$, the pullback along $\pi_{X_T} : U_{X_T} \to X_T$ can be factored as 
    \begin{equation}\label{eq:excisionss}
     \CH_{\dim(T)-m}(X_T) \stackrel{\sim}\to \CH_{\dim(E_T)-m}(E_{X_T})\stackrel{\sim}\to \CH_{\dim(E_T)-m}(U_{X_T})\,,
    \end{equation}
    where the first map is an isomorphism since it is the pullback under a vector bundle~\cite[Corollary~2.4.9]{Kre99} and the second map is an isomorphism by excision~\cite[Proposition~2.3.6]{Kre99}, since
    $$
    \dim (E_{X_T}\smallsetminus U_{X_T}) \leq  \dim(E_{X_T})-c \leq d-c+\dim (E_T)< \dim (E_T) -m
    $$
    by the hypotheses in the Lemma. If $\theta \in \CH^m_{\aA}(X\times_Y U\to U)$  is an operational class, then $\theta_{U_T \to U}([U_T]) \in \CH_{\dim(E_T) -m}(U_{X_T})$ lies in the image of~\eqref{eq:excisionss}. Let 
    $$
    \alpha_T := (\pi_{X_T}^*)^{-1}(\theta_{U_T\to U}([U_T]))\in \CH_{\dim(T)-m}(X_T)\,.
    $$
    Note that if $\theta = \pi^*\theta'$ for some $\theta' \in \CH^m_{\aA}(X\to Y)$, then compatibility~(\conditionref{itm:C2}) for $\theta'$ implies that
    \[
    \begin{aligned}
        \pi_{X_T}^*
        \bigl(\theta'_{T\to Y}([T])\bigr)=
        \theta'_{U_T\to Y}\bigl(\pi_T^*[T]\bigr)=
        \theta_{U_T\to U}([U_T])=\pi_{X_T}^*\alpha_T
    \end{aligned}
    \]
    and so $\alpha_T = \theta'_{T\to Y}([T])$. Since $\alpha_T$ only depends on $\theta$,~\eqref{eq:exc-pull-OP} is injective by Corollary~\ref{cor:equality}. 
    
    For every $\aA$-test stack $T\to Y$, let
    $$
    \theta^{\mathsf{Z}}_{T} : \mathsf{Z}_{k}(T)\to \CH_{k-m}(X_T)\,,\quad \sum_i  n_i [Z_i]\mapsto \sum_{i} n_i (\iota_i)_{*}(\alpha_{Z_i})\,,
    $$
    where $\iota_i : X_{Z_i}\hookrightarrow X_T$ is the base change of $Z_i \hookrightarrow T$. 
    Compatibilities~(\conditionref{itm:C1}),~(\conditionref{itm:C2}) and~(\conditionref{itm:C3}) of the collection of maps $\theta^{\mathsf{Z}}_T$ with proper pushforward, flat pullback and pullback by a Cartier divisor can be checked by pulling back to $U$ and using that $\theta$ is an operational class, as well as the compatibilities of the flat pullback $\pi_{X_Z}^*$ with proper pushforward, flat pullback and Gysin pullback.
    
    By Lemma~\ref{lem:reconstruct}, we obtain an operational class $\theta' \in \CH_{\mathsf{A}}^m(X\to Y)$. Let $T\to U$ be an integral, quasi-compact $\aA$-test stack, viewed also
    as an $\aA$-test stack over $Y$ (since $U \to Y$ is representable). The graph of $T\to U$ determines a section $s:T\to U_T$ of $\pi_T: U_T \to T$. Since $U_T \to T$ is smooth of relative dimension $r$, $s$ is a regular embedding of codimension $r$, and its refined Gysin pullback
    $$
    s_X^!:\CH_*(U_{X_T})\longrightarrow\CH_{*-r}(X_T)\,,
    $$
    satisfies $s_X^!\pi_{X_T}^* = \mathrm{id}$. The compatibility~(\conditionref{itm:C3}) of $\theta$ with refined Gysin pullback along a regular immersion (which holds for all $\mathsf{A}$ by Lemma~\ref{lem:extra-C3}), as well as the definition of $\alpha_T$ gives 
    $$
    \theta'_{T \to Y}([T])=\alpha_T=s_X^!\pi_{X_T}^*\alpha_T=s_X^!\theta_{U_T\to U}([U_T])=\theta_{T\to U}\bigl(s^![U_T]\bigr)=\theta_{T\to U}([T])\,.
    $$
    Therefore, $\pi^* \theta' = \theta$ on the fundamental classes of every integral stack and by Corollary~\ref{cor:equality}, they must agree everywhere. 
    
\end{proof}

\begin{proposition}\label{thm:comparison-2}
    If $Y$ has the resolution property and is stratified by global quotients, all the restriction maps
    $$
    \CH^*_{\OP}(X\to Y;R)\to  \CH^*_{\rep}(X\to Y;R)\to \CH^*_{\algsp}(X\to Y;R)\to \CH^*_{\op}(X\to Y;R)
    $$
    are isomorphisms, for any morphism $f:X\to Y$ that can be stratified by global quotients, and any coefficient ring $R$.
\end{proposition}
\begin{proof}
     By Lemma~\ref{lem:finite-infinite}, it is enough to assume that $Y$ is quasi-compact. Let $U_N\to Y$ be the open inside a vector bundle $E_N \to Y$ from Construction~\ref{con:EG}. For any pair of test collections $\mathsf{A}$, $\mathsf{A}'$ with $\mathsf{A}'\subset \mathsf{A}$, the restriction map commutes with pullbacks, so we have a commutative square
     $$
     \begin{tikzcd}
 	{\CH^m_{\mathsf{A}}(X\to Y)} & {\CH^m_{\mathsf{A}'}(X\to Y)} \\
 	{\CH^m_{\mathsf{A}}(X\times_Y U_N \to U_N)} & {\CH^{m}_{\mathsf{A}'}(X\times_Y U_N \to U_N)}
 	\arrow[from=1-1, to=1-2]
 	\arrow["{p_N^*}"', from=1-1, to=2-1]
 	\arrow["{p_N^*}", from=1-2, to=2-2]
 	\arrow[from=2-1, to=2-2]
 \end{tikzcd}
     $$
     where $U_N$ is a scheme for all $N$. By Proposition~\ref{thm:comparison-1} and because $U_N$ is a scheme, the lower horizontal maps are isomorphisms for all $N$, $m$. Since $X$ is quasi-compact, the dimension of the fibres of $f$ is bounded so we can apply Lemma~\ref{lem:excise-OP}. The bound~\eqref{eq:bound} implies that for all $m$, we can find some $N$ such that the vertical arrows are isomorphisms.
\end{proof}

\subsection{Chow envelopes}

A proper, representable morphism between algebraic spaces $p:W \to Y$ of finite type is a \emph{Chow envelope} if the map
$$
W(\mathrm{Spec}(K)) \to Y(\mathrm{Spec}(K))
$$
is surjective for any field $K/k$. Let $P = W\times_YW$, with projections $p_1, p_2:P \to W$. Then the sequence
\begin{equation}\label{eq:chow-descent}
\CH_*(P;R)\stackrel{(p_1)_*-(p_2)_*}\longrightarrow \CH_*(W;R)\stackrel{p_*}\longrightarrow \CH_*(Y;R)\longrightarrow 0
\end{equation}
is exact. For a proof when $W$ and $Y$ are schemes, see~\cite[\href{https://stacks.math.columbia.edu/tag/0GU8}{Tag~0GU8}]{Stacks}. The same proof applies to algebraic spaces, since the Chow groups of algebraic spaces of finite type agree with the naïve Chow groups by~\cite[Theorem~2.1.12(i)]{Kre99}.

\begin{lemma}\label{lem:envelope-OP}
    Suppose that $p: W\to Y$ is a Chow envelope between algebraic spaces of finite type, and let $P = W\times_YW$, with projections $p_1, p_2 : P\to W$. For any morphism $X\to Y$, the sequence
    $$
    0 \to \CH^*_{\mathsf{A}}(X\to Y;R) \stackrel{p^*}\to \CH^*_{\mathsf{A}}(X\times_Y W \to W;R) \stackrel{p_1^*-p_2^*}\to \CH^*_{\mathsf{A}}(X\times_Y P \to P;R)
    $$
    is exact for $\mathsf{A} = \algsp$. If $W \to Y$ is representable by schemes, then the sequence is exact for $\mathsf{A} = \op$.
\end{lemma}
\begin{proof}
    It is clear that the composition of the maps is zero. Let $ \theta \in \CH^p_{\mathsf{A}}(X\to Y)$. Assume that $p^*\theta =0$ but $\theta$ is non-zero, so there exists an integral $\mathsf{A}$-test $T\to Y$ and $\alpha \in \CH_*(T)$ such that $\theta(\alpha)\neq 0$. The fibre product $p_T: W\times_Y T \to T$ is again a Chow envelope, so we can write $\alpha = (p_T)_* (\beta)$ for some $\beta \in \CH_*(W\times_Y T)$. By compatibility~(\conditionref{itm:C1}), and since $p^*\theta=0$, it follows that $\theta(\alpha)=0$, a contradiction.

    We prove exactness in the middle. Suppose that the two pullbacks of a class
    $$
    \theta \in \CH^p_{\mathsf{A}}(X\times_Y W \to W)
    $$
    to $\CH_\mathsf{A}^p(X\times_Y P \to P)$ agree. For every $\mathsf{A}$-test $T \to Y$, let $W_T = W\times_YT$, $P_T = P \times_Y T$; under the assumptions of the Lemma, these spaces are also $\mathsf{A}$-tests for $W$ and $P$, respectively. Then $W_T \to T$ is also a Chow envelope, and the composite
    \[
    \CH_*(P_T)
    \xrightarrow{\ (p_{1,T})_*-(p_{2,T})_*\ }
    \CH_*(W_T)
    \xrightarrow{\ \theta_{W_T\to W}\ }
    \CH_{*-p}(X\times_Y W_T)
    \xrightarrow{\ (\widetilde p_T)_*\ }
    \CH_{*-p}(X\times_Y T)
    \]
    is zero by~(\conditionref{itm:C1}) for $\theta$ and the assumption on $\theta$, so by the exactness of~\eqref{eq:chow-descent} (for $Y=T$), we have a (unique) factorisation
    $$
    \begin{tikzcd}
	{\CH_{*-p}(X\times_Y W_T)} & {\CH_{*-p}(X\times_YT)} \\
	{\CH_*(W_T)} & {\CH_*(T)}
	\arrow[from=1-1, to=1-2]
	\arrow["\theta_{W_T \to W}", from=2-1, to=1-1]
	\arrow["{(p_T)_*}", from=2-1, to=2-2]
	\arrow["{\theta'_{T\to Y}}"', dashed, from=2-2, to=1-2]
\end{tikzcd}
    $$
    We show that the collection of maps $\theta'_{T\to Y}$ satisfies compatibility~(\conditionref{itm:C1}). Suppose we are given a proper morphism $v: T' \to T$ between $\mathsf{A}$-tests. Then, there is a diagram
    $$
    \begin{tikzcd}
	{\CH_{*-p}(X\times_YW_{T'})} && {\CH_{*-p}(X\times_Y W_T)} & \\
	& {\CH_{*-p}(X\times_Y T')} && {\CH_{*-p}(X\times_YT)} \\
	{\CH_{*}(W_{T'})} && {\CH_*(W_T)} \\
	& {\CH_*(T')} && {\CH_*(T)}
	\arrow["{(\widetilde{v}_W)_*}"{pos=0.3}, from=1-1, to=1-3]
	\arrow["{(\widetilde p_{T'})_*}", from=1-1, to=2-2]
	\arrow["{(\widetilde p_T)_*}", from=1-3, to=2-4]
	\arrow["{\widetilde{v}_*}"{pos=0.3}, from=2-2, to=2-4]
	\arrow["{\theta_{W_{T'}\to W}}"'{pos=0.3}, from=3-1, to=1-1]
	\arrow["{(v_{W})_*}"{pos=0.3}, from=3-1, to=3-3]
	\arrow["{(p_{T'})_*}"', from=3-1, to=4-2]
	\arrow["{\theta_{W_{T}\to W}}"'{pos=0.3}, from=3-3, to=1-3]
	\arrow["{(p_T)_*}", from=3-3, to=4-4]
	\arrow["{\theta'_{T'\to Y}}"'{pos=0.3}, from=4-2, to=2-2]
	\arrow["{v_*}"{pos=0.3}, from=4-2, to=4-4]
	\arrow["{\theta'_{T\to Y}}"'{pos=0.3}, from=4-4, to=2-4]
\end{tikzcd}
    $$
    where all the squares except possibly the front one  commute, by functoriality of pushforward, by compatibility~(\conditionref{itm:C1}) of $\theta$ with pushforward and by definition of $\theta'$. Since $(p_{T'})_*$ is surjective by~\eqref{eq:chow-descent}, it follows by a direct diagram chase that the front square also commutes.
    
    The proof of compatibility~(\conditionref{itm:C2}) for $\theta'$ follows the same approach, using compatibility of proper pushforward and flat pullback (Lemma~\ref{lem:flat-proper-push})  and compatibility~(\conditionref{itm:C2}) for $\theta$. Similarly for~(\conditionref{itm:C3}).
\end{proof}

\begin{proposition}\label{prop:comparison-3}
    For any morphism $f:X\to Y$, the restriction map
    $$
    \mathsf{res}_{\algsp\to \op} : \CH^*_{\algsp}(X\stackrel{f}\to Y;R) \to \CH^*_{\op}(X\stackrel{f}\to Y;R)
    $$
    is an isomorphism.
\end{proposition}
\begin{proof}
    By Lemma~\ref{lem:finite-infinite}, an operational class $\theta \in \CH^*_{\algsp}(X\to Y)$ is uniquely determined by its pullback $\pi^*\theta$ along all maps $\pi :T \to Y$ where $T$ is a quasi-compact algebraic space, so it is enough to assume that $Y$ is a quasi-compact algebraic space. 

    We first prove that the map $\mathsf{res}_{\algsp\to \op}$ is injective. Let $\theta $ be an operational class for test algebraic spaces that vanishes on test schemes. By Proposition~\ref{thm:comparison-2}, $\theta ([T])=0$ whenever $T$ is a test algebraic space that has the resolution property. By~\cite[\href{https://stacks.math.columbia.edu/tag/0GV5}{Tag~0GV5}]{Stacks}, any quasi-compact, quasi-separated algebraic space has a blowup that has the resolution property, so by compatibility~(\conditionref{itm:C1}) for $\theta$, we also have $\theta([T])=0$ for every integral test $T$, so $\theta = 0$ by Corollary~\ref{cor:equality}.
    
    The general statement follows by induction on $\dim(Y)$. The case $Y=\mathrm{pt}$ is clear by Proposition~\ref{thm:comparison-1}. By~\cite[\href{https://stacks.math.columbia.edu/tag/0GV5}{Tag~0GV5}]{Stacks}, there exists a blowup $Y' \to Y$ such that $Y'$ has the resolution property. Let $Z\subset Y$ be the reduced centre of the blowup (which has smaller dimension than $Y$), and write $W= Y' \sqcup Z$, $P = W\times_Y W$. The map $W \to Y$ is a Chow envelope and is representable by schemes, so by Lemma~\ref{lem:envelope-OP} there is a commutative diagram with exact rows
    $$
    \begin{tikzcd}
	0 & {\CH^*_{\algsp}(X\to Y)} & {\CH^*_{\algsp}(X\times_Y W\to W)} & {\CH^*_{\algsp}(X\times_Y P\to P)} \\
	0 & {\CH^*_{\op}(X\to Y)} & {\CH^*_{\op}(X\times_Y W\to W)} & {\CH^*_{\op}(X\times_Y P\to P)}
	\arrow[from=1-1, to=1-2]
	\arrow[from=1-2, to=1-3]
	\arrow["{\mathsf{res}_{\algsp\to \op}}"', from=1-2, to=2-2]
	\arrow[from=1-3, to=1-4]
	\arrow["{\mathsf{res}_{\algsp\to \op}}"', from=1-3, to=2-3]
	\arrow["{\mathsf{res}_{\algsp\to \op}}"', from=1-4, to=2-4]
	\arrow[from=2-1, to=2-2]
	\arrow[from=2-2, to=2-3]
	\arrow[from=2-3, to=2-4]
    \end{tikzcd}
    $$
    We know already that the vertical maps are injective. By Proposition~\ref{thm:comparison-2} and by induction on the dimension, the middle vertical map is an isomorphism. A direct diagram chase (or the five lemma) shows that the leftmost vertical map must be an isomorphism too.
\end{proof}

\begin{corollary}\label{cor:compariosn-quotients}
    Suppose that $Y = [M/G]$ is a global quotient of an algebraic space $M$ by the action of a linear algebraic group $G$. Then, for any morphism $f:X\to Y$, all the restriction maps
    $$
    \CH^*_{\OP}(X\to Y;R)\to  \CH^*_{\rep}(X\to Y;R)\to \CH^*_{\algsp}(X\to Y;R)\to \CH^*_{\op}(X\to Y;R)
    $$ are isomorphisms.
\end{corollary}
\begin{proof}
    Choose a faithful representation $G\hookrightarrow \mathrm{GL}_r$. It descends to a vector bundle $E  = [M \times \mathbb A^{r}/G] \to Y$. Let $E_N = \mathcal Hom (\mathcal O_Y^{\oplus N}, E)$ and let $U_N$ be the locus of surjections. The locus $U_N$ has no automorphisms, so it is an algebraic space, and all the restriction maps for $X\times_Y U_N \to U_N$ are isomorphisms by Propositions~\ref{thm:comparison-1} and~\ref{prop:comparison-3}. Lemma~\ref{lem:excise-OP} implies the Corollary, as in the proof of  Proposition~\ref{thm:comparison-2}.
\end{proof}

\subsection{Coverings by global quotients}

\begin{definition}
    We say that a stack $X$ can be covered by global quotients if for every finite type open $U \subset X$ there exists a projective, surjective morphism $q: Q \to U$ where $Q=[M/G]$ is the quotient of an algebraic space by a linear algebraic group.
\end{definition}

For example, any stack with quasi-finite separated diagonal can be covered by global quotients by \cite[Theorem B]{Rydh2015}. In particular, every DM stack with separated diagonal can be covered by global quotients. Note that the diagonal of a stack that can be covered by global quotients is separated. Indeed, the quotient of an algebraic space by a separated group $G$ over $k$ has separated diagonal by \cite[Tag \href{https://stacks.math.columbia.edu/tag/0DTY}{0DTY}]{Stacks}, and this property descends along proper surjective morphisms by \cite[Lemma A.4]{Rydh2011}. Note that, even though the Lemma is stated for faithfully flat morphisms, the proof only uses that the morphisms are universally submersive, which also holds for proper morphisms (since proper morphisms are closed).

For stacks appearing naturally in moduli theory, one can construct covers by global quotients using \cite[Theorem~3.5]{Rydh}. We showcase this approach for the moduli stack $\mathfrak U_{g,n}(r,d)$ parametrising tuples
    $$
    (C, x_1, \ldots , x_n, E)\,,
    $$
    where $(C,x_1, \ldots , x_n) \in \mathfrak M_{g,n}$ is an $n$-pointed prestable curve of genus $g$ and $E$ is a vector bundle of rank $r$ and degree $d$ on $C$.
\begin{proposition}\label{prop:cover-moduli-curves}
    Suppose that $(g,n,d)\neq (1,0,0)$. Then $\mathfrak U_{g,n}(r,d)$ can be covered by global quotients.
\end{proposition}
\begin{proof}
    Let $U \subset \mathfrak U_{g,n}(r,d)$ be  a quasi-compact open. Denote the universal curve on $U$ by $C\to U$, and let $E\to C$ be the universal vector bundle. Let $U^{sm}$ be the open subset of $U$ where the map $C \to U$ is smooth. This locus is dense.
    We claim that the universal curve $C|_{U^{sm}} \to U^{sm}$ has a relatively ample line bundle. In the stable range $2g-2+n>0$, this is clear. In the genus $0$ case, the anticanonical bundle $\omega_{(C|_{U^{sm}})/U^{sm}}^{-1}$ is relatively ample. In the case where $(g,n)=(1,0)$ but $d\neq 0$, the determinant of $E$ is relatively ample if $d >0$, and its dual is relatively ample if $d<0$.

    In particular, the map $C|_{U^{sm}}\to U$ is quasi-projective\footnote{A representable morphism is quasi-projective if it is of finite type and it admits a relatively ample line bundle,~\cite[Definition~8.5]{Rydh2016}}. By~\cite[Theorem~3.5]{Rydh} there exists a sequence of blowups $C'\to C$ whose centre is disjoint from $C|_{U^{sm}}$ such that $C'\to U$ is projective. By~\cite[Theorem~1.1]{Rydh}, there is a sequence of blowups $q: W\to U$ disjoint from $U^{sm}$ such that the strict transform of $C'\to U$, which we denote by $\pi:D\to W$, is flat (of relative dimension $1$) and projective. From the construction, there is a proper surjective map $\nu : D \to C\times_U W$.
    We claim that $W$ is a global quotient of an algebraic space by a linear algebraic group.
    
    Let $\mathcal L$ be a very ample line bundle for $\pi: D\to W$. Since $W$ is quasi-compact, there exists some $k$, which we fix from now on, such that $\mathcal L^{\otimes k}$ and $\nu^*E\otimes \mathcal L^{\otimes k}$ have no higher cohomology along $\pi$ and the maps
    $$
    \pi^*\pi_*\mathcal L^{\otimes k} \to \mathcal L^{\otimes k}\,, \quad \pi^*\pi_*(\nu^*E\otimes \mathcal L^{\otimes k}) \to \nu^*E\otimes \mathcal L^{\otimes k}
    $$
    are surjective. Let $m_1$ and $m_2$ be the ranks of $\pi_*(\mathcal L^{\otimes k})$ and $\pi_*(\nu^*E\otimes \mathcal L^{\otimes k})$. Let $P \to W$ be the fibre product of the frame bundle of $\pi_*\mathcal L^{\otimes k}$ and that of $\pi_*(\nu^*E\otimes \mathcal L^{\otimes k})$. An $S$-point of $P$ is a morphism $h: S \to W$ and two isomorphisms
    $$
    \mathcal O_S^{\oplus m_1} \stackrel{\sim}\to h^* \pi_*(\mathcal L^{\otimes k})\,, \quad \mathcal O_S^{\oplus m_2} \stackrel{\sim}\to h^* \pi_*(\nu^* E\otimes \mathcal L^{\otimes k})
    $$
    It is clear that $W = [P/\mathrm{GL}_{m_1}\times \mathrm{GL}_{m_2}]$, so we just have to show that $P$ is an algebraic space (since it is clearly quasi-separated by construction). Let $p\in P(\Omega)$ be a point. Any element $\rho$ of the stabilizer of $p$ induces automorphisms of $D_p$, $C_p$, $E|_{C_p}$, $\nu^*E|_{D_p}$ that commute with the maps $\nu_p : D_p\to C_p$ and $\nu^*E|_{D_p}\to E|_{C_p}$ as well as with the $m_1 + m_2$ chosen sections. The $m_1$ sections of $\mathcal L^{\otimes k}|_{D_p}$ define a closed immersion $D_p\hookrightarrow\mathbb P^{m_1-1}_\Omega$. Any automorphism of $D_p$ preserving these sections commutes with this closed immersion and is therefore the identity. Similarly, the automorphisms of $\nu^* E |_{D_p}$ are trivial as they fix the $m_2$ sections of $\nu^* E\otimes \mathcal L^{\otimes k}$. Since $D_p \to C_p$ is surjective and $C_p$ is reduced, it is schematically dominant, so $\rho$ induces the identity on $C_p$. Similarly, it induces the identity on $E|_{C_p}$. Moreover, since $U$ is an open in the moduli stack of curves with a vector bundle and since $W \to U$ is representable, $\rho$ is determined by its action on $(C_p,E|_{C_p})$. Therefore, the geometric points of $P$ have no automorphisms. By the same argument on any base change of $p$, the sheaf $\underline{\mathrm{Isom}}_P(p,p)$ is trivial. Therefore, $P$ is an algebraic space by~\cite[\href{https://stacks.math.columbia.edu/tag/04SZ}{Tag~04SZ}]{Stacks}. 
\end{proof}

\begin{lemma}\label{lem:covered-rep}
    Suppose that $Y$ can be covered by global quotients and $X\to Y$ is representable. Then $X$ can be covered by global quotients.
\end{lemma}
\begin{proof}
    This is clear, because if $Q$ is a global quotient and $T\to Q$ is representable, $T$ is also a global quotient.
\end{proof}

\begin{lemma}\label{lem:covered-blowup}
    Suppose that $Y$ is an integral stack of finite type that can be covered by global quotients. Then, there exists a blowup $Y'\to Y$ where $Y'$ is a global quotient.
\end{lemma}
\begin{proof}
    Let $Q\to Y$ be a projective surjective morphism from a global quotient, and let $Y'\to Y$ be a blowup that makes the strict transform $Q'\to Y'$ flat. Since $Q'\to Q$ is projective, $Q'$ is a global quotient and $Q'\to Y'$ is flat, projective and surjective. By \cite[Lemma~2.13]{EHKV2001}, it follows that $Y'$ is a global quotient.
\end{proof}

\begin{proposition}\label{prop:reduce-to-smooth}
    If $Y$ can be covered by global quotients then
    $$
    \mathsf{res}_{\rep\to \algsp} : \CH_{\rep}^*(X\stackrel{f}\to Y;R)\to \CH_{\algsp}^*(X\stackrel{f}\to Y;R)
    $$
    is an isomorphism for every $f:X \to Y$ that can be stratified by global quotients.
\end{proposition}
\begin{proof}
    The proof follows the same approach as the proof of Proposition \ref{thm:comparison-1}. We also use the same notation as in that proof, where the base changes of any construction on $Y$ to $X$ are denoted by a subscript $X$. Let $\theta \in \CH^p_{\algsp}(X\to Y)$ be any bivariant class. For every representable morphism $u:Q \to Y$ where $Q$ is a global quotient, we obtain a bivariant class
    $$
    \widehat{\theta}_{Q} := \mathsf{res}_{\rep\to\algsp} ^{-1}(u^*\theta) \in \CH_{\rep}^p(Q_X\to Q)
    $$
    by Corollary \ref{cor:compariosn-quotients}. Note that if $h:Q_1\to Q_2$ is a morphism of quasi-compact $\rep$-tests where both $Q_1$ and $Q_2$ are global quotients then
    \begin{equation}\label{eq:different-quotients}
        h^* \widehat{\theta}_{Q_2} = \widehat{\theta}_{Q_1}\,.
    \end{equation}
    
    For every quasi-compact $\rep$-test $T \to Y$ and an integral substack $i :V \hookrightarrow T$, $V$ can be covered by global quotients by Lemma \ref{lem:covered-rep}, so by Lemma \ref{lem:covered-blowup}, there exists a blowup $\rho : V'\to V$ where $V'$ is a global quotient. Denote by $h : V'\to Y$ the composite map, which is representable. Define
    \begin{equation}\label{eq:define-theta-rep}
    \theta^{\rep}_{T\to Y} ([V]) \coloneqq (i_X)_*(\rho_X)_* \big((\widehat{\theta}_{V'})_{V'\to V'}([V'])\big)\in \CH_{\dim(V)-p}(T_X)\,.
    \end{equation}
    
    \smallskip \textbf{Claim 1':} The definition is independent of the choice of blowup $V'\to V$. In fact, in Equation \eqref{eq:define-theta-rep} one could take any proper, representable, birational map $V'\to V$ where $V'$ is a global quotient and it would still be independent of the choice. 
    
    \smallskip\noindent The proof is direct, as in Claim 1 of the proof of Proposition \ref{thm:comparison-1} (note that once $V'$ is a global quotient, any further blowup $V''\to V'$ is also a global quotient).
    
    Therefore, we obtain a map
    $$
    \theta_{T\to Y}^{\rep} : \mathsf{Z}_*(T)\to \CH_{*-p}(T_X)\,.
    $$
    
    \smallskip \textbf{Claim 2':} If $T\to Y$ is a $\rep$-test which is also a global quotient, then $\theta^{\rep}_{T\to Y} = (\widehat{\theta}_{T})_{T \to T}$. If $T$ is an algebraic space, then $\theta^{\rep}_{T\to Y}=\theta_{T\to Y}$.
    
    \noindent This is clear, by compatibility (\conditionref{itm:C1}) for $\theta$ and $\widehat{\theta}_T$.
    
    \smallskip \textbf{Claim 3':} The maps \(\theta^{\rep}\) satisfy
    cycle-level compatibility with pushforward along closed immersions.

    \noindent The proof is the same as in the proof of Proposition \ref{thm:comparison-1}.

    \smallskip \textbf{Claim 4':} Suppose we can factorise $T\to Y$ as $T \to Q \to Y$, where $Q$ is a global quotient. Then
    $$
    \theta^{\rep}_{T\to Y} = (\widehat{\theta}_Q )_{T\to Q} : \CH_{*}(T)\to \CH_{*-p}(T_X)\,.
    $$
    
    \noindent\smallskip Let $i:V\hookrightarrow T$ be an integral closed substack, and let $\rho:V'\to V$ be as before. Let $h:V' \to Q$ be the composite map. Then
    \begin{align*}
    \theta_{T\to Y}^{\rep} ([V]) &= (i_X)_*(\rho_X)_* \big((\widehat{\theta}_{V'})_{V'\to V'} ([V'])\big) & (\text{by Definition \eqref{eq:define-theta-rep}})\\
    &=(i_X)_*(\rho_X)_* \big((h^*\widehat{\theta}_Q)_{V'\to V'}([V'])\big) & (\text{by \eqref{eq:different-quotients}})\\
    &=(i_X)_*(\rho_X)_* \big((\widehat{\theta}_Q)_{V'\to Q}([V'])\big)&(\text{by the definition of }h^*)\\
    &=(\widehat{\theta}_{Q})_{T\to Q}([V]) & (\text{by compatibility (\conditionref{itm:C1}) for }\widehat{\theta}_Q)
    \end{align*}
    and the claim follows by linearity. 

    \smallskip \textbf{Claim 5':} The construction satisfies the hypotheses of Lemma~\ref{lem:reconstruct}.
    
    \smallskip \noindent We check compatibility (\conditionref{itm:C1}). Using Claim 3', as in the proof of Claim 5 in Proposition \ref{thm:comparison-1}, it is enough to consider the case where $u:W\to V$ is a proper, representable morphism between integral, quasi-compact $\rep$-test stacks, and we check (\conditionref{itm:C1}) for $[W]$. Write $u_*[W]=d[V]$, where $d \in \mathbb Z_{\geq0}$. Let $\sigma : W'\to W$ and $\rho : V' \to V$ be blowups where $W'$ and $V'$ are global quotients. Replacing $W'$ by the closure of the graph of the rational map $W'\dashrightarrow V'$, we can assume that there is a map $u' :W'\to V'$ (but now $W'\to W$ is proper, birational, representable but not necessarily a blowup). Then
    \begin{align*}
    \theta^{\rep}_{V\to Y}(u_*[W]) & = d\theta^{\rep}_{V\to Y}([V])& \\
    &= d(\rho_X)_*(\widehat{\theta}_{V'})_{V'\to V'} ([V']) & (\text{by definition of }\theta^{\rep})\\
    &=(\rho_X)_*(\widehat{\theta}_{V'})_{V'\to V'}(u'_*[W'])\\
    &= (\rho_X)_*(u'_X)_*(\widehat{\theta}_{V'})_{W'\to V'}([W'])&(\text{by (\conditionref{itm:C1}) for }\widehat{\theta}_{V'})\\
    &=(u_X)_*(\sigma_X)_*(\widehat{\theta}_{V'})_{W'\to V'}([W'])&(\text{by functoriality of pushforward})\\
    &= (u_X)_*(\sigma_X)_* (\widehat{\theta}_{W'})_{W'\to W'}([W']) &(\text{by \eqref{eq:different-quotients} and Claim 1'})\\
    &= (u_X)_* \theta^{\rep}_{W\to Y}([W]) & (\text{by definition of }\theta^{\rep})
    \end{align*}

    \noindent Now we check compatibility (\conditionref{itm:C2}) for $\theta^{\rep}$. Again, we may assume that $u:T\to V$ is a flat morphism, $V$ is an integral $\rep$-test and we only need to check (\conditionref{itm:C2}) on $[V]$. Let $\rho: V' \to V$ be a blowup, where $V'$ is a global quotient, and let $T' = T \times_V V'$, with maps $u': T'\to V'$ and $\rho' :T'\to T$. Since $u$ is flat, $\rho'$ is a blowup. Indeed, as $u$ is representable, this follows by applying~\cite[\href{https://stacks.math.columbia.edu/tag/085S}{Tag~085S}]{Stacks} after base change to a smooth atlas of $V$. Then,
    \begin{align*}
    \theta^\rep_{T\to Y}(u^*[V]) &= \theta_{T\to Y}^{\rep} (\rho'_*[T'])&(\text{since $\rho'$ is birational})\\
    &=(\rho'_X)_*\theta^{\rep}_{T'\to Y}([T']) &(\text{by (\conditionref{itm:C1}) for $\theta^{\rep}$})\\
    &= (\rho'_X)_*(\widehat{\theta}_{V'})_{T'\to V'} (u')^*[V']&(\text{by Claim 4'})\\
    &= (\rho_X')_*(u'_X)^* (\widehat{\theta}_{V'})_{V'\to V'}([V']) & (\text{by (\conditionref{itm:C2}) for $\widehat{\theta}_{V'}$})\\
    &=u_X^* (\rho_X)_*(\widehat{\theta}_{V'})_{V'\to V'}([V']) & (\text{by Lemma \ref{lem:flat-proper-push}})\\
    &=u_X^*\theta^{\rep}_{V\to Y}([V]) & (\text{by definition \eqref{eq:define-theta-rep} of $\theta^{\rep}$})\,.
    \end{align*}
    
    \noindent We check (\conditionref{itm:C3}). By Claim 3', it is enough to consider a quasi-compact integral test $V \to Y$ with a morphism $V \to \mathbb A^1$. Let $V_0$ be the fibre over $i:\{0\}\hookrightarrow \mathbb A^1$. Let $V'\to V$ be a blowup, where $V'$ is a global quotient, and let $V_0'$ be the fibre over $0$. We want to show that
    \begin{equation}
        i^! \theta_{V\to Y}^{\rep}([V]) = \theta_{V_0\to Y}^{\rep}(i_{\mathsf{Z}}^![V])\,.
    \end{equation}
    If $V$ is contained in the fibre over $0$, then
$i_{\mathsf Z}^![V]=0$ by definition. The left-hand side is also supported over the special fibre over $0$ because $V'_X$ is supported on the zero section and $\theta^{\rep}_{V\to Y}([V])$ lies in the image of $(\rho_X)_*$, so it vanishes by the excess-intersection formula, since the normal bundle of $\{0\}\hookrightarrow\mathbb A^1$ is trivial. We may therefore
assume that $V$ is not contained in the fibre over $0$, so $(\rho_0)_*i_{\mathsf{Z}}^!([V']) = i_{\mathsf{Z}}^!([V]) $ by \cite[\href{https://stacks.math.columbia.edu/tag/02TA}{proof of Tag~02TA}]{Stacks}, as in the proof of Proposition \ref{thm:comparison-1}. Then, 
    \begin{align*}
        i^! \theta^{\rep}_{V\to Y}([V]) & = i^!(\rho_X)_*(\widehat{\theta}_{V'})_{V'\to V'}([V'])&(\text{by definition \eqref{eq:define-theta-rep} of $\theta^{\rep}$})\\
        &=(\rho_{0,X})_*i^!(\widehat{\theta}_{V'})_{V'\to V'}([V'])&(\text{by compatibility of }i^!\text{ and pushforward})\\
        &=(\rho_{0,X})_*(\widehat{\theta}_{V'})_{V'_0\to V'} (i_{\mathsf{Z}}^![V'])&(\text{by (\conditionref{itm:C3}) for $\widehat{\theta}_{V'}$})\\
        &=(\rho_{0,X})_*\theta^{\rep}_{V_0'\to Y}(i_\mathsf{Z}^![V']) & (\text{by Claim 2'})\\
        &= \theta^{\rep}_{V_0\to Y}((\rho_0)_*i_{\mathsf{Z}}^![V']) &(\text{by (\conditionref{itm:C1}) for $\theta^{\rep}$})\\
        &= \theta^{\rep}_{V_0\to Y}(i_{\mathsf{Z}}^![V])
    \end{align*}
\end{proof}

The same proof where we replace global quotients by smooth stacks proves the following general reduction.
\begin{corollary}\label{cor:reduce to smooth}
    Suppose that resolution of singularities holds for all algebraic stacks over $k$, and let $R$ be a coefficient ring. If the restriction map
    $$
    \mathsf{res}_{\rep\to\algsp} : \CH^*_{\rep}(X\to Y;R) \to \CH^*_{\algsp}(X\to Y;R)
    $$
    is injective (resp. bijective) for all smooth $Y$ that can be stratified by global quotients, then it is injective (resp. bijective) for all stacks that can be stratified by global quotients.
\end{corollary}

\bibliographystyle{alpha}
\bibliography{library}

\bigskip
\noindent\textbf{Alessio Cela}\\
Department of Pure Mathematics and Mathematical Statistics\\
University of Cambridge\\
\href{mailto:ac2758@cam.ac.uk}{\nolinkurl{ac2758@cam.ac.uk}}

\medskip
\noindent\textbf{Aitor Iribar L\'opez}\\
Mathematical Institute, Leiden University\\
\href{mailto:a.iribar.lopez@math.leidenuniv.nl}{\nolinkurl{a.iribar.lopez@math.leidenuniv.nl}}

\end{document}